\documentclass[a4paper, 10pt]{amsart}

\usepackage{amsmath, amsthm,amssymb,hyperref,color}
\hypersetup{hidelinks}

\usepackage[T1]{fontenc}
\usepackage{lmodern}
\usepackage{microtype}
\usepackage[margin=1.02in]{geometry}
\usepackage{aliascnt}
\usepackage{enumitem}
\usepackage[sort,compress]{cite}
\usepackage[nameinlink,noabbrev,capitalise]{cleveref}
\numberwithin{equation}{section}
\allowdisplaybreaks[2]

\newtheorem{theorem}{Theorem}[section]
\newaliascnt{maintheorem}{theorem}
\newtheorem{maintheorem}[maintheorem]{Theorem}
\aliascntresetthe{maintheorem}
\newaliascnt{proposition}{theorem}
\newtheorem{proposition}[proposition]{Proposition}
\aliascntresetthe{proposition}
\newaliascnt{lemma}{theorem}
\newtheorem{lemma}[lemma]{Lemma}
\aliascntresetthe{lemma}
\newaliascnt{corollary}{theorem}
\newtheorem{corollary}[corollary]{Corollary}
\aliascntresetthe{corollary}
\newcounter{proofscope}
\newtheorem{claim}{}[proofscope]

\crefname{maintheorem}{Theorem}{Theorems}
\crefname{theorem}{Theorem}{Theorems}
\crefname{proposition}{Proposition}{Propositions}
\crefname{lemma}{Lemma}{Lemmas}
\crefname{corollary}{Corollary}{Corollaries}
\crefname{claim}{}{Claims}
\crefname{section}{Section}{Sections}
\crefname{equation}{equation}{equations}
\Crefname{equation}{Equation}{Equations}

\newcommand{\Stab}{\mathsf H}
\newcommand{\Ol}{\mathsf{Ol}}
\newcommand{\gen}[1]{\langle #1\rangle}
\newcommand{\Z}{\mathbb Z}

\DeclareMathOperator{\ord}{ord}

\title{Zero-Sum Free Subset Sums and Olson Constants}

\author{Dongchun Han}
\address{School of Mathematics, Southwest Jiaotong University, Chengdu, 610031, China}
\email{han-qingfeng@163.com}

\author{Chao Liu}
\address{Department of Mathematics, University of Mississippi, University, MS 38677, USA}
\email{chaoliuac@gmail.com}

\author{Qinghai Zhong}
\address{Institute of Mathematics and Interdisciplinary Sciences, Xidian University, Xi'an 710126, China}
\email{zhong@xidian.edu.cn} 
\urladdr{https://addcombin.github.io/zhong/}


\begin{document}
\begin{abstract}
Let $A$ be a subset of a finite abelian group, and let $\Sigma(A)$
denote its set of nonempty subset sums. We resolve an extremal
problem introduced by Eggleton and Erd\H{o}s: for every sufficiently
large integer $d$, the minimum of $|\Sigma(A)|$ is
$\lfloor d^2/2\rfloor+1$, where $A$ runs over all $d$-element
zero-sum free subsets of finite abelian groups. We also characterize
all sets attaining this minimum. As a consequence of the exact
minimum, every subset of cardinality at least $\sqrt{2|G|}$ in a
finite abelian group $G$ with sufficiently large order contains a
nonempty zero-sum subset. Combining subset-sum estimates with
structural arguments, we determine the Olson constant of every
cyclic group with sufficiently large order and establish an accompanying
inverse theorem for odd-order groups. These results also yield a
proof of Subocz's conjecture that cyclic groups maximize the Olson
constant among finite abelian groups of the same sufficiently large
order.
\end{abstract}
\maketitle

\section{Introduction}\label{s1}

Let $A$ be a subset of a finite abelian group. We write
\[
 \sigma(A)=\sum_{a\in A}a, \quad \quad \Sigma(A)=\left\{\sigma(B)\colon \emptyset\ne B\subset A\right\},
 \qquad \text{ and }\quad 
 \Sigma^*(A)=\Sigma(A)\cup\{0\}.
\]
The set $A$ is \emph{zero-sum free} if $0\notin\Sigma(A)$.
We study the minimum number of distinct nonempty subset sums of a
zero-sum free set with prescribed cardinality in a finite abelian group.
More precisely, we consider
\[
 F(d):=\min\bigl\{|\Sigma(A)|\colon \ A\text{ is zero-sum free in a
 finite abelian group with }|A|=d\bigr\}.
\]
The direct problem is to determine $F(d)$, and the inverse problem
is to characterize the sets attaining this minimum. These problems
are closely related to the existence of zero-sum subsets: every
zero-sum free subset $A\subset G$ satisfies $F(|A|)\le|G|-1$.
Thus lower bounds for $F(d)$ imply upper bounds for the cardinality
of zero-sum free subsets.

Subsum growth and structure have applications throughout additive
combinatorics. Dias da Silva and Hamidoune resolved the
Erd\H{o}s--Heilbronn conjecture on restricted sums in prime cyclic
groups \cite{DiasHamidoune}, while Szemer\'edi and Vu established
long arithmetic progressions in sumsets and subsum sets, with
applications to complete sequences and prescribed subsums
\cite{SVJAMS,SVAnnals,SVPLMS}. Related questions about subset sums also arise in the work
of Ford et al.\ on divisor concentration \cite{FGK} and in the
solution by Pham and Zakharov of the Erd\H{o}s--Straus non-averaging
set problem \cite{PZ}. Bedert's
work on unique pair sums concerns a related representation problem in
finite abelian groups \cite{Bedert}.

Eggleton and Erd\H{o}s introduced the problem of determining $F(d)$ in
1972 \cite{EggletonErdos}. Their constructions imply
$F(d)\le\lfloor d^2/2\rfloor+1$; see also
\cite[Equation~(1.1)]{Gao}. However, this bound is not always exact:
$F(4)=8$, whereas $F(5)=13$ attains the bound; see
\cite[Lemma~2.2 and Section~6]{Gao}, respectively. In 2008, Gao et al.\
proved $F(6)=19$, confirming a conjecture of Eggleton and Erd\H{o}s
\cite[Theorem~1.2]{Gao}. Yuan and Zeng subsequently proved
$F(7)=24$ \cite[Theorem~1.1]{YuanZeng}, another exception to the formula
$\lfloor d^2/2\rfloor+1$.
For large sets, the questions are whether this construction is optimal
and which sets attain the minimum, uniformly over finite abelian groups.

The main obstacle is that subgroup structure can suppress subsum
growth. DeVos et al.\ proved a quadratic
lower bound involving the stabilizer of the subsum set
\cite[Theorem~1.5]{DGM}. Griffiths obtained the asymptotically sharp
coefficient $1/2$ for skew sets whose subset-sum sets are aperiodic
\cite[Theorem~1.6]{Griffiths}. 
These estimates do not determine the exact value of $F(d)$ or characterize the sets attaining this minimum. Our first theorem
settles both questions for all sufficiently large $d$.

\begin{maintheorem}\label{t1}
There exists an integer $d_0$ such that
the following hold for every $d\ge d_0$.
\begin{enumerate}[label=\textup{\arabic*.}]
\item $F(d)=\lfloor d^2/2\rfloor+1$.
\item A $d$-element subset $A$ of a finite abelian group is zero-sum
free with $|\Sigma(A)|=\lfloor d^2/2\rfloor+1$ if and only
if it has the following form: there exist a subgroup $H<\gen A$
with $|H|\in\{2,4,6\}$, an element $g\in\gen A$, a zero-sum free set $B\subset H$ with
$|B|=|H|/2$, and a nonnegative integer $s$ such that one of the following holds.
\begin{enumerate}[label=\textup{(\alph*)}]
\item
\[
 A=B\,\bigsqcup\!\left(\bigcup_{i=1}^sig+H\right)
 \quad\text{ and }\quad |\gen A/H|>\frac{|H|s(s+1)}2.
\]
\item $|H|=2$, $|\gen A/H|>(s+1)^2$, and there is an element
$x\in(s+1)g+H$ such that
\[
 A=B\,\bigsqcup\!\left(\bigcup_{i=1}^s ig+H\right)\,\bigsqcup\,\{x\}.
\]
\end{enumerate}
\end{enumerate}
\end{maintheorem}

Eggleton and Erd\H{o}s conjectured that, for every $d$, the minimum
$F(d)$ can be attained by a zero-sum free subset of a cyclic group
\cite[p.~116]{EggletonErdos}. Since their cyclic constructions attain
$\lfloor d^2/2\rfloor+1$, \Cref{t1}.1 confirms this conjecture for all
sufficiently large $d$.

The determination of $F(d)$ has a direct application to Olson constants.
For a finite abelian group $G$, the \emph{Olson constant} $\Ol(G)$
is the least integer $k$ such that every $k$-element subset of $G$
contains a nonempty zero-sum subset. Erd\H{o}s conjectured that
every subset of $G$ of cardinality at least $\sqrt{2|G|}$ contains
a nonempty zero-sum subset; see \cite{Subocz} for the formulation
and historical background. For cyclic groups of prime order, Balandraud
determined the exact Olson constant
(see \cite[Theorem~9]{Balandraud} and \cite{BalErr}).
For general finite abelian groups, Hamidoune and Z\'emor proved
$\Ol(G)\le\sqrt{2|G|}+O(|G|^{1/3}\log|G|)$
\cite[Theorem~4.5]{HZ}, and Liu reduced the error term to
$O(\log|G|)$ in the first version of his preprint \cite{LiuV1}.
As a consequence of \Cref{t1}.1, we establish the conjectured
threshold for all finite abelian groups with sufficiently large
order. A more precise integer bound is established in \Cref{p14}.

For each positive integer $n$, let $C_n$ denote the cyclic group of order $n$.
Beyond the universal upper bound, one can ask how the Olson constant
depends on the structure of the group. Subocz conjectured in 2000 that cyclic groups maximize
the Olson constant among finite abelian groups with the same order
\cite[Conjecture~2]{Subocz}. Our second theorem proves this comparison
for all sufficiently large orders and determines the exact Olson
constants of cyclic groups with sufficiently large order.
Set
\[
\mathcal E=\left\{\frac{25s(s+1)}2\colon s\ge1,\ s\equiv1,2\pmod4\right\}.
\]
For every sufficiently large $n\in\mathcal E$, we also characterize
all zero-sum free subsets of cardinality $\left\lceil\sqrt{2n}\right\rceil-1$
in finite abelian groups of order $n$. Such sets exist only in cyclic
groups. Consequently, $\Ol(G)<\Ol(C_n)$ whenever $G$ is noncyclic
and has sufficiently large order $n\in\mathcal E$.

\begin{maintheorem}\label{t2}
Let $G$ be a finite abelian group of order $n$.
\begin{enumerate}[label=\textup{\arabic*.}]
\item Suppose $n$ is sufficiently large. Then
\[
 \Ol(G)\le\Ol(C_n)=
 \begin{cases}
 	\left\lceil\sqrt{2n}\right\rceil-1,&\text{ if $n$ is odd},\ n\notin\mathcal E,\text{ and }  {{\lceil\sqrt{2n}\rceil}\choose{2}}>n+1;\\
 	\left\lceil\sqrt{2n}\right\rceil,&\text{otherwise}.
 \end{cases}
\]
Furthermore,
if $G$ is noncyclic and $n\in\mathcal E$, then
$\Ol(G)\le \left\lceil\sqrt{2n}\right\rceil-1<\Ol(C_n)$.
\item Suppose $n=25s(s+1)/2$ is sufficiently large for some $s\ge 1$ with $s\equiv 1,2\pmod 4$. Let $A\subset G$ be a subset with $|A|=\left\lceil\sqrt{2n}\right\rceil-1$. 
 Then $A$ is zero-sum free if and only if $G$ is cyclic and, 
 	under a suitable isomorphism $G\cong C_n$, we have
 	\[
 	A=\left\{\frac{5s(s+1)}2,5s(s+1)\right\}\,\bigsqcup\!\left(\bigcup_{i=1}^s
 	i+\left\langle\frac{5s(s+1)}2\right\rangle\right).
 	\]
\end{enumerate}
\end{maintheorem}

In the second version of his preprint \cite{LiuV2}, Liu determined $F(d)$
and characterized the extremal sets for all sufficiently large $d$.
For every finite abelian group $G$ of sufficiently large order, he also
proved the sharp bound $\Ol(G)\le\lceil\sqrt{2(|G|-1)}\rceil$, with
equality whenever $G$ has a subgroup of order two with cyclic quotient,
in particular when $G$ is cyclic of even order.
A few days later, Han and Zhong posted their preprint \cite{HanZhong}.
For sufficiently large $d$, they independently obtained a different proof
of the formula for $F(d)$ and the classification of the extremal sets.
They also determined $\Ol(G)$ for every cyclic group $G$ of sufficiently
large order and proved Subocz's conjecture \cite[Conjecture~2]{Subocz}
for all such orders. The present paper combines these independently
obtained results.

The paper is organized as follows. In \Cref{s2}, we collect
preliminary estimates for subset sums. The next two sections
establish the structural tools needed for the main proofs.
In \Cref{s3}, we show that a large subset lying in a progression
of nearly full subgroup cosets yields lower bounds for the number
of subset sums of the whole set. In \Cref{s4}, we prove that every
sufficiently large zero-sum free set with relatively few subset
sums contains a subset of this form. We also establish a quadratic
lower bound with a linear error term. In \Cref{s5}, we use this
structure to determine the exact minimum $F(d)$ and characterize
all sets attaining it, proving \Cref{t1}. In \Cref{s6}, we prove the inverse result in \Cref{t2}.2,
determine the Olson constants of cyclic groups with sufficiently large
order, and prove the comparison in \Cref{t2}.1.

\section{Preliminary estimates}\label{s2}

Throughout the paper, all groups are additively written finite abelian
groups, unless stated otherwise. Let $G$ be such a group. All subsets are understood to lie in $G$
unless another ambient group is specified.

We first fix our notation for subsets
and quotient groups. We use $A\subset B$ for inclusion allowing equality
and $A\subsetneq B$ for proper inclusion. Similarly, $H<G$ allows $H=G$,
whereas $H\lneq G$ denotes a proper subgroup. For a subgroup $H$ of $G$,
we write $X/H$ for the image of $X\subset G$ in $G/H$.
A \emph{full $H$-coset} is a coset all of whose elements belong to the
set under consideration.

For real numbers $a,b$, write $[a,b]=\{z\in\Z:a\le z\le b\}$.
For a positive integer $k$, write $kX$ for the $k$-fold sumset and
$k\cdot X=\{kx:x\in X\}$ for dilation. All logarithms are natural
unless a base is displayed. We use the convention $\sigma(\emptyset)=0$.

For $X\subset G$ and $g\in G$, we measure the change under
translation through the quantities
\[
 \lambda_X(g)=|(X+g)\setminus X|
 \quad \text{ and }\quad 
 \rho_X(g)=|X\cap(X+g)|.
\]
The \emph{stabilizer} of $X$ is defined by
\[
 \Stab(X)=\{g\in G:X+g=X\}.
\]
Then $X$ is called \emph{aperiodic} if its stabilizer is trivial, and
\emph{skew} if $X\cap(-X)=\emptyset$.

Although our main results concern subsets, some auxiliary arguments
require sequences in which elements may occur more than once.
We therefore introduce sequence notation and representation counts
in a common framework. For any abelian group $K$, finite or infinite,
let $\mathcal F(K)$ denote the free abelian monoid of finite unordered
sequences over $K$. In particular, we will use this notation for
$K=\Z$. The order of the terms is irrelevant; when an argument uses
partial sums, we choose an ordering explicitly. We write
\[
 S=g_1\cdot\ldots\cdot g_\ell\in\mathcal F(K),\qquad
 |S|=\ell,\qquad \sigma(S)=\sum_{i=1}^{\ell}g_i,
\]
and denote by $\mathsf v_g(S)$ the multiplicity of $g\in K$ in $S$.
We write $T\mid S$
if $T$ is a subsequence of $S$, or equivalently $\mathsf v_g(T)\le \mathsf v_g(S)$ for each $g\in K$.  A sequence is zero-sum free if no nontrivial subsequence
has sum zero. We identify a finite subset with the sequence containing
each of its elements once.

To distinguish representations when elements occur more than once,
we fix an indexing of the occurrences in $S$. For $E\subset[1,\ell]$,
write $S(E)=\prod_{j\in E}g_j$. A representation of $g\in K$ using $S$
is an index set $E$ with $\sigma(S(E))=g$, where the empty index set is
allowed. Different index sets determine distinct representations, even
when the corresponding subsequences are equal in $\mathcal F(K)$.
We denote the number of these representations by
\[
 \mathsf r_S(g)=\bigl|\{E\subset[1,\ell]:\sigma(S(E))=g\}\bigr|.
\]
Thus $S$ is zero-sum free if and only if $\mathsf r_S(0)=1$.

For a finite subset, each element occurs once, so these indexed
representations are precisely its subset representations.
Explicitly, for $A\subset G$ and $g\in G$, a \emph{subset representation}
of $g$ using $A$ is a subset $B\subset A$ with $\sigma(B)=g$.
The empty subset is allowed, and two representations are distinct
if their representing subsets differ. Accordingly,
\[
 \mathsf r_A(g)=\bigl|\{B\subset A:\sigma(B)=g\}\bigr|.
\]

We will frequently replace selected elements by their negatives.
The following identities describe the effect of this operation on
subset sums and representation counts. For $R\subset[1,\ell]$,
let $S^*=h_1\cdot\ldots\cdot h_\ell$, where $h_i=-g_i$ for
$i\in R$ and $h_i=g_i$ otherwise. The map $E\mapsto (E\cup R)\setminus (E\cap R)$ sends representations
of $g$ using $S^*$ bijectively to representations of
$g+\sigma(S(R))$ using $S$, whence
\begin{equation}\label{e-sequence-sign-representation}
 \mathsf r_{S^*}(g)=\mathsf r_S\bigl(g+\sigma(S(R))\bigr)
 \qquad\text{for every }g\in K.
\end{equation}
In particular, if $S$ is zero-sum free, then
$\mathsf r_{S^*}(-\sigma(S(R)))=1$.

For zero-sum free sets, the same identity can be expressed directly
in terms of subsets. Let $A$ be zero-sum free. For $R\subset A$, set
$A^*=(A\setminus R)\cup(-R)$. For every subset $B\subset A$, the map
$B\mapsto(B\setminus R)\cup(-(R\setminus B))$ defines a bijection
between the subsets of $A$ and those of $A^*$ and yields
\begin{equation}\label{e1}
 \Sigma^*(A^*)=\Sigma^*(A)-\sigma(R)\quad \text{ and }\quad
 \mathsf r_{A^*}(g)=\mathsf r_A(g+\sigma(R))\quad\text{for every }g\in G.
\end{equation}
In particular, $|\Sigma^*(A^*)|=|\Sigma^*(A)|$ and
$\mathsf r_{A^*}(-\sigma(R))=1$.

\begin{lemma}\label{l1}
If a zero-sum free set $A$ is partitioned as $A=B\sqcup C$, then
\[
 |\Sigma^*(A)|\ge |\Sigma^*(B)|+|\Sigma^*(C)|-1.
\]
\end{lemma}

\begin{proof} By \cite[Corollary 4.1.3]{Ge-Ru09}, we have $|\Sigma(A)|\ge |\Sigma(B)|+|\Sigma(C)|$.
	The assertion follows from the fact that  $|\Sigma^*(X)|=|\Sigma(X)|+1$ holds for any zero-sum free subset $X$.
\end{proof}

For $B\subset A$ we have
\begin{equation}\label{e2}
 \Stab(\Sigma^*(B))< \Stab(\Sigma^*(A)),
\end{equation}
because $\Sigma^*(A)=\Sigma^*(B)+\Sigma^*(A\setminus B)$.

\begin{lemma}\label{l19}
Let $B$ be a zero-sum free subset of a finite abelian group $H$.
\begin{enumerate}[label=\textup{\arabic*.}]
\item We have $|B|\le |H|/2$. Equality is possible only for
$|H|\in\{2,4,6\}$, and in each equality case $\Sigma^*(B)=H$.
\item If $|B|=(|H|-1)/2$, then
$|H|\in\{1,3,5,7,9\}$. For $|H|=7$ or $9$, we have $\Sigma^*(B)=H$.
\end{enumerate}
\end{lemma}
\begin{proof}
1. If $B$ contains no element of order two, then
$B\cap(-B)=\emptyset$, so $2|B|\le|H|-1<|H|$.
Otherwise, choose $e\in B$ of order two. The image of
$B\setminus\{e\}$ in $H/\gen e$ is a zero-sum free sequence (repetition is allowed),
and hence has length at most $|H|/2-1$. Thus $|B|\le|H|/2$.

Suppose $|B|=|H|/2$. Then $B$ has an element $e$ of order $2$.  The case $|H|=2$ is immediate.
For $|H|>2$, the image of
$B\setminus\{e\}$ in $H/\gen e$ is a sequence of length $|H/\gen e|-1$.
By the standard characterization of zero-sum free sequences of this
length, all its terms equal a generator of $H/\gen e$.
Thus $B\setminus\{e\}$ is contained in one coset of $\gen e$,
so $|B|-1\le2$. Consequently, $|H|\in\{2,4,6\}$.
Moreover, since the image of $\Sigma^*(B\setminus \{e\})$ covers  $H/\gen e$ and 
since $\Sigma^*(\{e\})=\gen e$, it follows that $\Sigma^*(B)=H$.

\medskip
2. Suppose $|B|=(|H|-1)/2$. If $|B|\ge5$, choose
$C\subset B$ with $|C|=5$. Using $F(5)=13$ (see \cite{EggletonErdos}), the standard bound
$|\Sigma(B\setminus C)|\ge2|B\setminus C|-1$
(see \cite[Lemma~2.1]{GHL}), and \Cref{l1}, we obtain
\[
 |\Sigma(B)|\ge13+2(|B|-5)-1
 =2|B|+2>|H|-1,
\]
a contradiction. Hence $|B|\le4$, so
$|H|\in\{1,3,5,7,9\}$.
If $|H|=7$, then $B$ is a zero-sum free triple in a group with
no elements of order two, and \cite[Lemma~2.2(2)]{Gao} implies
$|\Sigma(B)|\ge6$. If $|H|=9$, then $|B|=4$ and $F(4)=8$
(see \cite{EggletonErdos}) implies $|\Sigma(B)|\ge8$.
In both cases, $\Sigma^*(B)=H$.
\end{proof}

\begin{lemma}\label{l2}
Let $A$ be zero-sum free and let $H=\Stab(\Sigma^*(A))$.
Then there exists a skew subset $B\subset A$ with
$|B|\ge |A|-\lfloor\log_2|H|\rfloor$ such that
$\Sigma^*(B)$ is aperiodic.
\end{lemma}

\begin{proof}
Suppose $H\ne\{0\}$. Since $0\in\Sigma^*(A)$, we have $H\subset\Sigma^*(A)$. Choose $0\ne h\in H$ and a nonempty set $T\subset A$ such that 
\[
 h=\sigma(T).
\]
Choose $a\in T$ and let
 $K=\Stab(\Sigma^*(A\setminus\{a\}))$. Then  \eqref{e2} implies that $K<H$. If $h\in K$, then
\[
 -a=\sigma(T\setminus\{a\})-h\in\Sigma^*(A\setminus\{a\}),
\]
and hence $A$ is not zero-sum free, a contradiction. Thus $K\lneq H$, whence $|K|\le |H|/2$. Iterating this procedure makes the stabilizer trivial after at most $\lfloor\log_2|H|\rfloor$ deletions. Therefore, whether  $H=\{0\}$ or $H\neq \{0\}$,  there exists a subset $B\subset A$ with $|B|\ge |A|-\lfloor\log_2|H|\rfloor$ such that
$\Sigma^*(B)$ is aperiodic.

It suffices to show $B$ is skew.
 Assume that there exists $0\neq g\in B\cap (-B)$. If $\ord(g)\neq 2$, then  $g\neq -g$ and $\{g,-g\}\subset B$, a contradiction. If $\ord(g)=2$, then $g+\Sigma^*(\{g\})=\{0,g\}=\Sigma^*(\{g\})$ and hence it follows from \eqref{e2} that $g\in \Stab(\Sigma^*(B))$, a contradiction to the fact that $\Sigma^*(B)$ is aperiodic.
Thus $B$ is skew.
\end{proof}

The following two bounds will be used to control subset-sum growth.

\begin{lemma}\label{b1}
Let $X$ be a subset such that  $\Sigma^*(X)$ is aperiodic.
\begin{enumerate}[label=\textup{\arabic*.}]
\item If $0\notin X$, then
\[
 |\Sigma^*(X)|\ge\frac{|X|^2}{64}.
\]
\item For every $\eta>0$, there exists an integer $n(\eta)$ such that
\[
 |\Sigma^*(X)|\ge\left(\frac12-\eta\right)|X|^2
\]
whenever $X$ is skew with $|X|\ge n(\eta)$.
\end{enumerate}
\end{lemma}
\begin{proof}
Item 1 follows from \cite[Theorem~1.5]{DGM}, while Item 2 follows
from \cite[Theorem~1.6]{Griffiths}.
\end{proof}

\begin{lemma}\label{l3}
Every zero-sum free set $A$ with sufficiently large cardinality satisfies
\[
 |\Sigma^*(A)|\ge \frac5{12}|A|^2.
\]
\end{lemma}

\begin{proof}Let $H=\Stab(\Sigma^*(A))$. If $|\Sigma^*(A)|\ge |A|^2$, then we are done. Thus we may assume that $|\Sigma^*(A)|< |A|^2$, whence $|H|<|A|^2$.
By \Cref{l2}, there exists a skew subset $B\subset A$ with $|B|\ge |A|-\lfloor \log_2|H|\rfloor\ge |A|-2\log_2|A|$ such that $\Sigma^*(B)$ is aperiodic. Then  \Cref{b1}.2 with $\eta=1/24$ implies that,
for sufficiently large $|A|$, we have 
\[
 |\Sigma^*(A)|\ge|\Sigma^*(B)|
 \ge \frac{11}{24}|B|^2\ge \frac{11}{24}(|A|-2\log_2|A|)^2
 \ge \frac5{12}|A|^2.
\]
\end{proof}

\begin{corollary}\label{c1} Let $A\subset G$ be zero-sum free and let $H$ be a subgroup of $G$.
Then
\begin{equation*}
 |A\cap H|\le 8\sqrt {|H|}+\log_2{|H|}\le16\sqrt {|H|}.
\end{equation*}
\end{corollary}

\begin{proof}Let $K=\Stab(\Sigma^*(A\cap H))<H$. By applying  \Cref{l2}  to $A\cap H$, there exists a subset $B\subset A\cap H$ with $|B|\ge |A\cap H|-\lfloor\log_2|K|\rfloor\ge |A\cap H|-\log_2|H|$ such that  $\Sigma^*(B)$ is aperiodic. By \Cref{b1}.1, we obtain  $|H|\ge |\Sigma^*(B)|\ge |B|^2/64$, whence 
$$|A\cap H|\le |B|+\log_2|H|\le 8\sqrt{|H|}+\log_2|H|\le 16\sqrt{|H|},$$	
where  the third inequality  is elementary.
\end{proof}

Let $k\in \mathbb N$. For a finite set $X$, write $\Sigma_k(X)$ for the
set of sums of $k$ distinct elements of $X$.

\begin{lemma}\label{b2}
Let $X$ be a subset and let $k$ be an integer with $1\le k\le |X|-1$. Then
\[
 \begin{cases}
 	|\Sigma_k(X)|=|X|-1, &\text{ if $k\in\{2,|X|-2\}$ and $X$ is a coset of an elementary
 		$2$-subgroup;}\\
 	|\Sigma_k(X)|\ge |X|, &\text{ otherwise. }	
 \end{cases}
\]
\end{lemma}
\begin{proof} The assertion is immediate 
for $k=1$ or $k=|X|-1$. The remaining
cases follow from \cite[Theorem~1.1]{GGH}.
\end{proof}

\begin{lemma}\label{b3}
Let $X,Y$ be two  nonempty subsets and let $K=\Stab(X+Y)$. Then
\[
 |X+Y|\ge|X+K|+|Y+K|-|K|.
\]
In particular, if $X+Y$ is aperiodic, then
$|X+Y|\ge|X|+|Y|-1$.
\end{lemma}
\begin{proof}
This is Kneser's theorem;  see \cite[Theorem~1.3]{DGM}.
\end{proof}

We next record elementary relations between $\rho_X$ and $\lambda_X$
for use in the next lemma. Let $X\subset G$ be a subset, and let $g,h\in G$. 
Then
\begin{equation}\label{e8}
 \rho_X(g)=|X|-\lambda_X(g) \quad \text{ and }\quad \lambda_X(-g)=\lambda_X(g)=\lambda_{G\setminus X}(g).
\end{equation}
Since $\rho_X(g)=|\{(x_1,x_2)\in X\times X\colon x_1-x_2=g \}|$ and $$(X+g+h)\setminus X\subset \big((X+g+h)\setminus (X+g)\big) \cup \big((X+g)\setminus X\big),$$ it follows that
\begin{equation}\label{e9}
\sum_{g\in G}\rho_X(g)=|X|^2
 \quad \text{ and } \quad
 \lambda_X(g+h)\le\lambda_X(g)+\lambda_X(h).
\end{equation}

\begin{lemma}\label{l4}
	Let $D\subset G$ be a subset with $0\in D$, and let $a$ be a positive integer with
$a\le|D|$. Suppose that 
\[
 |jD|\ge\min\{|G|-a,(2j-1)a\}\quad  \text{ for every integer $j\ge3$}.
\]
For each $\emptyset\ne X\subsetneq G$, we have
\[
 \max_{x\in D}\lambda_X(x)
 \ge a-\frac{3a^2}{\min\{|X|,|G\setminus X|\}}.
\]
\end{lemma}
\begin{proof}
Let $b=\min\{|X|,|G\setminus X|\}$ and
$\mu=\max_{x\in D}\lambda_X(x)$. If either $b\le3a$ or $\mu\ge a$, then the assertion follows immediately.
Thus we may  assume 
\begin{center}
	$b>3a$\quad  and\quad  $\mu<a$, \quad whence $s:=\lfloor b/a\rfloor\ge3$.
\end{center}
By \eqref{e8}, we have $\lambda_X(x)=\lambda_{G\setminus X}(x)$ for every $x\in D$, whence we may assume $|X|=b$.

For every integer $j\in[3,s]$, we have $|G|\ge |X|+|G\setminus X|\ge 2b\ge2ja$,
whence  $|G|-a\ge(2j-1)a$. Therefore the hypothesis implies that
\[
 |jD|\ge(2j-1)a \quad \text{ for every $j\in[3,s]$}.
\]
Since $0\in D$, we obtain
$jD\subset(j+1)D$ for every  $j\in \mathbb N$.
Choose $E_1\subset D$ with $|E_1|=a$. Since $D\subset3D$ and
$|3D|\ge5a$, we can choose $E_3\subset3D\setminus E_1$ with
$|E_3|=4a$. For each $j\in [4, s]$, in view of $|jD|\ge (2j-1)a$, we may choose $E_j\subset jD\setminus (E_1\cup E_3\cup \ldots\cup E_{j-1})$ with $|E_j|=2a$. It follows that 
\[
|E_1\cup E_3\cup \ldots\cup E_{s}|= a+4a+2a(s-3)=(2s-1)a.
\]
For $g\in E_j\subset jD$, write $g=d_1+\ldots+d_j$ with
$d_1,\ldots,d_j\in D$. Then \eqref{e9} and \eqref{e8} imply that
\[
 \lambda_X(g)\le\sum_{i=1}^j\lambda_X(d_i)\le j\mu
 \quad \text{ and } \quad  \rho_X(g)=b-\lambda_X(g)\ge b-j\mu.
\]
By \eqref{e9} again, we obtain
\begin{align*}
 b^2=\sum_{g\in G}\rho_X(g)
 &\ge\sum_{g\in E_1}\rho_X(g)+\sum_{g\in E_3}\rho_X(g)
       +\sum_{j=4}^s\sum_{g\in E_j}\rho_X(g)\\
 &\ge a(b-\mu)+4a(b-3\mu)+2a\sum_{j=4}^s(b-j\mu)\\
 &=a(2s-1)b-a\mu(s^2+s+1).
\end{align*}
Let $\eta:=\frac{b}{a}-s$. Then $0\le\eta<1$ and
\begin{align*}
 \mu\ge\frac{a(2s-1)b-b^2}{a(s^2+s+1)}=a\frac{(2s-1)(s+\eta)-(s+\eta)^2}{s^2+s+1}
   =a\frac{s^2-s-\eta-\eta^2}{s^2+s+1}.
\end{align*}
In view of $\eta+\eta^2\le 2$, $3(s^2+s+1)-(2s+3)(s+1)=s(s-2)>0$, and $b=a(s+\eta)\le a(s+1)$,  we obtain
\[
 \mu\ge a- a\frac{2s+1+\eta+\eta^2}{s^2+s+1}
 \ge a- a\frac{2s+3}{s^2+s+1}
 \ge a-\frac{3a}{s+1}\ge a- \frac{3a^2}{b}
\]
as desired.
\end{proof}

\section{Subset sums in coset progressions}\label{s3}

The arguments in this section begin with an interval of cosets in
which every element has at least two subset representations.
Extending this interval by adjoining the remaining elements yields
lower bounds for the number of subset sums of the whole set.

For a subgroup $H<G$ and an element $g\in G$, consider
$H,g+H,\ldots,vg+H$, where $1\le v<\ord(g+H)$.
For an element $b\in ig+H$, the integer $i$ records its contribution
to the sum in the quotient. We add these integers before reducing
modulo $\ord(g+H)$.

The first lemma constructs such an interval when the specified set
contains sufficiently many elements in each coset $ig+H$ for
$1\le i\le v$.

\begin{lemma}\label{l11}
Let $H<G$ be a subgroup with $|H|\ge64$ such that $G/H=\gen{g+H}$ is cyclic,
let $v\in[1,|G/H|-1]$, and let
\[
 S\subset H\cup(g+H)\cup\cdots\cup(vg+H).
\]
Suppose $|S\cap(ig+H)|\ge3|H|/4$ for every $i\in [1,v]$.
Then $\mathsf r_S(x)\ge2$ for every integer
\[
 i\in\left[3,\sum_{j=1}^{v}j|S\cap(jg+H)|-3\right]
\]
and every $x\in ig+H$.
\end{lemma}

\begin{proof}
For every $i\in[0,v]$, set $B_i=S\cap(ig+H)$, and let
$\ell_S=\sum_{i=1}^{v}i|B_i|$.

Suppose first that $v=1$. Set $B=B_1-g\subset H$, so that
$\ell_S=|B|\ge3|H|/4$. In order to show that every element $x\in ig+H$ has at least two representations as a sum of $i$ distinct elements of $B_1$ for $3\le i\le \ell_S-3$, it suffices to show that every element of $H$ has at least two representations as a sum of $k$ distinct elements of $B$  for $3\le k\le \lfloor |B|/2\rfloor$
since complementation maps a $k$-element subset of $B$ with sum $x$ to a $(|B|-k)$-element subset of $B$ with sum $\sigma(B)-x$.
In view of $|B|\ge3|H|/4\ge48$, by applying
\cite[Proposition~1.2]{GGH}, there exists $X\subset B$ such that
\[
 |X|\le\left\lfloor\frac{|B|+3}{2}\right\rfloor
 \quad\text{and}\quad
 |\Sigma_2(X)|\ge|B|-1.
\]
Let $Y=B\setminus X$. For $3\le k\le\lfloor |B|/2\rfloor$, we have $1\le k-2\le|Y|-1$. Then  \Cref{b2} implies 
\[
 |\Sigma_{k-2}(Y)|\ge|Y|-1 \quad \text{ for $3\le k\le\lfloor |B|/2\rfloor$}.
\]
For each  $x\in H$, we have
\begin{align*}
&|\{(x_1,x_2)\in \Sigma_2(X) \times \Sigma_{k-2}(Y)\colon x_1+x_2=x \}|= |\Sigma_2(X) \cap (x-\Sigma_{k-2}(Y))|\\
\ge & |\Sigma_2(X)| + |\Sigma_{k-2}(Y)|-|H|\ge (|B|-1)+(|Y|-1)-|H|\\
\ge &|B|+\left\lceil\frac{|B|-3}{2}\right\rceil-2-|H|
\ge \frac{|H|}{8}-\frac72\ge2.
\end{align*}
Since $X$ and $Y$ are disjoint, distinct pairs determine distinct
representing subsets and hence we are done for this case.

Now suppose that $v\ge2$. Let $k\in [3,\ |B_1|+2|B_2|-3]$. Then there exist integers $k_1,k_2$ with $1\le k_1\le |B_1|-1$ and $1\le k_2\le |B_2|-1$ such that $k=k_1+2k_2$. By \Cref{b2}, we have
\[
 |\Sigma_{k_i}(B_i)|\ge |B_i|-1\quad \text{ for $i=1,2$}.
\]
For any $x\in(k_1+2k_2)g+H$, the number of pairs
\[
 (y_1,y_2)\in\Sigma_{k_1}(B_1)\times\Sigma_{k_2}(B_2)
 \quad\text{with}\quad y_1+y_2=x
\]
is at least
\[
 |\Sigma_{k_1}(B_1)|+|\Sigma_{k_2}(B_2)|-|H|
 \ge |B_1|+|B_2|-2-|H|
 \ge |H|/2-2\ge2.
\]
Since $B_1$ and $B_2$ are disjoint, distinct pairs determine distinct
subset representations.
Thus every element in the coset $kg+H$ has at
least two representations using $B_1\cup B_2$.

This proves the assertion for $v=2$. We now proceed by induction on $v$. Suppose $v\ge 3$ and the assertion holds for $v-1$. If $k\in [3, \sum_{i=1}^{v-1}i|B_i|-3]$, then the induction hypothesis implies that every element $x\in kg+H$ has at least two representations using $B_1\cup\ldots\cup B_{v-1}$. Suppose $k\in [\sum_{i=1}^{v-1}i|B_i|-2, \ell_S-3]$. Then there exist $k_0\in [3, \sum_{i=1}^{v-1}i|B_i|-3]$ and $k_v\in [1, |B_v|]$ such that $k=k_0+vk_v$, since  the interval
$[3,\sum_{i=1}^{v-1}i|B_i|-3]$ contains
$\sum_{i=1}^{v-1}i|B_i|-5\ge v$ integers. Let $X_3$ be a subset of $B_v$ with $|X_3|=k_v$, and let
$y=\sigma(X_3)\in vk_vg+H$. For every $x\in kg+H$, we have
$x-y\in k_0g+H$ since $k=k_0+vk_v$. As
$k_0\in [3,\sum_{i=1}^{v-1}i|B_i|-3]$, the induction hypothesis
ensures the existence of two distinct subsets $X_1,X_2\subset B_1\cup\ldots\cup B_{v-1}$   such that 
$\sigma(X_1)=\sigma(X_2)=x-y\in k_0g+H$, whence
$\sigma(X_1\cup X_3)=\sigma(X_2\cup X_3)=x$.
Since $B_v$ is disjoint from $B_1\cup\cdots\cup B_{v-1}$,
the subsets $X_1\cup X_3$ and $X_2\cup X_3$ are distinct,
as required.
\end{proof}

\begin{lemma}\label{l12}
Let $A\subset G$ be zero-sum free, let $H<G$,  let
$g\in G\setminus H$, and let $L=\gen{H,g}$. For every element $b\in L$, we let $j_b\in [0, |L/H|-1]$ be the unique integer such that $b\in j_bg+H$.
\begin{enumerate}[label=\textup{\arabic*.}]
\item Suppose there exist a subset $R\subset A\cap L$ and two integers $k$ and $v$ with $1\le v\le |L/H|$  such that
\[
 \bigcup_{i=k}^{k+v-1}(ig+H)\subset\Sigma^*(A^*)
 \quad\text{and}\quad
 |H|v>\frac{|\Sigma^*(A)|}{2},
\]
where 
$A^*=((A\cap L)\setminus R)\cup(-R)$.
Then $A\subset L$.
\item Let $B\subset A\cap L$, let $R\subset B$, and let
$B^*=(B\setminus R)\cup(-R)$, with
$\ell_{B^*}=\sum_{b\in B^*}j_b$.
\begin{enumerate}[label=\textup{(\alph*)}]
\item
Suppose there are integers $k$ and $v\ge1$ such that $|H|v>\frac{|\Sigma^*(A)|}{2}$ and
$\mathsf r_{B^*}(x)\ge2$ for every
 $x\in\bigcup_{i=k}^{k+v-1}(ig+H)$.
Then $A\subset L$, and there exists $R_A\subset A$ with
$R_A\cap B=R$ and $R_A\cap H=R\cap H$ such that, by letting
$A^*=(A\setminus R_A)\cup(-R_A)$ and
$\ell_{A^*}=\sum_{b\in A^*}j_b$, we have 
$$v+\ell_{A^*}-\ell_{B^*}<|L/H|, \qquad |\Sigma^*(A)|\ge|H|(v+\ell_{A^*}-\ell_{B^*})\,,$$ $j_b\le v$ for every $b\in A^*\setminus B^*$,  and $\mathsf r_{A^*}(x)\ge2$
 for every integer
$i\in[k,k+v+\ell_{A^*}-\ell_{B^*}-1]$ and every $x\in ig+H$.

\item Suppose for every integer $i\in[0,\ell_{B^*}]$ and every $x\in ig+H$, we have
\[
 \left|\left\{T\subset B^*:
 \sigma(T)=x,\ \sum_{b\in T}j_b=i\right\}\right|
 \ge
 \begin{cases}
 1,&\text{ if $i=0$ or $i=\ell_{B^*}$},\\
 2,&\text{ if $1\le i\le \ell_{B^*}-1$}.
 \end{cases}
\]
If $|H|(\ell_{B^*}-1)>|\Sigma^*(A)|/2$, then $A\subset L$  and  there exists a subset $R_A\subset A$ with $R_A\cap B=R$
such that, by letting $A^*=(A\setminus R_A)\cup (-R_A)$, we have
 $$\ell_{A^*}:=\sum_{b\in A^*}j_b<|L/H|, \qquad |\Sigma^*(A)|\ge|H|(\ell_{A^*}+1),$$  and $\mathsf r_{A^*}(x)\ge2$
 for every integer
$i\in[1,\ell_{A^*}-1]$ and every $x\in ig+H$.
\end{enumerate}
\end{enumerate}
\end{lemma}

\begin{proof}
 1. The condition $v\le|L/H|$ ensures that
$kg+H,\ldots,(k+v-1)g+H$ are pairwise distinct, and hence $v|H|\le |\Sigma^*(A^*)|$. Suppose $A\not\subset L$, and choose $a\in A\setminus L$.
Let $B^*=(A\setminus R)\cup(-R)$. The sets $\Sigma^*(A^*)$
and $a+\Sigma^*(A^*)$ are contained in $\Sigma^*(B^*)$ and lie
in the disjoint cosets $L$ and $a+L$, respectively. Thus,
by \eqref{e1}, we have
\[
 |\Sigma^*(A)|=|\Sigma^*(B^*)|\ge |\Sigma^*(A^*)|+ |a+\Sigma^*(A^*)|\ge2|H|v>|\Sigma^*(A)|,
\]
a contradiction. Thus $A\subset L$.

\medskip
2(a). Since $B$ is zero-sum free, it follows from \eqref{e1} that $-\sigma(R)\in L$ has a unique representation
using $B^*$. If $v\ge |L/H|$, then $\mathsf r_{B^*}(x)\ge2$ for every $x\in \bigcup_{i=k}^{k+v-1}(ig+H)=L$, a contradiction.  
Thus $v<|L/H|$. As $B^*\subset((A\cap L)\setminus R)\cup(-R)$,
Item 1 implies $A\subset L$.

For each $a\in A\setminus B$,  if $a\in H$, then choose $\epsilon_a=1$; otherwise choose $\epsilon_a\in\{1,-1\}$
so that $0\le j_{\epsilon_a a}\le\lfloor|L/H|/2\rfloor$.
We claim that $j_{\epsilon_a a}\le v$. If $v\ge|L/H|/2$,
this is immediate. Otherwise $v<|L/H|/2$. Assume to the contrary that $j_{\epsilon_a a}\ge v+1$. Since $j_{\epsilon_a a}\le\lfloor|L/H|/2\rfloor$, we have $v+j_{\epsilon_a a}\le |L/H|-1$. Thus the integer intervals
\[
 [k,k+v-1]\quad\text{and}\quad
 [k+j_{\epsilon_a a},k+v-1+j_{\epsilon_a a}]
\]
are disjoint and both lie in $[k,k+|L/H|-2]$. 
Since $$\bigcup_{i=k}^{k+v-1}(ig+H)\subset \Sigma^*(B^*)\quad \text{ and }\quad \bigcup_{i=k+j_{\epsilon_a a}}^{k+v-1+j_{\epsilon_a a}}(ig+H)\subset \epsilon_aa+\Sigma^*(B^*)\,,$$ it follows from
\eqref{e1} and $|H|v>\frac{|\Sigma^*(A)|}{2}$ that
\[
 |\Sigma^*(A)|\ge
 |\Sigma^*(B^*\cup\{\epsilon_a a\})|
 \ge2|H|v>|\Sigma^*(A)|,
\]
a contradiction. Thus $j_{\epsilon_a a}\le v$ for every $a\in A\setminus B$.

Let $R_A=R\cup\{a\in A\setminus B:\epsilon_a=-1\}$ and
$A^*=(A\setminus R_A)\cup(-R_A)$.
By construction, $R_A\cap B=R$. Since $\epsilon_a=1$ for
$a\in(A\cap H)\setminus B$, we also have
$R_A\cap H=R\cap H$. Moreover, $B^*\subset A^*$, and
$j_b\le v$ for every $b\in A^*\setminus B^*$. Note that $\sum_{b\in A^*\setminus B^*}j_b=\ell_{A^*}-\ell_{B^*}$. It follows that $$[k,k+v-1+\ell_{A^*}-\ell_{B^*}]=[k, k+v-1]+\left\{\sum_{b\in C}j_b\colon C\subset A^*\setminus B^*\right\},$$
 whence 
for every $i\in [k,k+v-1+\ell_{A^*}-\ell_{B^*}]$, there exist $i_1\in [k, k+v-1]$ and $C\subset A^*\setminus B^*$ such that $i=i_1+\sum_{b\in C}j_b$. Let $x\in ig+H$. Then $x-\sigma(C)\in i_1g+H$ and hence there exist two distinct subsets $X_1,X_2\subset B^*$ such that $x-\sigma(C)=\sigma(X_1)=\sigma(X_2)$, whence $x=\sigma(C\cup X_1)=\sigma(C\cup X_2)$. It follows that $\mathsf r_{A^*}(x)\ge2$
for every integer
$i\in[k,k+v+\ell_{A^*}-\ell_{B^*}-1]$ and every $x\in ig+H$.
Since $A$ is zero-sum free, it follows from \eqref{e1} that $-\sigma(R_A)\in L$ has a unique representation
using $A^*$, whence $v+\ell_{A^*}-\ell_{B^*}<|L/H|$ and hence $|\Sigma^*(A)|=|\Sigma^*(A^*)|\ge |H|(v+\ell_{A^*}-\ell_{B^*})$.

\medskip
2(b). 
Since $|\{T\subset B^*\colon \sigma(T)=x, \sum_{b\in T}j_b=i\}|\ge 2$ for every $i\in [1, \ell_{B^*}-1]$ and every $x\in ig+H$, we may 
apply Item 2(a) with $k=1$ and
$v=\ell_{B^*}-1$. It follows that
 $A\subset L$, and there exists $R_A\subset A$ with
$R_A\cap B=R$ such that, by letting
$A^*=(A\setminus R_A)\cup(-R_A)$ and
$\ell_{A^*}=\sum_{b\in A^*}j_b$, we have $j_b\le v=\ell_{B^*}-1$ for every $b\in A^*\setminus B^*$, and 
\begin{equation}\label{e-pro}
	\text{$\mathsf r_{A^*}(x)\ge2$
		for every integer
		$i\in[1,\ell_{A^*}-1]$ and every $x\in ig+H$.}
\end{equation}
Since $|\{T\subset B^*\colon \sigma(T)=x, \sum_{b\in T}j_b=i\}|\ge 1$ for every $i\in \{0, \ell_{B^*}\}$ \ and every $x\in ig+H$,  we obtain $H\cup (\ell_{B^*}g+H)\subset \Sigma^*(B^*)$, whence 
$$H \cup (\ell_{A^*}g+H)\subset \{0,\sigma(A^*\setminus B^*)\}+\Sigma^*(B^*)\subset \Sigma^*(A^*)\,.$$
It follows from \eqref{e-pro} that $\bigcup_{i=0}^{\ell_{A^*}}(ig+H)\subset \Sigma^*(A^*)$. It remains to verify that $\ell_{A^*}<|L/H|$, which implies $|\Sigma^*(A)|\ge|H|(\ell_{A^*}+1)$ as required.

In fact, since $A$ is zero-sum free,  it follows from \eqref{e1} that
$\mathsf r_{A^*}(-\sigma(R_A))=1$ with $-\sigma(R_A)\in L$.
If $\ell_{A^*}>|L/H|$, then \eqref{e-pro} implies that  $\mathsf r_{A^*}(x)\ge 2$ for every $x\in \bigcup_{i=1}^{\ell_{A^*}-1}(ig+H)=L$, a contradiction.
Assume to the contrary that $\ell_{A^*}=|L/H|$. Then $\mathsf r_{A^*}(x)\ge 2$ for every $x\in L\setminus H$, while each element $x\in H=\ell_{A^*}g+H$ has two distinct representations as follows: since $|\{T\subset B^*\colon \sigma(T)=x, \sum_{b\in T}j_b=0\}|\ge 1$, there exists a subset $X_1\subset B^*$ with $\sigma(X_1)=x$ and $\sum_{b\in X_1}j_b=0$; 
since $|\{T\subset B^*\colon \sigma(T)=x-\sigma(A^*)+\sigma(B^*), \sum_{b\in T}j_b=\ell_{B^*}\}|\ge 1$, there exists a subset $X_2\subset B^*$ with $\sigma(X_2)=x-\sigma(A^*)+\sigma(B^*)$ and $\sum_{b\in X_2}j_b=\ell_{B^*}$, whence $\sigma(X_2\cup (A^*\setminus B^*))=x$ and $\sum_{b\in X_2\cup (A^*\setminus B^*)}j_b=\ell_{A^*}>0$.
In both cases every element of $L$ would have two representations,
a contradiction. 
\end{proof}

\begin{proposition}\label{p2}
Let $A\subset G$ be zero-sum free with $n=|A|$ sufficiently large.
Let $C\subset A$ satisfy $|C|\ge4n/5$, let $H<G$, and let
$L=\gen{H,g}$ for some $g\in G\setminus H$.
Suppose there is a subset $R\subset C$ such that
\[
 C^*:=(C\setminus R)\cup(-R)
 \subset H\cup(g+H)\cup\cdots\cup(vg+H),
 \qquad 1\le v<|L/H|.
\]
Set $u=v|H|-|C\setminus H|$. Then the following hold.
\begin{enumerate}[label=\textup{\arabic*.}]
\item If $|H|\ge4096$ and $|C^*\cap(ig+H)|\ge3|H|/4$
for every integer $i\in[1,v]$, then
\[
 |\Sigma^*(A)|>\frac{n(n+1)}2.
\]
\item Suppose $(u+1)^4\le n/2^{40}$ and
$|\Sigma^*(A)|\le n(n+1)/2$. Then $A\subset L$ and
\[
 |\Sigma^*(A)|\ge\frac{n^2}{2}
 +n(|H|/2-|A\cap H|)-2^{22}-326(u+1)^4.
\]
Moreover, there is a subset $R_A\subset A\setminus H$ with
$R_A\cap C=R\setminus H$ such that, writing
\[
 A^*:=(A\setminus R_A)\cup(-R_A)\quad\text{ and }\quad 
 \ell:=\sum_{b\in A^*}j_b,
\]
where $j_b\in[0,|L/H|-1]$ satisfies $b\in j_bg+H$ for every $b\in A^*$,
we have
\[
 |\Sigma^*(A)|\ge
 \begin{cases}
 |H|(\ell-5),&\text{if }|H|\ge u+4,\\
 |H|(\ell-|H|e_0),&\text{if }|H|\le u+3,
 \end{cases}
 \qquad \text{ where }\ e_0:=\frac{(5u+8)(5u+9)}2.
\]
\item If $(u+1)^4\le n/2^{40}$, then
\[
 |\Sigma^*(A)|\ge\frac{n^2}{2}-n.
\]
\end{enumerate}
\end{proposition}

\begin{proof}
\stepcounter{proofscope}
Replacing $R$ by $R\setminus H$ leaves $C^*\setminus H$ unchanged and preserves the assumptions in all three items. We may therefore assume $$R\cap H=\emptyset\,.$$  For each $b\in L$, let $j_b\in[0,|L/H|-1]$ be the unique integer such that $b\in j_bg+H$, and let $\ell_{C^*}=\sum_{b\in C^*}j_b$.
For every subset $E\subset L$, each positive integer occurs at most
$|H|$ times among the $j_b$ with $b\in E\setminus H$.
The sum is minimized by taking the smallest available integers, so
\begin{equation}\label{e-coset-index-count}
 |H|\sum_{b\in E}j_b
 \ge\frac{|E\setminus H|(|E\setminus H|+|H|)}2.
\end{equation}

\medskip
1. Suppose $|\Sigma^*(A)|\le \frac{n(n+1)}2$. Since $|C^*\cap(g+H)|\ge3|H|/4$ and $|C^*|\le n$, we have $|H|\le4n/3$.  By \Cref{c1}, we obtain $|A\cap H|\le16\sqrt{|H|}\le \frac{32}{\sqrt{3}}\sqrt{n}$. Since $|H|\ge 4096$ and $n$ is sufficiently large, we have
\begin{equation}\label{e3}
 |A\cap H|\le16\sqrt{|H|}\le |H|/4,
 \quad \text{ and }\quad  |A\cap H|\le \frac{32}{\sqrt{3}}\sqrt{n}\le n/20.
\end{equation}

By \eqref{e3} and $|C|\ge4n/5$, we have
\[
 |C^*\setminus H|\ge |C|-|A\cap H|
 \ge\frac{4n}{5}-\frac n{20}=\frac{3n}{4}.
\]
Applying \eqref{e-coset-index-count} with $E=C^*$, we obtain
\begin{equation}\label{e-ell}
 |H|\ell_{C^*}
 \ge\frac{|C^*\setminus H|(|C^*\setminus H|+|H|)}2
 \ge\frac{9n^2}{32}+\frac{3n|H|}{8}.
\end{equation}
For each $i\in[1,v]$, we have $|C^*\cap(ig+H)|\ge3|H|/4$.
Since $|H|\ge4096$, applying \Cref{l11} in $L$ yields $\mathsf r_{C^*}(x)\ge 2$ for every  $i\in[3,\ell_{C^*}-3]$ and every $x\in ig+H$. Since $n$ is large enough, we have
\[
 |H|(\ell_{C^*}-5)\ge\frac{9n^2}{32}+\frac{3n|H|}{8}-5|H|>\frac{n(n+1)}4\ge |\Sigma^*(A)|/2.
\]
 Apply \Cref{l12}.2(a) with $B=C$, $k=3$, and  $v=\ell_{C^*}-5$. We obtain $A\subset L$ and a set $A^*$ extending $C^*$ such that 
\[
 |\Sigma^*(A)|\ge |H|(\ell_{A^*}-5),\quad \text{ where }\ell_{A^*}=\sum_{b\in A^*}j_b.
\]
Since $|A^*\setminus H|=n-|A\cap H|$, \eqref{e-coset-index-count} with $E=A^*$ implies
\[
|H|\ell_{A^*}\ge \frac{(n-|A\cap H|)(n-|A\cap H|+|H|)}2.
\]  
Using $|A\cap H|\le |H|/4$ from \eqref{e3}, $4n/3\ge |H|\ge 4096$, and $y(|H|-y)\le \frac{|H|^2}{4}$ for any $y\in [0, |H|]$,  we obtain
\begin{align*}
 |\Sigma^*(A)|
 &\ge\frac{(n-|A\cap H|)(n-|A\cap H|+|H|)}2-5|H|\\
 &=\frac{n^2}{2}+n(|H|/2-|A\cap H|)-\frac{|A\cap H|(|H|-|A\cap H|)}2-5|H|\\
 &\ge\frac{n^2}{2}+\frac{n|H|}{4}-\frac{|H|^2}{8}-5|H|\\
 &\ge\frac{n^2}{2}+|H|\left(\frac n{12}-5\right)>\frac{n(n+1)}2,
\end{align*}
 a contradiction.

\medskip
\noindent\textit{2.} Assume $(u+1)^4\le n/2^{40}$ and
$|\Sigma^*(A)|\le n(n+1)/2$, and set $j_0=5u+8$.
We first establish the following representation estimate.

\begin{claim}\label{l9}
If $v\ge j_0$, then there are integers $k$ and $\ell_0\ge1$ such that
$\mathsf r_{C^*}(x)\ge2$ for every  $i\in[k,k+\ell_0-1]$ and every $x\in ig+H$, with
\[
 \ell_{C^*}-\frac{|H|j_0(j_0+1)}2\le \ell_0<|L/H|.
\]
\end{claim}
\begin{proof}[Proof of \ref{l9}]
Since $u=\sum_{i=1}^v|(ig+H)\setminus C^*|$, at most $u$ indices $i\in[1,j_0]$ satisfy $ig+H\not\subset C^*$.
Let $B$ be the union of the cosets $ig+H\subset C^*$ with $i\in[1,j_0]$, and let
\[
 I=[2u+5,2j_0-2u-3].
\]
For each $i\in I$, the number of pairs $(i_1,i_2)$ with $1\le i_1<i_2\le j_0$ and $i_1+i_2=i$ is
\[
 \min\left\{\left\lfloor\frac{i-1}{2}\right\rfloor,
             \left\lfloor\frac{2j_0+1-i}{2}\right\rfloor\right\}
 \ge u+2.
\]
These pairs use distinct integers, since each integer has only one partner with which its sum is $i$. At most $u$ pairs contain an integer $i_0$ such that  $i_0g+H\not\subset C^*$. Thus there are two pairs $(i_1,i_2)$ and $(i_3,i_4)$ with $i_kg+H\subset B$ for all $k\in[1,4]$.
For every $x\in ig+H$, choose $b_k\in i_kg+H$ such that
$x=b_1+b_2=b_3+b_4$. Since the four cosets are distinct, 
these determine two distinct subsets of $B$ representing $x$, whence 
\begin{equation}\label{e-start}
	\text{ $\mathsf r_B(x)\ge 2$\quad  for every $x\in\bigcup_{i\in I}(ig+H)$. }
\end{equation}

Let $D=C^*\setminus(B\cup H)=\{a_1,\ldots,a_s\}$, ordered so that
$1\le j_{a_1}\le\cdots\le j_{a_s}$. We claim that
$j_{a_r}\le j_0+u+r$ for every $r\in[1,s]$.
Fix $r\in[1,s]$. If $j_{a_r}\le j_0$, the bound is immediate.
Otherwise, consider the $j_{a_r}-j_0-1$ cosets
\[
 ig+H,\qquad \text{ where } j_0<i<j_{a_r}.
\]
At most $u$ of these cosets are disjoint from $C^*$, since  $u=\sum_{i=1}^v|(ig+H)\setminus C^*|$.
For each remaining coset, choose $a\in C^*\cap(ig+H)$.
As $i>j_0$, we obtain $a\in D$.
Moreover, $j_a=i<j_{a_r}$, and hence $i\in \{j_{a_1}, \ldots, j_{a_{r-1}}\}$. It follows that the number of remaining cosets is at most $r-1$, whence
\[
 j_{a_r}-j_0-1\le u+(r-1) \quad \text{ as required}.
\]
Since $|I|=j_0+u+1$, it follows that
\[
 j_{a_r}\le |I|+r-1
 \le |I|+\sum_{t=1}^{r-1}j_{a_t}.
\]
Let $k=2u+5$ and $\ell_0=|I|+\sum_{b\in D}j_b$. The preceding inequality implies
\[
 [k,k+\ell_0-1]
 =I+\left\{\sum_{b\in T}j_b:T\subset D\right\}.
\]

For every $i\in[k,k+\ell_0-1]$, choose $i_1\in I$ and $T\subset D$ such that $i=i_1+\sum_{b\in T}j_b$.
Let $x\in ig+H$. Then $x-\sigma(T)\in i_1g+H$, so \eqref{e-start} ensures the existence of two distinct subsets $X_1,X_2\subset B$ with
\[
 x-\sigma(T)=\sigma(X_1)=\sigma(X_2).
\]
Thus $x=\sigma(T\cup X_1)=\sigma(T\cup X_2)$, implying $\mathsf r_{C^*}(x)\ge2$.

Finally, since $j_b=0$ for every  $b\in C^*\cap H$,  we have
\[
 \ell_0=|I|+\ell_{C^*}-\sum_{b\in B}j_b
 \ge |I|+\ell_{C^*}-\frac{|H|j_0(j_0+1)}2\ge \ell_{C^*}-\frac{|H|j_0(j_0+1)}2.
\]
If $\ell_0\ge|L/H|$, then every element of $L$ would have two representations using $C^*$, contrary to the unique representation of $-\sigma(R)\in L$ established in \eqref{e1}. Thus $\ell_0<|L/H|$.
\qedhere[End of \ref{l9}]
\end{proof}

The hypothesis of Item~2 implies $1\le (u+1)^4\le n/2^{40}$. For sufficiently large $n$, it follows from $u=v|H|-|C\setminus H|\ge |H|-|A|$, \Cref{c1}, and $|C|\ge 4n/5$ that
\begin{equation}\label{e-H2}
 |H|\le n+u\le2n,\qquad |A\cap H|\le16\sqrt{|H|}\le n/20,
 \qquad |C\setminus H|\ge3n/4.
\end{equation}
If $|H|\ge4096$ and $|H|\ge4u$, then each intersection $C^*\cap(ig+H)$, with $1\le i\le v$, has size at least
$|H|-u\ge3|H|/4$, contradicting Item 1. Thus
\begin{equation}\label{e18}
 \text{either}\quad |H|<4096=o(n)\quad\text{or}\quad |H|<4u=o(n).
\end{equation}
In particular, $|H|=o(n)$, whereas $v=1$ would imply
$|H|\ge|C\setminus H|\ge3n/4$. Thus $v\ge2$.

Applying \eqref{e-coset-index-count} with $E=C^*$ yields
\begin{equation}\label{e-H-ell}
 |H|\ell_{C^*}\ge\frac{|C\setminus H|(|C\setminus H|+|H|)}2
 \ge\frac{9n^2}{32}.
\end{equation}

We next construct an interval $I$ such that $\mathsf r_{C^*}(x)\ge2$
for every $x\in\bigcup_{i\in I}(ig+H)$. We distinguish the cases
$|H|\ge u+4$ and $|H|\le u+3$. 

Suppose $|H|\ge u+4$. Each intersection $C^*\cap(ig+H)$, with $1\le i\le v$, has at least four elements.
Since $v\ge 2$, we fix $1\le k_1\le |C^*\cap(g+H)|-1$ and $1\le k_2\le |C^*\cap(2g+H)|-1$.
 By \Cref{b2}, we have $|\Sigma_{k_i}(C^*\cap(ig+H))|\ge |C^*\cap(ig+H)|-1$ for each $i\in [1,2]$, whence 
every $x\in (k_1+2k_2)g+H$ has at least
\[
 (|C^*\cap(g+H)|-1)+(|C^*\cap(2g+H)|-1)-|H|\ge |H|-u-2\ge2
\]
representations using $B:=C^*\cap \big((g+H) \cup(2g+H)\big)$. Since $|C^*\cap(g+H)|\ge 4$, we obtain that 
\[
[1,c_1-1]+2\cdot [1, c_2-1]=[3, c_1+2c_2-3],  \text{ where } c_1=|C^*\cap(g+H)| \text{ and } c_2=|C^*\cap(2g+H)|.
\]
Thus  $\mathsf r_{B}(x)\ge 2$ for each $x\in \bigcup_{i=3}^{c_1+2c_2-3}(ig+H)$.
Let $D=C^*\setminus(B\cup H)=\{a_1,\ldots,a_s\}$, ordered so that
$3\le j_{a_1}\le\cdots\le j_{a_s}$. 
Let $r\in[1,s]$. Since $|C^*\cap(ig+H)|\ge 4$, we have
\[
\sum_{t=1}^{j_{a_r}-1}t|C^*\cap(tg+H)|-5
\ge2j_{a_r}(j_{a_r}-1)-5\ge j_{a_r},
\]
whence 
\[
I:=[3,\ell_{C^*}-3]=[3,c_1+2c_2-3]+\left\{\sum_{b\in T}j_b:T\subset D\right\}
\]
and $\mathsf r_{C^*}(x)\ge 2$ for every $x\in \bigcup_{i\in I}(ig+H)$. It follows from \eqref{e-H-ell} and \eqref{e-H2} that 
\[
|H||I|=|H|\ell_{C^*}-5|H|\ge\frac{9n^2}{32}-10n.
\]

Suppose  $|H|\le u+3$.  We have $v\ge j_0=5u+8$; otherwise
\[
 |C|\le |H|(v+1)\le(u+3)(5u+9)\le27(u+1)^2=o(n),
\]
contrary to $|C|\ge4n/5$. We may apply \Cref{l9}  and  obtain that there exist integers $k_0$ and 
$\ell_0\ge\ell_{C^*}-|H|e_0$ such that $\mathsf r_{C^*}(x)\ge 2$ for every $x\in \bigcup_{i\in I}(ig+H)$, where 
$e_0=(5u+8)(5u+9)/2\le36(u+1)^2$ and $I=[k_0, k_0+\ell_0-1]$. It follows from \eqref{e-H-ell} and $|H|\le u+3\le 3(u+1)$ that 
\[
|H||I|\ge |H|\ell_{C^*}-|H|^2e_0\ge\frac{9n^2}{32}-324(u+1)^4.
\]

In either case, for sufficiently large $n$, we have
\[
 |H||I|\ge\frac{9n^2}{32}-10n-324(u+1)^4>\frac{n(n+1)}4\ge |\Sigma^*(A)|/2.
\]
We can therefore apply \Cref{l12}.2(a) with $B=C$. We obtain
$A\subset L$ and a subset $R_A\subset A\setminus H$ with
$R_A\cap C=R$, where $R$ was replaced by $R\setminus H$ at the
start of the proof. Thus $A^*=(A\setminus R_A)\cup(-R_A)$ contains
every element of $C^*\setminus H$, together with $C\cap H$.
Since the initial interval $I$ has length  $\ell_{C^*}-5$ in the first case and at least $\ell_{C^*}-|H|e_0$ in the second, setting $\ell=\sum_{b\in A^*}j_b$ yields the second bound in \Cref{p2}.2.
Applying \eqref{e-coset-index-count} with $E=A^*$ yields
\[
 |H|\ell\ge\frac{(n-|A\cap H|)(n-|A\cap H|+|H|)}2
 =\frac{n^2}{2}+n(|H|/2-|A\cap H|)-\frac{|A\cap H|(|H|-|A\cap H|)}2.
\]
Since $|A\cap H|(|H|-|A\cap H|)/2\le |H|^2/8$, we obtain
$|H|^2/8+5|H|\le2^{22}+22(u+1)^2$ by \eqref{e18} in the first case and
$|H|^2(e_0+1/8)\le326(u+1)^4$ in the second case. These estimates establish the first bound in \Cref{p2}.2, completing its proof.

\medskip
\noindent\textit{3.} Assume $(u+1)^4\le n/2^{40}$.
If $|\Sigma^*(A)|>n(n+1)/2$, the assertion is immediate.
Otherwise, Item~2 applies. By \Cref{l19}.1, we have
$|A\cap H|\le|H|/2$, so Item~2 implies
\[
 |\Sigma^*(A)|\ge\frac{n^2}{2}-2^{22}-326(u+1)^4.
\]
Since $(u+1)^4\le n/2^{40}$ and $n\ge2^{40}$, we have
\[
 2^{22}+326(u+1)^4
 \le\left(2^{-18}+\frac{326}{2^{40}}\right)n<n.
\]
Therefore $|\Sigma^*(A)|\ge n^2/2-n$, as required.
\end{proof}

\section{A quadratic bound and a structural reduction}\label{s4}

We prove a quadratic lower bound with a linear error term for zero-sum
free sets (\Cref{t5}). We also show that a zero-sum free set with at most
$\frac{|A|(|A|+1)}2$ subset sums, including the empty sum, contains a large subset
whose elements can be replaced by their negatives to obtain a nearly full
progression of subgroup cosets (\Cref{p10}).
This structural conclusion will be used to prove the exact minimum
and inverse results in \Cref{s5,s6}.

\begin{theorem}\label{t5}
There exists an absolute constant $\gamma_2$ such that every
zero-sum free set $A$  satisfies
\[
 |\Sigma^*(A)|\ge\frac{|A|^2}{2}-\gamma_2|A|.
\]
\end{theorem}

\begin{proposition}
\label{p10}
Let $A$ be a zero-sum free set of sufficiently large cardinality
$n$, with $|\Sigma^*(A)|\le n(n+1)/2$. Then there exist a subgroup
$H<\gen A$, an element $g\in\gen A$,  a subset $C\subset A$
with $|C|\ge4n/5$, and a subset $R\subset C$ such that
\[
 (C\setminus R)\cup (-R)\subset H\cup(g+H)\cup\cdots\cup(vg+H)
 \quad \text{ for some $v$ with }\  1\le v<|\gen{H,g}/H|,
\]
and 
\[
 \bigl(v|H|-|C\setminus H|+1\bigr)^4\le n/2^{40}.
\]
\end{proposition}

We prove \Cref{t5,p10} together at the end of this section.
The argument relates the growth of subset sums to the structure of $A$:
either we obtain the lower bound in \Cref{t5}, or we find the subset
described in \Cref{p10}. We first establish the estimates and structural
results needed for this argument. The next lemma shows that, under
the subset-sum bound in \Cref{p10}, every subset $C\subset A$ with
$|C|\ge79|A|/100$ generates $\gen A$.

\begin{lemma}\label{l18}
Let $A$ be zero-sum free, with $n=|A|$ sufficiently large and
$|\Sigma^*(A)|\le n(n+1)/2$. Then each subset $C\subset A$ with
$|C|\ge79n/100$ generates $\gen A$.
\end{lemma}

\begin{proof}
Suppose $\gen C\ne\gen A$, and choose $a\in A\setminus\gen C$. The sets $\Sigma^*(C)$ and $a+\Sigma^*(C)$ are disjoint subsets of $\Sigma^*(A)$. By \Cref{l3}, for sufficiently large $n$, 
\[
 |\Sigma^*(A)|\ge2|\Sigma^*(C)|
 \ge\frac56|C|^2
 \ge\frac{5}{6}\left(\frac{79}{100}\right)^2n^2
 =\left(\frac12+\frac{241}{12000}\right)n^2>\frac{n(n+1)}2,
\]
a contradiction.
\end{proof}

The structural reduction below uses the following results from additive
combinatorics. We first recall a result that produces an arithmetic
progression or a Vosper set in a quotient.

A set $V\subset G$ is \emph{Vosper} if, for every $Y\subset G$ with
$|Y|\ge2$,
\begin{equation}\label{e25}
 |V+Y|\ge\min\{|G|-1,|V|+|Y|\}.
\end{equation}

\begin{lemma}\label{b4}
Let $P\subset G$ generate  $G$, with $0\in P$ and
$|P|\le|G|/2$. Then there is a subgroup $H<G$ such that
\[
 |P+H|<\min\{|G|,|P|+|H|\},
\]
and the image of $P$ in $G/H$ is either an arithmetic progression or a
Vosper set in $G/H$.
\end{lemma}
\begin{proof}
See \cite[Theorem~2.1]{HP}.
\end{proof}

Following \cite{Hamidoune}, we recall the definitions of
$r$-connectivity, $r$-fragments, and $r$-atoms. Let $D\subset G$ generate $G$ with $0\in D$, and let $r\ge1$ be
an integer. A set $X\subset G$ \emph{induces an $r$-separation of $D$} if
\[
 |X|\ge r\quad \text{ and }\quad  |G\setminus(X+D)|\ge r.
\]
The set $D$ is \emph{$r$-separable} if such a set $X$ exists. In that
case, the \emph{$r$th connectivity of $D$} is
\[
 \kappa_r(D)=\min\{|X+D|-|X|:X\subset \gen D \text{ induces an $r$-separation of $D$}\}.
\]
 When $D$ is not
$r$-separable, we use the convention $\kappa_r(D)=+\infty$.

Suppose $D$ is $r$-separable. An \emph{$r$-fragment} of $D$ is a set
$X\subset G$ that induces an $r$-separation of $D$ and satisfies
$|X+D|-|X|=\kappa_r(D)$. An \emph{$r$-atom} of $D$ is an
$r$-fragment of minimum cardinality. Every translate of an $r$-fragment is an $r$-fragment, and every
translate of an $r$-atom is an $r$-atom, whence we may require an $r$-atom containing $0$.
Unless otherwise specified, connectivity, fragments, and atoms of a set
containing zero are taken in the subgroup generated by that set.

\begin{lemma}\label{b5}
	 Let $D\subset G$ generate $G$ with $0\in D$.
\begin{enumerate}[label=\textup{\arabic*.}]
\item If $F$ is
an aperiodic $r$-atom of $D$, where $r\ge1$ is an integer, then distinct translates of
$F$ intersect in at most $r-1$ points.
\item If $D\subsetneq G$, then
\[
 \kappa_1(D)\ge|D|/2.
\]
\item If $D$ is
$2$-separable and $B$ is a $2$-atom of $D$ containing zero, then
$B$ is either a subgroup or
\[
 |B|\le\kappa_2(D)-|D|+3.
\]
\end{enumerate}
\end{lemma}
\begin{proof}
See \cite[Theorem~5 and Proposition~6]{Hamidoune} for Items 1 and 2. Item 3 is Grynkiewicz's theorem, as stated
in \cite[Theorem~8]{Hamidoune}. 
\end{proof}

A \emph{symmetric coset progression} of rank $s$ is a set
\[
 H+\left\{\sum_{i=1}^s n_i g_i:n_i\in\Z,\ |n_i|\le v_i\right\},
\]
where $H<G$ is a subgroup, $g_1,\ldots,g_s\in G$, and the $v_i$ are positive integers. It is
\emph{proper} if distinct tuples in the indicated ranges determine distinct
cosets of $H$. 

\begin{lemma}\label{b6}
There is an absolute constant $\gamma_1\ge1$ such that, for every subset
$X$  with $0\in X$ and every integer $k\ge2$
satisfying
\[
 |kX|\le\frac{k^2|X|}{\gamma_1},
\]
there is a proper symmetric coset progression $P$ of rank $s\le2$
such that
\[
 X\subset P\quad \text{ and } \quad  |P|\le\frac{\gamma_1|kX|}{k^s}.
\]
\end{lemma}
\begin{proof}
Apply \cite[Theorem~2.5]{KNP} with dimension parameter $2$.
\end{proof}

\begin{proposition}\label{p9}
There exist absolute constants $\gamma_0>0$ and $n_0$ such that the
following holds. Let $A\subset G$ be a zero-sum free set with $G=\gen A$,
$n=|A|\ge n_0$, and $|\Sigma^*(A)|\le n(n+1)/2$.
Let $C\subset A$ have cardinality $c\ge81n/100$, and set
$D=C\cup(-C)\cup\{0\}$.
If
\begin{equation*}
 \kappa_r(D)<2c+1+\lceil768\log(2n)\rceil,
\end{equation*}
where $r=\lceil2^{50}\log(2n)\rceil$,
then at least one of the following holds.
\begin{enumerate}
\item There exist a subgroup $H<G$, an element $g\in G$,  a subset
$C'\subset A$ with $|C'|\ge4n/5$, and a subset $R\subset C'$ such that
\[
 (C'\setminus R)\cup (-R)\subset H\cup(g+H)\cup\cdots\cup(vg+H),
\]
where $1\le v<|\gen{H,g}/H|$ and
 $v|H|-|C'\setminus H|<u_0:=\left\lceil \gamma_0(\log(2n))^5\right\rceil$. 
 
\item There is an integer $j$ satisfying
 $384\log(2n)\le j\le c/4$
such that, for every nonempty proper subset $X\subsetneq G$, we have
\begin{equation*}
 \max_{a\in C}\lambda_X(a)
 \ge c+j-\frac{3(c+j)^2}{\min\{|X|,|G\setminus X|\}}.
\end{equation*}
\end{enumerate}
\end{proposition}

\begin{proof}
\stepcounter{proofscope}
We begin by choosing the constants and recording estimates for $D$.
Fix $\gamma_1$ as in \Cref{b6}, and set
\[
 \gamma_0=34\bigl(8e\gamma_1(2^{50}+1)\bigr)^5,\quad \text{ where $e$ is the base of the natural logarithm.}
\]
Next, set
\begin{equation}\label{P4.7-e}
 \delta=\lceil1024\log(2n)\rceil,\quad
 h_0=\left\lceil2^{24}+2^{20}\log(2n)\right\rceil,\quad \text{ and }\quad
 s_0=8e\gamma_1r.
\end{equation}
Since $r=\lceil2^{50}\log(2n)\rceil$, the definition of $\delta$ implies
\begin{equation}\label{e-delta-r}
 \delta=\lceil2^{10}\log(2n)\rceil
 \le\lceil2^{50}\log(2n)\rceil=r.
\end{equation}
For an $r$-atom $F$ of $D$, the parameter $\delta$ bounds
$|D+F|-|D|-|F|$. Later, we distinguish the cases
$|\Stab(F)|\ge h_0$ and $|\Stab(F)|<h_0$; in the latter case,
$s_0$ bounds the cardinality of the rank-one progression obtained
from \Cref{b6}. The constants $\gamma_0$ and $\gamma_1$ are absolute, and
\[
 \delta,h_0,r,s_0=O(\log n)\quad \text{ and }\quad u_0=O((\log n)^5).
\]
The choices of $\gamma_0$, $r$, and $s_0$ ensure that
\begin{equation}\label{e-u0-bound}
 u_0\ge32s_0^5+s_0+1.
\end{equation}
Choose $n_0$ large enough for
\Cref{l3,l18,p2} to apply. We may increase $n_0$ as needed below,
since $\delta,h_0,r,s_0$ and $u_0$ grow more slowly than every
positive power of $n$.

Since $|C|\ge81n/100$, \Cref{l18} implies $\gen C=G$.
Moreover, by \Cref{l3}, we have
\[
 |G|\ge |\Sigma^*(A)|\ge\frac5{12}n^2>n^2/4.
\]
Let $\tau$ and $\tau_C$ be the numbers of elements of order $2$ in $A$ and $C$,
respectively. Since the elements of order $2$ in a zero-sum free set have distinct
subset sums, it follows that
\begin{equation}\label{P4.7-e1}
	\text{$2^\tau\le |\Sigma^*(A)|\le \frac{n(n+1)}2<n^2$,\quad  and hence\quad 
		$\tau_C\le\tau<(2\log n)/(\log 2)<3\log n$.}
\end{equation}
 Consequently,
\begin{equation}\label{e45}
 n\le |D|=2c+1-\tau_C\le2n+1
 \quad\text{ and }\quad
 \kappa_r(D)\le 2c+\lceil768\log(2n)\rceil \le |D|+\delta.
\end{equation}

\medskip
We next prove the following two claims, which will also be applied in quotient
groups. 

\begin{claim}\label{l14} Let $K$ be a group, let $S\subset K$ with $0\in S$ and $\gen S=K$,  let 
 $T$ be an aperiodic $k$-atom of $S$ with $0\in T$, where $k\ge 1$, and let $M=\gen T$. Suppose
\[
 \kappa_2(T)\le |T|+\eta, \quad \text{ where }\eta\ge 0.
\]
Then $|T|\le2k+2\eta+3$.
\end{claim}
\begin{proof}[Proof of \ref{l14}]
If $|T|\le2$, the conclusion is immediate. Otherwise $|T|\ge 3$. Since
$\kappa_2(T)<+\infty$, we obtain that  $T$ is $2$-separable, whence
 we may choose a $2$-atom $B$ of $T$ containing zero.

Suppose first that $B$ is not a subgroup. It follows from \Cref{b5}.3 that 
\[
 |B|\le\kappa_2(T)-|T|+3\le \eta+3.
\]
Choose $0\ne x\in B$. Then \Cref{b5}.1 implies
 $|T\cap(T+x)|\le k-1$, whence
\[
 2|T|-k+1\le|T+\{0,x\}|\le|T+B|=|B|+\kappa_2(T)\le |B|+|T|+\eta\le |T|+2\eta+3,
\]
which implies $|T|\le k+2\eta+2$.

Now suppose $B$ is a subgroup. Since $B$ is a $2$-atom of $T$,
we have $|B|\ge2$ and $|M\setminus(T+B)|\ge2$. Thus $B\lneq M$.
Let $a_1+B,\ldots,a_m+B$ be the distinct cosets of $B$ meeting $T$.
Since $0\in T$ and $T$ generates $M$, we have $m\ge2$. Hence
\begin{equation}\label{e28}
 2|B|\le m|B|=|T+B|=|B|+\kappa_2(T)\le |B|+|T|+\eta
 \quad \text{ and }\quad  2\le |B|\le |T|+\eta.
\end{equation}

We count the ordered pairs in
$\mathcal N:=\{(a,b)\in T\times T:a-b\in B\}$.
For each $i\in[1,m]$, let $f_i=|T\cap(a_i+B)|$.
Since $a-b\in B$ if and only if $a$ and $b$ belong to the same
$B$-coset, we have
\[
 \mathcal N=\bigcup_{i=1}^{m}
 \bigl(T\cap(a_i+B)\bigr)\times\bigl(T\cap(a_i+B)\bigr)
 \quad \text{ whence } |\mathcal N|=\sum_{i=1}^{m}f_i^2.
\]
Alternatively, for each fixed $x\in B$, the pairs $(a,a-x)\in\mathcal N$
correspond to the elements $a\in T\cap(T+x)$. Thus, by the
Cauchy--Schwarz inequality and \Cref{b5}.1,
\[
 \frac{|T|^2}{m}\le\sum_{i=1}^{m}f_i^2=|\mathcal N|
 =\sum_{x\in B}|T\cap(T+x)|
 \le |T|+(|B|-1)(k-1).
\]
Using \eqref{e28}, we obtain
\begin{equation}\label{e29}
 |T|^2\le m\bigl(|T|+(|B|-1)(k-1)\bigr)
 \le(|T|+|B|+\eta)\left(k-1+\frac{|T|-k+1}{|B|}\right).
\end{equation}

Suppose for a contradiction that $|T|>2k+2\eta+3$. We will show
that the right side of \eqref{e29} is strictly smaller than $|T|^2$.
Since $|T|-k+1>0$, the function
\[
 x\longmapsto (|T|+x+\eta)\left(k-1+\frac{|T|-k+1}{x}\right)
\]
is convex for $x>0$. By \eqref{e28}, $2\le|B|\le|T|+\eta$,
so it suffices to show that its values at both endpoints of
$[2,|T|+\eta]$ are strictly smaller than $|T|^2$.

At $x=2$, the value is
\[
 \frac{(|T|+\eta+2)(|T|+k-1)}2
 \le\frac{(2|T|+\eta+k+1)^2}{8}
 <\frac{25|T|^2}{32}<|T|^2,
\]
where the first inequality follows from $4ab\le(a+b)^2$, and the
second uses $\eta+k+1<|T|/2$.

At $x=|T|+\eta$, the value is
\[
 2|T|k+2(\eta-1)(k-1)
 \le2|T|k+2\eta(k-1)
 \le2|T|(k+\eta)<|T|^2,
\]
since $\eta\ge0$, $0\le k-1<|T|$, and $2(k+\eta)<|T|$.
Thus both endpoint values are strictly smaller than $|T|^2$.
Convexity therefore implies
\[
 (|T|+|B|+\eta)\left(k-1+\frac{|T|-k+1}{|B|}\right)<|T|^2,
\]
contradicting \eqref{e29}.
\qedhere[End of \ref{l14}]
\end{proof}

\begin{claim}\label{l15} Let $K$ be a group, let $S, T\subset K$ be two subsets containing $0$, and let $M=\gen T$.
Suppose
\[
 \begin{gathered}
 |S+T|\le|S|+|T|+\eta,\quad |T|\ge65536+16\eta,\ \text{ and }\ |S\cap M|\le32\sqrt{|M|}+\eta+2, \ \text{ where }\eta\ge 0.
 \end{gathered}
\]
Then at least one of the following holds.
\begin{enumerate}[label=\textup{\arabic*.}]
\item $T$ is $2$-separable in $M$ and $\kappa_2(T)\le |T|+\eta$.
\item $|S+M|-|S|\le|M|+\eta$.
\end{enumerate}
\end{claim}
\begin{proof}[Proof of \ref{l15}]
Let $a_0+M,\ldots,a_m+M$ be the distinct cosets of $M$ meeting $S$,
where $a_0=0$, and set $S_j=S\cap(a_j+M)$ for $j\in[0,m]$.
Since $0\in T\subset M$, the sets $S_j+T$ lie in distinct cosets
and contain $S_j$. Consequently,
\begin{equation}\label{E4-1}
 \sum_{j=0}^{m}\bigl(|S_j+T|-|S_j|\bigr)
 =|S+T|-|S|\le|T|+\eta.
\end{equation}
Moreover, since $0\in S_0$, we obtain $T\subset S_0+T$ and
$|S_0+T|-|S_0|\ge|T|-|S_0|$.

If $|S_0|\ge2$ and $|M\setminus(S_0+T)|\ge2$, then $S_0$ induces
a $2$-separation of $T$ in $M$, whence
\[
 \kappa_2(T)\le|S_0+T|-|S_0|\le|T|+\eta,
\]
which proves the first alternative.

We may therefore assume that either $|S_0|=1$ or
$|M\setminus(S_0+T)|\le1$. We first show that, in either case,
\[
 \eta+|S_0|<|T|/2.
\]
If $|S_0|=1$, this follows immediately from $|T|\ge65536+16\eta$.
Suppose instead that $|M\setminus(S_0+T)|\le1$. It follows from \eqref{E4-1} and $|S_0|=|S\cap M|\le32\sqrt{|M|}+\eta+2$ that
\[
 |M|\le|S_0+T|+1
 \le|T|+\eta+|S_0|+1
 \le|T|+2\eta+32\sqrt{|M|}+3.
\]

If $|M|\ge2|T|$, then $|M|\ge131072$, so
$32\sqrt{|M|}+3\le|M|/8$. Since $|T|\ge65536+16\eta$, we obtain $2\eta\le|T|/8$, and hence the preceding
inequality would imply
$\frac78|M|\le\frac98|T|$,
 which implies that $|M|\le\frac97|T|<2|T|$, a contradiction. 
 
 Thus $|M|<2|T|$. Using $|T|\ge65536$ and
$\eta\le|T|/16$, we obtain
\[
 |S_0|=|S\cap M|\le32\sqrt{2|T|}+\eta+2
 \le\frac{3|T|}{16}+\eta\le\frac{|T|}{4}.
\]
It follows that $\eta+|S_0|\le5|T|/16<|T|/2$, as claimed.

In view of \eqref{E4-1}, we have
\begin{equation}\label{E4-2}
 \sum_{j=1}^{m}\bigl(|S_j+T|-|S_j|\bigr)
 \le |T|+\eta-(|S_0+T|-|S_0|)
 \le \eta+|S_0|<|T|/2.
\end{equation}
We now show that $S_j+T=a_j+M$ for every $j\in[1,m]$.
This is immediate if $T=M$. Otherwise, $T$ is a proper generating
subset of $M$ containing zero. If $S_j+T$ were a proper subset
of $a_j+M$, then $S_j-a_j$ would induce a $1$-separation of $T$
in $M$. By \Cref{b5}.2, we would have
\[
 |S_j+T|-|S_j|\ge\kappa_1(T)\ge|T|/2,
\]
contrary to \eqref{E4-2}. Therefore $S_j+T=a_j+M$ for every $j\in[1,m]$, and hence
\[
 \begin{aligned}
 |S+M|-|S|
 &=|M|-|S_0|+\sum_{j=1}^{m}\bigl(|S_j+T|-|S_j|\bigr)\\
 &\le|M|-|S_0|+\eta+|S_0|=|M|+\eta.
 \end{aligned}
\]
This proves the second alternative.
\qedhere[End of \ref{l15}]
\end{proof}

The assumed bound on $\kappa_r(D)$ implies
$\kappa_r(D)<+\infty$, so an $r$-atom of $D$ exists.
Choose such an $F$ containing zero. Then $|F|\ge r$.
Since $F$ is an $r$-atom of $D$, its defining equality and \eqref{e45} imply
\[
 |D+F|-|F|=\kappa_r(D)\le|D|+\delta.
\]
Consequently,
\begin{equation}\label{e-DF-growth}
 |D+F|\le|D|+|F|+\delta.
\end{equation}

Set
\[
 L=\gen F\quad \text{ and }\quad H_1=\Stab(F).
\]
The sets $F,L,H_1$ remain fixed throughout the rest of this proof.
Since $0\in F$, we have $H_1\subset F\subset L$.
For sufficiently large $n$, we also have $|F|\ge r\ge65536+16\delta$, whence 
\begin{equation}\label{delta}
	\delta\le |F|/16.
\end{equation}
We next establish the claims needed to analyze the fixed $r$-atom $F$.

\begin{claim}\label{p6}
We have
\[
 H_1=\Stab(D+F)\quad\text{ and }\quad  |D+H_1|-|D|\le |H_1|+\delta.
\]
If
$r\ge65536|H_1|+16\delta$ and $|F|>2r+2\delta+5|H_1|$, then the subgroup $L$ is proper in $G$, with $|L|\ge|F|$ and
$|D+L|-|D|\le|L|+|H_1|+2\delta$.
Under these assumptions, if $|G|>2(|D|+|H_1|+2\delta)$, then $D+L\ne G$.
\end{claim}
\begin{proof}[Proof of \ref{p6}]
Let $Q=\Stab(D+F)$. Since $F+H_1=F$, we have
$H_1<Q$ and  $D+(F+Q)=D+F$. It follows from the fact that $F$ is an $r$-atom that
\[
 |F+Q|\ge|F|\ge r
 \quad \text{ and }\quad  |G\setminus(D+(F+Q))|=|G\setminus(D+F)|\ge r,
\]
whence $F+Q$ induces an $r$-separation of $D$. If $F+Q\ne F$, then
\[
 |D+(F+Q)|-|F+Q|=|D+F|-|F+Q|<|D+F|-|F|=\kappa_r(D),
\]
contrary to the definition of $\kappa_r(D)$. Thus $F+Q=F$, which
implies $Q<H_1$ and hence 
\begin{center}	
$\Stab(D+F)=Q=H_1$\quad  as required. 
\end{center}
By \Cref{b3} and \eqref{e45}, we obtain
 $|D+H_1|+|F|-|H_1|\le|D+F|\le|D|+|F|+\delta$, 
and hence 
\begin{center}
	$|D+H_1|-|D|\le|H_1|+\delta$\quad  as required. 
\end{center}

Assume now that $r\ge65536|H_1|+16\delta$ and
\begin{equation}\label{E4-3}
 |F|>2r+2\delta+5|H_1|.
\end{equation}
Write bars for images under the quotient map $G\to G/H_1$, so that
\[
 \bar G=G/H_1,\quad \bar D=D/H_1,\quad \bar F=F/H_1,
 \quad \text{ and }\quad \bar L=L/H_1.
\]
Set
$\bar r=\lceil r/|H_1|\rceil$. We first show that $\bar F$ is an
aperiodic $\bar r$-atom of $\bar D$. Both $F$ and
$G\setminus(D+F)$ are unions of $H_1$-cosets and have cardinality
at least $r$. Dividing their cardinalities by $|H_1|$ yields
\begin{equation}\label{E4-5}
 |\bar F|\ge\bar r\ge 65536+\frac{16\delta}{|H_1|}\quad \text{ and }\quad |(\bar G)\setminus(\bar D+\bar F)|\ge\bar r\ge 65536+\frac{16\delta}{|H_1|},
\end{equation}
whence $\bar F$ induces a $\bar r$-separation of $\bar D$.
For any set $Y\subset \bar G$ inducing such a separation, its inverse
image $X\subset G$ satisfies
\[
 |X|=|H_1||Y|\ge r\quad \text{ and }\quad |G\setminus(X+D)|
 =|H_1||(\bar G)\setminus(Y+\bar D)|\ge r,
\]
whence $X$ induces an $r$-separation of $D$, and
\[
 |Y+\bar D|-|Y|
 =\frac{|X+D|-|X|}{|H_1|}\ge\frac{\kappa_r(D)}{|H_1|}.
\]
Equality holds for $Y=\bar F$, since $F$ is an $r$-atom of $D$.
It follows from \eqref{e45} that
\begin{equation}\label{E4-6}
 \kappa_{\bar r}(\bar D)
 =|\bar D+\bar F|-|\bar F|
 =\frac{\kappa_r(D)}{|H_1|}
 \le\frac{|D|+\delta}{|H_1|}
 \le|\bar D|+\frac{\delta}{|H_1|}.
\end{equation}
In particular, $\bar F$ is a $\bar r$-fragment of $\bar D$.
A smaller $\bar r$-fragment would have an inverse image that is an
$r$-fragment of $D$ smaller than $F$, contradicting the fact that $F$ is an $r$-atom.  Thus $\bar F$ is a $\bar r$-atom. Moreover, any element
of $\bar G$ stabilizing $\bar F$ has a representative in $G$ stabilizing
$F$. Since $\Stab(F)=H_1$, the stabilizer of $\bar F$ is trivial, whence $\bar F$ is an aperiodic $\bar r$-atom of $\bar D$.
If $\kappa_2(\bar F)\le |\bar F|+\frac{\delta}{|H_1|}$,  we may apply \Cref{l14} (with $K=\bar G$, $S=\bar D$,
$T=\bar F$, $k=\bar r$, and $\eta=\delta/|H_1|$), which implies
\[
 |F|=|H_1||\bar F|
 \le2|H_1|\left\lceil\frac r{|H_1|}\right\rceil+2\delta+3|H_1|
 \le2r+2\delta+5|H_1|,
\]
contrary to \eqref{E4-3}. Thus 
\begin{equation}\label{E4-4}
\kappa_2(\bar F)>|\bar F|+\frac{\delta}{|H_1|}.
\end{equation}

Since $L=\gen F$, we have $\bar L=\gen{\bar F}$.
The inverse image of $\bar L$ in $G$ is $L$, since $H_1\subset L$.
 Assume that  $\bar L=\bar G$. 
 Since $D$ generates $G$ and $H_1$ is proper in $G$, we have $|\bar D|\ge2$.
By \eqref{E4-5}, we also have $|(\bar G)\setminus(\bar D+\bar F)|\ge\bar r\ge2$.
Thus $\bar D$ induces a $2$-separation of $\bar F$, and \eqref{E4-6} implies that
\[
 \begin{aligned}
 \kappa_2(\bar F)
 \le|\bar D+\bar F|-|\bar D|=\kappa_{\bar r}(\bar D)+|\bar F|-|\bar D|
 \le|\bar F|+\frac{\delta}{|H_1|},
 \end{aligned}
\]
a contradiction to \eqref{E4-4}. Thus $\bar L\neq \bar G$, and hence  $L\lneq G$.

Since $H_1<L$, we have $|L|=|H_1||\bar L|$ and
\[
 |H_1||\bar D\cap\bar L|=|(D+H_1)\cap L|
 \le |D\cap L|+|(D+H_1)\setminus D| = |D\cap L|+|D+H_1|-|D|.
\]
By \Cref{c1}, we obtain
$|D\cap L|\le2|C\cap L|+1\le32\sqrt{|L|}+1$.
Combining this with $|D+H_1|-|D|\le|H_1|+\delta$ yields
\[
 \begin{aligned}
 |\bar D\cap\bar L|
 \le\frac{32\sqrt{|L|}+1+|H_1|+\delta}{|H_1|}\le32\sqrt{|\bar L|}+\frac{\delta}{|H_1|}+2.
 \end{aligned}
\]
By \eqref{E4-6}, \eqref{E4-5}, and \eqref{E4-4}, we may apply \Cref{l15}  (with $K=\bar G$, $S=\bar D$,
$T=\bar F$, and $\eta=\delta/|H_1|$), implying that
\[
 |\bar D+\bar L|-|\bar D|\le|\bar L|+\frac{\delta}{|H_1|}.
\]
Taking inverse images, we obtain
\[
 \begin{aligned}
 |D+L|-|D|
 &=|H_1|\bigl(|\bar D+\bar L|-|\bar D|\bigr)+|D+H_1|-|D|\\
 &\le|L|+\delta+|H_1|+\delta
 =|L|+|H_1|+2\delta.
 \end{aligned}
\]

Finally, suppose $|G|>2(|D|+|H_1|+2\delta)$. Since $L\lneq G$, we have $|L|\le|G|/2$.  If $D+L=G$, then
 the bound $|D+L|-|D|\le|L|+|H_1|+2\delta$ would imply
\[
 |G|-|D|\le|L|+|H_1|+2\delta
 \le\frac{|G|}{2}+|H_1|+2\delta,
\]
and hence $|G|\le2(|D|+|H_1|+2\delta)$, a contradiction.
Therefore $D+L\ne G$.
\qedhere[End of \ref{p6}]
\end{proof}

\begin{claim}\label{l16}
If $|D+L|-|D|> |L|+\delta$, then there is a coset $x+L$ of
order two in $G/L$ for which the sets
 $C':=C\setminus(x+L)$ and $D':=C'\cup(-C')\cup\{0\}$
satisfy
$|C\setminus C'|\le16\sqrt{2|L|}$
and
\[
 |D'+L|-|D'|
 \le |L|+\delta+|D\cap(x+L)|-|F|
 \le |L|+\delta+32\sqrt{2|L|}.
\]
\end{claim}
\begin{proof}[Proof of \ref{l16}]
Let $a_0+L,\ldots,a_m+L$ be the distinct cosets of $L$ in $G$ meeting $D$,
where $a_0=0$, and set $D_j=D\cap(a_j+L)$ for $j\in[0,m]$.
Since $0\in F\subset L$, each $D_j+F$ contains $D_j$ and lies
in $a_j+L$, whence in view of $|F|\ge65536+16\delta$, we have
\begin{equation}\label{E4-11}
|D_0+F|-|D_0|\le  \sum_{j=0}^{m}\bigl(|D_j+F|-|D_j|\bigr)
 =|D+F|-|D|\le|F|+\delta\le \frac{17|F|}{16}.
\end{equation}
Since $0\in D_0=D\cap L$, we have $|D_0+F|\ge|F|$ and
\begin{equation}\label{e76}
 \sum_{j=1}^{m}\bigl(|D_j+F|-|D_j|\bigr)=|D+F|-|D|-(|D_0+F|-|D_0|)
 \le\delta+|D_0|.
\end{equation}

If $D_j+F=a_j+L$ for every $j\in[1,m]$, then
\[
 \begin{aligned}
 |D+L|-|D|
 =|L|-|D_0|+\sum_{j=1}^{m}\bigl(|D_j+F|-|D_j|\bigr)\le|L|+\delta,
 \end{aligned}
\]
a contradiction to our assumption.

Otherwise there exists $j\in [1,m]$, say $j=1$, such that $D_1+F\neq a_1+L$.
In particular, $F\ne L$.
For every $j\in[0,m]$ with $D_j+F\ne a_j+L$, the nonempty set $D_j-a_j$ induces a
$1$-separation of $F$ in $L$, whence \Cref{b5}.2 implies 
\begin{equation}\label{e77}
 |D_j+F|-|D_j|\ge\kappa_1(F)\ge|F|/2, \text{ whenever }D_j+F\ne a_j+L.
\end{equation}
Taking $j=1$ in \eqref{e77} and using \eqref{e76}, $|F|\ge65536+16\delta$, we obtain
\begin{equation}\label{e78}
 |D_0|\ge \sum_{j=1}^{m}\bigl(|D_j+F|-|D_j|\bigr)-\delta\ge |D_1+F|-|D_1|-\delta\ge |F|/2-\delta>|F|/4.
\end{equation}

We next show that $|L\setminus (D_0+F)|\ge 2$.
Suppose instead that $|L\setminus(D_0+F)|\le1$. By \Cref{c1}, we have
$|D_0|\le2|C\cap L|+1\le32\sqrt{|L|}+1$. Combining this with \eqref{E4-11} implies 
\[
 |L|\le|D_0+F|+1
 \le|F|+\delta+|D_0|+1
 \le|F|+\delta+32\sqrt{|L|}+2.
\]
If $|L|\ge2|F|$, then $|L|\ge131072$ and
$32\sqrt{|L|}+2\le|L|/8$. Since $16\delta\le|F|$, this would imply
\[
 \frac78|L|\le\frac98|F|
 \quad \text{ and hence }\quad |L|\le\frac97|F|<2|F|,
\]
a contradiction. Thus $|L|<2|F|$, which implies
 $|D_0|\le32\sqrt{2|F|}+1\le|F|/4$,
contrary to \eqref{e78}. Therefore $D_0+F$ is a
proper subset of $L$ with $|L\setminus (D_0+F)|\ge 2$.

If there exists $j\in [2,m]$, say $j=2$, such that $D_2+F\neq a_2+L$, then
 \eqref{e77} and \eqref{E4-11} imply $3|F|/2\le \sum_{i=0}^2(|D_i+F|-|D_i|)\le \sum_{j=0}^{m}\bigl(|D_j+F|-|D_j|\bigr)\le (17|F|)/16$, a contradiction. Thus  
 \[
 D_j+F=a_j+L\quad \text{ for every }j\in [2,m].
 \]

We claim that $a_1+L=-a_1+L$. Otherwise, since $D=-D$, the coset
$-a_1+L$ also meets $D$ and is distinct from both $L$ and $a_1+L$.
Thus $(D\cap(-a_1+L))+F=-a_1+L$. Since this coset is indexed
by an integer in $[2,m]$, \eqref{e77} and \eqref{E4-11} imply
\[
 \begin{aligned}
 |L|-|D\cap(-a_1+L)|
 &\le\sum_{j=2}^{m}\bigl(|D_j+F|-|D_j|\bigr)\\
 &=|D+F|-|D|-(|D_0+F|-|D_0|)-(|D_1+F|-|D_1|)\\
 &\le|F|+\delta-\frac{|F|}{2}-\frac{|F|}{2}=\delta.
 \end{aligned}
\]
Since $D=-D$, we obtain
 $|D_1|=|D\cap(-a_1+L)|\ge|L|-\delta$.
As $|F|>\delta$, it follows that $|D_1|+|F|>|L|$, whence $D_1\cap (y-F)\neq\emptyset$ 
for each $y\in a_1+L$, implying $a_1+L\subset D_1+F$, a  contradiction to  the
assumption $D_1+F\ne a_1+L$. Therefore  $a_1+L=-a_1+L$, which means that
\begin{center}
	$a_1+L$ has order two in $G/L$.
\end{center}
Set $C'=C\setminus(a_1+L)$ and $D'=C'\cup(-C')\cup\{0\}$.
Since $a_1+L=-a_1+L$ and $0\notin a_1+L$, we have
$ D'=D\setminus (a_1+L)$.
For every $j\in[2,m]$, we have $D_j+F=a_j+L$. Consequently,
it follows from \eqref{e76} that
\[
 \begin{aligned}
 |D'+L|-|D'|
 &=|L|-|D_0|+\sum_{j=2}^{m}\bigl(|D_j+F|-|D_j|\bigr)\\
 &\le|L|-|D_0|+\delta+|D_0|-(|D_1+F|-|D_1|)\\
 &\le|L|+\delta+|D_1|-|F|.
 \end{aligned}
\]
It remains to show $|D_1|-|F|\le 32\sqrt{2|L|}$ and $|C\setminus C'|\le 16\sqrt{2|L|}$.
Since $a_1\notin L$ and $2a_1\in L$, the set $L\cup(a_1+L)$ is
a subgroup of order $2|L|$. Applying \Cref{c1} to this subgroup yields
\[
 |C\setminus C'|=|C\cap(a_1+L)|
 \le|C\cap\bigl(L\cup(a_1+L)\bigr)|\le16\sqrt{2|L|}.
\]
Moreover, since 
 $D_1=\bigl(C\cap(a_1+L)\bigr)\cup\bigl(-(C\cap(a_1+L))\bigr)$, we have
 $$|D_1|-|F|\le  |D_1|\le2|C\cap(a_1+L)|\le32\sqrt{2|L|}.$$
\qedhere[End of \ref{l16}]
\end{proof}

\begin{claim}\label{p8}
Suppose there exists a proper symmetric rank-one
coset progression $R$ with 
$F\subset R\subset L$ such that
\[
 12|R|^3<|D|,\quad 64\sqrt{|R|}<|F|-2\delta-2, \text{ and }\  2|R|(|D|+1)<|L|.
\]
Then there exist a subgroup $H<L$ with $|H|\le|R|$, an element $t\in L$ with $\gen{H,t}=L$, an
element $z\in G$, and integers $a\le b$ with $b-a<|L/H|/2$, such that
the set
$P:=z+[a,b]t+H$ satisfies 
\begin{center}
	$P=-P$, \quad 
	$|D\setminus P|\le6|R|^3$,\,  and \,  $|P\setminus D|\le30|R|^5$.
\end{center}
Furthermore,
if $0\in P$, then $P=H+[-v_1,v_1]t$ for some integer $v_1\ge0$.
\end{claim}
\begin{proof}[Proof of \ref{p8}]
We distinguish five steps.

\medskip\noindent\textit{Step 1. Construction of $H$ and $t$.}
We construct $H$ and $t$ so that translations by $t$ and by
any element of $H$ can be estimated using translations by elements of $F$.
Write
\[
 R=H_0+[-v_0,v_0]g,
\]
where $H_0$ is a subgroup of $L$, $g\in L$, and $v_0\ge1$ is
an integer. 
Define the homomorphism
\[
 \varphi_0:\Z\oplus H_0\longrightarrow L,
 \quad \text{ by }\quad \varphi_0(i,x)=ig+x.
\]
The properness of $R$ implies that $\varphi_0$ is injective on
$[-v_0,v_0]\times H_0$. Since $F\subset R$, each element of $F$ has a unique preimage
in $[-v_0,v_0]\times H_0$. Let $K_0<\Z\oplus H_0$ be the subgroup
generated by these preimages. We have $\varphi_0(K_0)=L$, because $F$
generates $L$.

The hypothesis $|L|>2|R|(|D|+1)$ implies $|L|>|R|$.
Thus $K_0\not\subset\{0\}\oplus H_0$, since otherwise
$L\subset H_0$, contrary to $|L|>|R|\ge|H_0|$. We obtain
\[
 \{i\in\Z:(i,h)\in K_0\text{ for some }h\in H_0\}=a_0\Z
\]
for some integer $a_0\ge1$. Choose $u\in K_0\cap(\{a_0\}\times H_0)$.
Set
\[
 H=\{h\in H_0:(0,h)\in K_0\},
\]
and set $g_1=\varphi_0(u)$. Since $K_0$ is a subgroup, it follows that
$H$ is a subgroup of $H_0$ and hence of $L$.
For every $(ia_0,h)\in K_0$, we have
\[
 (ia_0,h)-iu\in K_0\cap(\{0\}\oplus H_0)=\{0\}\oplus H.
\]
Consequently,
\[
 K_0=\Z u\oplus(\{0\}\oplus H),\quad
 L=\gen{H,g_1},\quad \text{ and }\quad |H|\le|H_0|\le|R|,
\]
where the equality $L=\gen{H,g_1}$ follows from $\varphi_0(K_0)=L$.
In particular, $H<L$, since $|H|\le|R|<|L|$.
For each $f\in F$, let $\widetilde f\in[-v_0,v_0]\times H_0$
be its unique preimage under $\varphi_0$. The decomposition of $K_0$ determines unique
$i\in\Z$ and $h\in H$ such that $\widetilde f=iu+(0,h)$.
Write $u=(a_0,h_u)$, where $h_u\in H_0$. Then
 $\widetilde f=(ia_0,ih_u+h)\in[-v_0,v_0]\times H_0$, 
which implies 
\[
 |i|a_0\le v_0\quad \text{ and hence }\quad
 |i|\le\lfloor v_0/a_0\rfloor.
\]
Set $v=\lfloor v_0/a_0\rfloor$. Since  $g_1=\varphi_0(u)=a_0g+h_u$ and $f=\varphi_0(\widetilde f)=ia_0g+ih_u+h=ig_1+h$, it follows that
\[
 F\subset [-v,v]g_1+H.
\]
Moreover, $v\ge1$, since $v=0$ would imply $F\subset H$ and
$L=\gen F\subset H$, contrary to $|L|>|R|\ge|H|$.
Since $a_0\ge1$ and $H\subset H_0$, we also have
\[
 (2v+1)|H|\le(2v_0+1)|H_0|=|R|.
\]
We now use this decomposition to lift $F$ to $\Z\oplus H$.
The decomposition of $K_0$ induces an isomorphism
\[
 (i,h)\mapsto iu+(0,h)
\]
from $\Z\oplus H$ onto $K_0$. Its composition with $\varphi_0$ is
the homomorphism
\[
 \varphi:\Z\oplus H\longrightarrow L,
 \quad \text{ defined by }\ \varphi(i,h)=ig_1+h.
\]
Indeed, $\varphi(i,h)=\varphi_0\bigl(iu+(0,h)\bigr)
=i(a_0g+h_u)+h=ig_1+h$.

Let $\widetilde F$ consist of the pairs $(i,h)\in\Z\oplus H$
for which $iu+(0,h)=\widetilde f$ for some $f\in F$. The bound on $|i|$ proved above implies
$\widetilde F\subset[-v,v]\times H$. It follows from $K_0=\gen{\{\widetilde f\colon f\in F\}}$ that
$\gen{\widetilde F}=\Z\oplus H$. Moreover, $\varphi$ restricts
to a bijection from $\widetilde F$ onto $F$.

For every $b\in\Z\oplus H$, let $j_b$ be the unique integer such that
\[
 b\in\{j_b\}\times H.
\]
In particular, $j_{b+b'}=j_b+j_{b'}$ and $j_{-b}=-j_b$.

We identify $H$ with $\{0\}\oplus H$. 
To construct $t$, we seek an element $\widetilde t$ with $j_{\widetilde t}=1$ that is a sum of few elements of $\widetilde F\cup(-\widetilde F)$.
Since $\langle j_b:b\in\widetilde F\rangle=\Z$, choose
$x_1\in\widetilde F\cup(-\widetilde F)$ with $j_{x_1}>0$.
Then $1\le j_{x_1}\le v$. Since the residue classes $j_b+j_{x_1}\Z$, with $b\in\widetilde F$,
generate $\Z/j_{x_1}\Z$, we may choose a  sequence $\widetilde S=b_1\cdot\ldots\cdot b_{|\widetilde S|}$ over $\widetilde F$ such that $(j_{b_1}+j_{x_1}\Z)\cdot\ldots\cdot (j_{b_{|\widetilde S|}}+j_{x_1}\Z)$ is zero-sum free over $\Z/j_{x_1}\Z$ and  
\[
\sum_{i=1}^{|\widetilde S|} j_{b_i}\equiv 1 \pmod {j_{x_1}}\,,
\]
whence $|\widetilde S|\le j_{x_1}-1$. Let $y_0=\sigma(\widetilde S)$ 
(take $y_0=0$, when $j_{x_1}=1$). Then
\[
 j_{y_0}\equiv1\pmod{j_{x_1}},\quad |j_{y_0}|\le(j_{x_1}-1)v,
 \quad \text{ and }\quad
 \left|\frac{1-j_{y_0}}{j_{x_1}}\right|\le\frac{1+(j_{x_1}-1)v}{j_{x_1}}\le v+1,
\]
whence the element
\[
 \widetilde t:=y_0+\frac{1-j_{y_0}}{j_{x_1}}x_1
\]
satisfies $j_{\,\widetilde t}=1$. The correction term is a sum of
$\left|(1-j_{y_0})/j_{x_1}\right|$ copies of $x_1$ or $-x_1$,
according to its sign. Thus $\widetilde t$ is the sum of a sequence over
$\widetilde F\cup(-\widetilde F)$ of length at most
\[
|\widetilde S|+\left|\frac{j_{y_0}-1}{j_{x_1}}\right|
\le(j_{x_1}-1)+(v+1)=j_{x_1}+v\le2v+1.
\]
Set $t=\varphi(\widetilde t)$. Applying $\varphi$ to the preceding
expression, and using $\varphi(\widetilde F)=F$, we obtain
\begin{equation}\label{e-t-short}
 \text{$t$ is a sum of at most $2v+1$ elements of $F\cup(-F)$.}
\end{equation}
Since
$\widetilde t\in\{1\}\times H$, we have
\[
 t-g_1\in H,\quad it+H=ig_1+H\text{ for every }i\in\Z,
 \quad \text{ and }\quad L=\gen{H,t}.
\]

To complete the construction, we exhibit generators of $H$ that also use
few elements of $\widetilde F\cup(-\widetilde F)$. For $x\in\widetilde F$, we have
\[
 x-j_x\widetilde t\in H
 \quad \text{ and }\quad
 1+|j_x|(2v+1)\le1+v(2v+1)\le4v^2.
\]
Thus $x-j_x\widetilde t$ is a sum of at most $4v^2$ elements of
$\widetilde F\cup(-\widetilde F)$. Applying $\varphi$, we obtain
\begin{equation}\label{e-H-short}
 \begin{gathered}
 \text{For every $x\in\widetilde F$, $\varphi(x-j_x\widetilde t)$ is a sum of}\\
 \text{at most $4v^2$ elements of $F\cup(-F)$.}
 \end{gathered}
\end{equation}
Moreover, since $\widetilde t\in\gen{\widetilde F}$ and
$x=j_x\widetilde t+(x-j_x\widetilde t)$ for every $x\in\widetilde F$, we have
\[
 \Z\oplus H
 =\gen{\widetilde{F}}=\left\langle\widetilde t,\ x-j_x\widetilde t:
 x\in\widetilde F\right\rangle.
\]
Since $j_b=0$ for $b\in H$ and $j_{\widetilde t}=1$, we have $\langle x-j_x\widetilde t:x\in\widetilde F\rangle=H$.
Since $\varphi((0,h))=h$ for every $h\in H$, we also have
\begin{equation}\label{e-H-generators}
 \left\langle\varphi(x-j_x\widetilde t):x\in\widetilde F\right\rangle=H.
\end{equation}

\medskip\noindent\textit{Step 2. Expansion estimates in $\Z\oplus H$.}
We establish two expansion estimates needed for the lifts of the subsets in the partition of $D$ constructed in Step 3.
Set
\[
 w=\max_{b\in\widetilde F}j_b-\min_{b\in\widetilde F}j_b,
 \qquad \omega=w|H|,\qquad b_0=|F|+\delta,
 \quad \text{ and }\quad t_0=2(b_0+\omega)\omega^2+|H|.
\]
For a finite nonempty set $X\subset\Z\oplus H$, we define
\[
 b_X:=|X+\widetilde F|-|X|.
\]
We will prove that
\begin{equation}\label{e31}
 |X|>\omega^2b_X\quad\Longrightarrow\quad b_X\ge\omega.
\end{equation}
For symmetric $X$, we will also prove the stronger estimate
\begin{equation}\label{e32}
 b_X\ge\omega+|H|-|X\cap H|,
\end{equation}
provided that $b_X\le b_0$ and $|X|>t_0$.
We use the same definition of $\lambda_X$ in $\Z\oplus H$ and 
the subadditivity inequality in \eqref{e9}, which remains valid because $X$ is finite.

To prove these estimates, we translate $\widetilde F$ so that $j_b\ge0$ for every element $b$ of the translated set.
Since $\langle j_b:b\in\widetilde F\rangle=\Z$ and
$\widetilde F\subset[-v,v]\times H$, we have
\[
 1\le w\le2v\quad \text{ and }\quad
 |F|\le(w+1)|H|\le2w|H|.
\]
Choose $x_0\in\widetilde F$ with
$j_{x_0}=\min_{b\in\widetilde F}j_b$, and set $F_1=\widetilde F-x_0$.
Then
\[
 0\in F_1,\quad 0\le j_b\le w\text{ for every }b\in F_1,
 \quad \text{ and }\quad \gen{F_1}=\Z\oplus H.
\]
Indeed, since $0\in\widetilde F$, we have $-x_0\in F_1$, and hence
$\gen{F_1}=\gen{\widetilde F}=\Z\oplus H$.
Choose $s\in F_1$ with $j_s=w$. Since
$|X+F_1|=|X+\widetilde F|$, we have $b_X=|X+F_1|-|X|$.
 Since $j_s=w$, every $\gen s$-coset has a unique
representative in $[0,w-1]\times H$. Therefore
\[
 |(\Z\oplus H)/\gen s|=w|H|=\omega.
\]
Since $\langle F_1\rangle =\Z\oplus H$, every element of $(\Z\oplus H)/\gen s$ has the form $\sigma(T)+\gen s$, where $T$ is some sequence over $F_1$ of length $\le \omega-1$. For the zero element of the quotient, we take the trivial sequence.

Suppose a coset $V$ of $\gen s$ is disjoint from $X$.
For each coset $U$, there exists a sequence $T$ over $F_1$ of length $|T|\le \omega-1$ such that  $U+\sigma(T)=V$. Consequently,
\[
 (X\cap U)+\sigma(T)\subset(X+\sigma(T))\setminus X.
\]
For every $f\in F_1$, we have $\lambda_X(f)\le b_X$, since $0\in F_1$ and
$(X+f)\setminus X\subset(X+F_1)\setminus X$.
Subadditivity in \eqref{e9} therefore implies
\[
 |X\cap U|=|(X\cap U)+\sigma(T)|\le\lambda_X(\sigma(T))\le(\omega-1)b_X.
\]
Summing over the $\omega$ cosets, we obtain
\begin{equation}\label{e30}
 |X|=\sum_U|X\cap U|\le\omega(\omega-1)b_X, \quad \text{ whenever there exists a coset of $\gen s$ disjoint from $X$}.
\end{equation}

Now we are ready to prove \eqref{e31}. Suppose $|X|>\omega^2b_X$. Then \eqref{e30} implies that every 
$\gen s$-coset meets $X$. For each coset $U$, choose $b\in X\cap U$ maximizing $j_b$.
Since $j_{b+s}=j_b+w>j_b$ and $b+s\in U$, maximality implies
$b+s\notin X$. Thus each coset contains an element of $(X+s)\setminus X$,
and elements from distinct cosets are distinct. Since $0,s\in F_1$, we obtain
\[
 b_X\ge\lambda_X(s)\ge\omega,
\]
which proves \eqref{e31}.

We next prove \eqref{e32}. Suppose $X=-X$, $b_X\le b_0$, and
$|X|>t_0$. Set
\[
 X_+=\{b\in X:j_b>0\}\quad \text{ and }\quad
 X_-=\{b\in X:j_b<0\}.
\] Since $|X\cap H|\le|H|$, symmetry implies
\begin{equation}\label{step-1}
 |X_+|=|X_-|=\frac{|X|-|X\cap H|}{2}\ge \frac{|X|-|H|}{2}>\frac{t_0-|H|}{2}
 =(b_0+\omega)\omega^2\ge (b_X+\omega)\omega^2.
\end{equation}
Since $0\le j_b\le w$ for every $b\in F_1$, we have
\[
 (X_++F_1)\setminus X_+\subset(X+F_1)\setminus X
\]
and
\[
 (X_-+F_1)\setminus X_-
 \subset\bigl((X+F_1)\setminus X\bigr)\cup([0,w-1]\times H).
\]
It follows that
\[
 |X_++F_1|-|X_+|\le b_X \quad \text{ and }\quad
 |X_-+F_1|-|X_-|\le b_X+w|H|=b_X+\omega.
\]
Together with \eqref{step-1}, these bounds allow us to apply \eqref{e30}
separately to $X_+$ and $X_-$, showing that every
$\gen s$-coset contains a point of each set.

 In each coset, choose
$x\in X$ maximizing $j_x$. Then $x+s\notin X$, so the $\omega$ cosets
contribute $\omega$ distinct points to $(X+s)\setminus X$.
All these points have positive $j$-values, since every coset meets $X_+$. 

For each $b\in H\setminus X$, choose $x\in X_-\cap(b+\gen s)$
maximizing $j_x$. Since $j_b=0$ and $j_s=w$, the integer $j_x$ is a
negative multiple of $w$, so $j_{x+s}\le0$. If $j_{x+s}<0$, maximality
implies $x+s\notin X$; if $j_{x+s}=0$, then $x+s=b\notin X$.
Thus $x+s$ is an additional element of $(X+s)\setminus X$ with nonpositive $j$-value.
Distinct elements of $H$ lie in distinct $\gen s$-cosets since $H\cap \gen s=\{0\}$, so these
additional points are also distinct. Consequently,
$(X+s)\setminus X$ contains at least $|H\setminus X|$ elements with nonpositive $j$-value. 

Since $0,s\in F_1$, adding these two disjoint contributions yields 
\[
 b_X\ge |(X+s)\setminus X|\ge \omega+|H|-|X\cap H|,
\]
which proves \eqref{e32}.

\medskip\noindent\textit{Step 3. Construction of the symmetric progression $P$.}
We partition $D$ into subsets such that the sets $X+F$, as $X$ ranges over this partition, are pairwise disjoint.
We then show that exactly one subset in the partition has more than $t_0$ elements
and define $P$ as the union of the first and last $H$-cosets meeting that subset and all intervening $H$-cosets.

Fix an $L$-coset $z_1+L$ meeting $D$. Since $L=\gen{H,t}$,
its $H$-cosets are $z_1+it+H$, indexed by $i$ modulo $|L/H|$.
Consider only the indices for which $D\cap(z_1+it+H)\ne\emptyset$.
By the hypothesis on $|L|$ and the bound $(2v+1)|H|\le|R|$, we have
\[
 |L/H|>2(2v+1)(|D|+1)>2w|D|.
\]
Among these indices, at least one pair of successive indices in cyclic
order has cyclic difference greater than $w$. Otherwise, the at most
$|D|$ cyclic differences would sum to at most $w|D|$, whereas their
sum is $|L/H|$.
Choose increasing integer representatives $n_1<\cdots<n_m$ for these
indices, starting immediately after a cyclic gap greater than $w$, which means that 
\[
 n_1+|L/H|-n_m>w.
\]
Choose $0=r_0<r_1<\cdots<r_k=m$ so that
\[
 \{r_1,\ldots,r_{k-1}\}
 =\{r\in[1,m-1]:n_{r+1}-n_r>w\}.
\]
For $j\in[1,k]$, define
\[
 X_j=D\cap\bigcup_{r=r_{j-1}+1}^{r_j}(z_1+n_rt+H).
\]
Thus
\[
 D\cap(z_1+L)=\bigsqcup_{j=1}^k X_j,
 \qquad \text{ with } n_{r+1}-n_r\le w
  \text{ for every }r_{j-1}+1\le r<r_j.
\]
Repeating this construction in every $L$-coset meeting $D$ partitions $D$.

The partition is determined by the cyclic differences greater than $w$,
so it does not depend on the choice of the starting gap. Since $D=-D$,
negation permutes its subsets by reversing cyclic order and preserving
these differences. For each subset $X_j$, write
$i_1=n_{r_{j-1}+1}$ and $i_2=n_{r_j}$. Then
\[
 i_2-i_1
 =\sum_{r=r_{j-1}+1}^{r_j-1}(n_{r+1}-n_r)
 \le w(r_j-r_{j-1}-1)
 \le w(|D|-1)<|L/H|/2.
\]

We now transfer the estimates from Step 2 to the subsets in this partition.
For a subset $X\subset z_1+L$ in the partition, let
$\widetilde X\subset[i_1,i_2]\times H$ be the preimage of $X-z_1$
under $\varphi$ restricted to this range. This is possible because
$it+H=ig_1+H$. By the definition $w=\max_{b\in\widetilde F}j_b-\min_{b\in\widetilde F}j_b$ in Step 2, we obtain
\[
 \max_{b\in\widetilde X+\widetilde F}j_b
 -\min_{b\in\widetilde X+\widetilde F}j_b
 \le(i_2-i_1)+w\le w|D|<|L/H|,
\]
whence the map $\varphi$ is injective on both $\widetilde X$ and
$\widetilde X+\widetilde F$. Consequently,
\[
 |X+F|-|X|=|\widetilde X+\widetilde F|-|\widetilde X|=b_{\widetilde X}.
\]
The sets $X+F$, as $X$ ranges over the partition, are pairwise disjoint. In fact, for subsets
in different $L$-cosets this follows from $F\subset L$; for subsets
in the same $L$-coset, the cyclic differences of  indices defining distinct subsets are more than $w$, whereas the
difference between the largest and smallest $j_b$, $b\in\widetilde F$,
is $w$. Therefore
\begin{equation}\label{f1}
 \sum_{X\text{ in the partition}}(|X+F|-|X|)
 =|D+F|-|D|\le b_0.
\end{equation}
In particular, $b_{\widetilde X}\le b_0$ for every subset $X$ in the partition, since
$0\in F$ makes every summand nonnegative.

There are at most two subsets in the partition. Indeed, the $j_b$-values on
$\widetilde X+\widetilde F$ range over an interval of length at most
$w|D|<|L/H|/2$, so $X+F$ does not fill its $L$-coset.
Since $F$ generates $L$, \Cref{b5}.2 implies
$|X+F|-|X|\ge|F|/2$. In view of \eqref{delta},  three subsets in the partition would therefore imply
\[
 \frac{3|F|}{2}\le|D+F|-|D|\le b_0=|F|+\delta<\frac{3|F|}{2},
\]
a contradiction.

We next show that exactly one subset in the partition has more than $t_0$ elements.
Since $|F|\le|R|$, $\omega\le|R|$, $|H|\le|R|$, and
$b_0<3|F|/2$, we have
\begin{equation}\label{f2}
 t_0=2(b_0+\omega)\omega^2+|H|
 <5|R|^3+|R|\le6|R|^3.
\end{equation}
If every subset in the partition had at most $t_0$ elements, then
\[
 |D|\le2t_0\le12|R|^3<|D|,
\]
a contradiction. Thus at least one subset in the partition has more than $t_0$ elements.

Suppose both subsets in the partition have more than $t_0$ elements, and denote the
one containing zero by $X_0$. Since negation permutes the subsets in this partition
and fixes zero, $X_0=-X_0$. We justify that its lift $\widetilde{X_0}$ can also be chosen
symmetric. Since $0\in X_0$, the subset $X_0$ lies in $L$.
Consider the residues $i$ modulo $|L/H|$
for which
\[
 X_0\cap(it+H)\ne\emptyset.
\]
By the construction of the partition, these residues have increasing
integer representatives whose largest and smallest values differ by
less than $|L/H|/2$. Consequently, the cyclic difference from the last
residue back to the first is greater than $|L/H|/2$. This is the unique
cyclic difference greater than $|L/H|/2$, since all cyclic differences
sum to $|L/H|$.

Since $X_0=-X_0$, negation preserves the set of residues and reverses
their cyclic order. It therefore preserves this unique largest cyclic
difference and exchanges the two residues on either side of it.
Choose integer representatives $\alpha\le0\le\beta$ for these two
residues so that every residue corresponding to $X_0$ is represented
in $[\alpha,\beta]$ and $\beta-\alpha<|L/H|/2$. This is possible
because the zero residue corresponds to $X_0$. The exchange of the
two residues under negation implies
\[
 \alpha+\beta\equiv0\pmod{|L/H|},\qquad
 |\alpha+\beta|\le\beta-\alpha<|L/H|/2.
\]
Thus $\alpha=-\beta$. Define $\widetilde X_0$ as the preimage of $X_0$
under $\varphi$ restricted to $[\alpha,\beta]\times H$. This range is
symmetric, and $\varphi$ is injective on it. Since $X_0=-X_0$, we obtain
$\widetilde X_0=-\widetilde X_0$.

For both lifts $\widetilde{X}$,  we have $|\widetilde X|>t_0>\omega^2b_0$ and   $b_{\widetilde X}\le b_0$ by  \eqref{f1}. To compare the resulting bounds with $b_0$, note that \Cref{c1} and
the hypothesis on $|F|$ imply
\[
 |D\cap H|\le32\sqrt{|H|}+1
 \le32\sqrt{|R|}+1
 <|F|/2-\delta\le\omega-\delta.
\]
We now apply \eqref{e32} to $\widetilde X_0$ and \eqref{e31} to the
other lift. Since $|X_0\cap H|\le|D\cap H|$ and
$|F|\le(w+1)|H|=\omega+|H|$, these estimates imply
\[
 \begin{aligned}
 |D+F|-|D|
 \ge 2\omega+|H|-|X_0\cap H|\ge |F|+\omega-|D\cap H|>|F|+\delta=b_0,
 \end{aligned}
\]
contrary to \eqref{f1}. 

Therefore exactly one subset in the partition has more
than $t_0$ elements, and negation fixes it.
Choose $z\in G$ and integers $a\le b$ so that $z+at+H$ and $z+bt+H$
are the first and last $H$-cosets meeting this subset in the chosen order.
Set $P=z+[a,b]t+H$.
We have $b-a<|L/H|/2$. The cyclic difference from the last index $b$ back to the first
index $a$ is $|L/H|-(b-a)>|L/H|/2$. Every other cyclic difference
between successive indices of $H$-cosets meeting this subset is at most
$b-a<|L/H|/2$. Thus the shortest consecutive list of $H$-cosets
containing the subset is uniquely determined: it starts at $z+at+H$
and ends at $z+bt+H$. Its union is $P$. Negation preserves the subset
and reverses the order of the cosets, so $-P$ is also the union of a
shortest such list. By uniqueness, $P=-P$.
Every element of $D$ outside $P$ belongs to the other subset in the partition, if one
exists. That subset has at most $t_0$ elements, and \eqref{f2} implies
\[
 |D\setminus P|\le t_0\le6|R|^3.
\]

\medskip\noindent\textit{Step 4. Bounding the elements missing from $P$.}
We prove $|P\setminus D|\le30|R|^5$ by counting separately the elements
in $H$-cosets disjoint from $D$ and those missing from $H$-cosets meeting $D$.
We begin with bounds for $\lambda_D(t)$ and $\lambda_D(y)$, $y\in H$.

Since $0\in F$ and $|D+F|-|D|\le b_0$, we have
\[
 \lambda_D(x)\le b_0\qquad \text{ for every }x\in F.
\]
By \eqref{e-t-short}, we obtain that $t$ is a sum of at most $2v+1$ elements of $F\cup(-F)$.
By \eqref{e-H-generators}, for every $y\in H$ we may choose a zero-sum free sequence
$T$ over $\{\varphi(x-j_x\widetilde t):x\in\widetilde F\}$ with
$\sigma(T)=y$, whence
$|T|\le|H|-1$. By \eqref{e-H-short}, each term of $T$ is a sum of at
most $4v^2$ elements of $F\cup(-F)$. Thus $y$ is a sum of at most
$4v^2(|H|-1)$ elements of $F\cup(-F)$. In view of $b_0<3|F|/2$, $|F|\le|R|$, $|H|\le|R|$, and
$(2v+1)|H|\le|R|$, 
symmetry and subadditivity in \eqref{e8}--\eqref{e9}
therefore imply
\begin{equation}\label{f3}
 \lambda_D(t)\le(2v+1)b_0\le\frac32|R|^2,
 \quad \text{ and }\quad 
 \lambda_D(y)\le4v^2(|H|-1)b_0\le6|R|^4\quad\text{for every }y\in H.
\end{equation}

To count the missing elements in cosets meeting $D$, let
$U_1,\ldots,U_m$ be the distinct $H$-cosets meeting $D$, and set
$d_i=|D\cap U_i|$ for every $i\in[1,m]$. Each ordered pair
of elements of $D$ in the same $H$-coset contributes once to the sum
on the left below, so
\[
 \sum_{y\in H}|D\cap(D+y)|=\sum_i d_i^2.
\]
Since $\sum_i d_i=|D|$ and
$\lambda_D(y)=|D|-|D\cap(D+y)|$, it follows from \eqref{f3} that 
\begin{equation}\label{f4}
 \sum_i d_i\left(1-\frac{d_i}{|H|}\right)
 =\frac1{|H|}\sum_{y\in H}\lambda_D(y)\le6|R|^4.
\end{equation}
For $d_i\le|H|/2$, the corresponding summand is at least $d_i/2$;
for $d_i>|H|/2$, it is at least $(|H|-d_i)/2$. Consequently,
\[
 \sum_{d_i\le|H|/2}d_i\le12|R|^4
 \quad\text{ and }\quad 
 \sum_{d_i>|H|/2}(|H|-d_i)\le12|R|^4.
\]
We now count the elements of $P\setminus D$ in $H$-cosets meeting $D$.
For $1\le d_i\le|H|/2$, the preceding bound implies
\[
 \bigl|\{i:1\le d_i\le|H|/2\}\bigr|
 \le\sum_{d_i\le|H|/2}d_i\le12|R|^4.
\]
Each such coset contains $|H|-d_i\le|H|\le|R|$ elements outside $D$,
so those contained in $P$ contribute at most $12|R|^5$ elements to
$P\setminus D$. For $d_i>|H|/2$, the preceding bound on
$\sum_{d_i>|H|/2}(|H|-d_i)$ directly implies that the cosets contained
in $P$ contribute at most $12|R|^4$ elements to $P\setminus D$.

It remains to count the elements in $H$-cosets contained in $P$ and
disjoint from $D$. Let $i<j$ be successive indices among those $k\in[a,b]$ satisfying
$D\cap(z+kt+H)\ne\emptyset$, and suppose $j-i\ge2$. Thus
\[
 D\cap(z+it+H)\ne\emptyset\quad\text{ and }\quad 
 D\cap(z+jt+H)\ne\emptyset,
\]
whereas
\[
 D\cap(z+kt+H)=\emptyset\quad\text{for every integer }i<k<j.
\]
Since the cosets corresponding to $i$ and $j$ meet the same subset
of the partition in Step 3, we have $j-i\le w$.

For each such pair $i<j$, choose $x\in D\cap(z+it+H)$.
The next coset $z+(i+1)t+H$ is disjoint from $D$, so
\[
 x+t\in\bigl(z+(i+1)t+H\bigr)\cap\bigl((D+t)\setminus D\bigr).
\]
Different pairs have different first indices $i$. The resulting
cosets $z+(i+1)t+H$ are distinct, since their indices lie in
$[a,b]$ and $b-a<|L/H|$. Therefore the chosen elements $x+t$ are distinct,
and the number of such pairs is at most
$|(D+t)\setminus D|=\lambda_D(t)$.

The first and last $H$-cosets of $P$ meet $D$. Consequently, every
$H$-coset in $P$ disjoint from $D$ has its index strictly between
exactly one of the pairs considered above. Each pair has
$j-i-1<w$ such indices. Thus the number of $H$-cosets in $P$ disjoint
from $D$ is at most $w\lambda_D(t)$, and their union contains at most
\[
 |H|w\lambda_D(t)\le\frac32|R|^4
\]
elements, by \eqref{f3} and $w|H|=\omega\le|R|$.
Adding this bound to the two bounds for cosets meeting $D$, we conclude that
\[
 |P\setminus D|
 \le\frac32|R|^4+12|R|^5+12|R|^4
 \le30|R|^5.
\]

\medskip\noindent\textit{Step 5. The form of $P$ when $0\in P$.}
Suppose $0\in P$. Choose $i_0\in[a,b]$ with $0\in z+i_0t+H$.
Then $z+H=-i_0t+H$. Setting $\alpha=a-i_0$ and $\beta=b-i_0$, we obtain
\[
 P=[\alpha,\beta]t+H,\qquad
 \alpha\le0\le\beta,\quad \text{ and }\quad 
 \beta-\alpha=b-a<|L/H|/2.
\]
The coset $\alpha t+H$ is the unique coset in $P$ whose predecessor
under translation by $-t$ is not in $P$. Similarly, $\beta t+H$ is
the unique coset in $P$ whose successor under translation by $t$
is not in $P$. Since $P=-P$, the coset $-\alpha t+H$ belongs to $P$,
whereas $(1-\alpha)t+H$ does not, because its negative
$(\alpha-1)t+H$ is outside $P$. Thus $-\alpha t+H$ is the unique
coset in $P$ whose successor is outside $P$, and hence
\[
 -\alpha t+H=\beta t+H,
 \qquad\text{so}\qquad
 \alpha+\beta\equiv0\pmod{|L/H|}.
\]
On the other hand, $\alpha\le0\le\beta$ implies
\[
 |\alpha+\beta|\le\beta-\alpha<|L/H|/2.
\]
The only multiple of $|L/H|$ satisfying this inequality is zero.
Thus $\alpha=-\beta$. Set $v_1=\beta\ge0$. Then
\[
 P=H+[-v_1,v_1]t,
\]
as required.
\qedhere[End of \ref{p8}]
\end{proof}

\medskip

\begin{claim}\label{p4}
Let $C'\subset C$, let $D'=C'\cup(-C')\cup\{0\}$,
and let $\delta_0\ge0$. Suppose a subgroup $H<G$ satisfies
\[
 |D'+H|\le|D'|+|H|+\delta_0, \quad 
 |H|\ge\max\{2^{14},8(\delta_0+1)\}, \quad \text{and\quad  $D'/H$ is a Vosper set in $G/H$}, 
\]
and suppose a positive integer $a$ satisfies
$ |H|\le a\le|D'|$ and $2a\le |D'/H||H|$.
Then every nonempty proper subset $X\subsetneq G$ satisfies
\[
 \max_{x\in C'}\lambda_X(x)
 \ge a-\frac{3a^2}{\min\{|X|,|G\setminus X|\}}.
\]
\end{claim}
\begin{proof}[Proof of \ref{p4}]
Since $D'=C'\cup(-C')\cup\{0\}$, symmetry
in \eqref{e8} and $\lambda_X(0)=0$ imply
$\max_{x\in C'}\lambda_X(x)=\max_{x\in D'}\lambda_X(x)$. Since $0\in D'$ and $a\le|D'|$, it suffices to 
	verify the sumset bounds required by \Cref{l4}, and then the assertion follows by applying \Cref{l4} (with $D=D'$).

	 We first show that
$D'$ contains more than half the elements of every nonzero $H$-coset
meeting $D'$. We then use the Vosper property of $D'/H$ to bound $|jD'|$.

Since $C'\subset A$, \Cref{c1} implies $|C'\cap H|\le16\sqrt{|H|}$.
The number of elements outside $D'$ in the nonzero $H$-cosets meeting
$D'$ is
\[
 \begin{aligned}
 |D'+H|-|D'|-(|H|-|D'\cap H|)
 &\le\delta_0+|D'\cap H|\le2|C'\cap H|+\delta_0+1\\
 &\le32\sqrt{|H|}+\delta_0+1
 \le\frac{3|H|}{8}<\frac{|H|}{2},
 \end{aligned}
\]
where $32\sqrt{|H|}\le|H|/4$ follows from $|H|\ge2^{14}$, and
$\delta_0+1\le|H|/8$ by hypothesis. Thus
\[
 |D'\cap(x+H)|>|H|/2
 \quad\text{for every nonzero coset }x+H\text{ meeting }D',
\]
whence, for any two such cosets $x+H$ and $y+H$ (note that the two cosets may coincide), we have
\begin{equation}\label{A6-e1}
 \bigl(D'\cap(x+H)\bigr)+\bigl(D'\cap(y+H)\bigr)=x+y+H.
\end{equation}

Fix an integer $j\ge3$. We claim that $jD'$ is the full inverse image
of $j(D'/H)$. The assumptions $a\ge|H|$ and
$2a\le|D'/H||H|$ imply $|D'/H|\ge2$. Every element of $j(D'/H)$
is a sum of at most $j$ nonzero elements of $D'/H$, since $0\in D'/H$.
We can arrange that the number of these summands is at least two. Indeed, 
for the zero element represented by the empty sum, use $x+(-x)$
with $x\in(D'/H)\setminus\{0\}$; replace an expression consisting of
one nonzero summand $x$ by $x+y+(-y)$, where
$y\in(D'/H)\setminus\{0\}$. These replacements are possible because
$D'/H=-(D'/H)$ and $j\ge3$.

Accordingly, we may write the chosen quotient element as
$x_1+\cdots+x_h+H$, where each $x_i+H$ is nonzero and belongs to
$D'/H$, and $2\le h\le j$. It follows from \eqref{A6-e1} and $0\in D'$ that
\[
 \sum_{i=1}^h\bigl(D'\cap(x_i+H)\bigr)
 =x_1+\cdots+x_h+H\subset jD',
\]
 whence $jD'$ contains the
full inverse image of $j(D'/H)$. Conversely, the image of $jD'$ is
$j(D'/H)$, so
\[
 |jD'|=|H|\,|j(D'/H)|.
\]

We now use the Vosper property. Since $0\in D'/H$ and $|D'/H|\ge2$,
every iterated sumset of $D'/H$ has at least two elements.
Then successive applications of \eqref{e25} imply
\[
 |j(D'/H)|\ge\min\{|G/H|-1,j|D'/H|\}.
\]
It follows that, for every integer $j\ge3$, we have
\[
 \begin{aligned}
 |jD'|=|H|\,|j(D'/H)|&\ge\min\{|G|-|H|,j|D'/H||H|\}\\
 &\ge\min\{|G|-a,2ja\}\\
 &\ge\min\{|G|-a,(2j-1)a\},
 \end{aligned}
\]
as required.
\qedhere[End of \ref{p4}]
\end{proof}

\begin{claim}\label{c8}
Let $C'\subset C$ with $|C'|\ge4n/5$, let $\delta_0\ge0$, and let $H_0\lneq G$  with   $|H_0|\ge\max\{2^{24},2000\log(2n)\}$ satisfying
\[
\text{$|C\setminus C'|\le23\sqrt{|H_0|}$,\, 
	$0\le \delta_0\le\min\{|H_0|/32,n/100\}$,\,  and\,  $|D'+H_0|-|D'|\le |H_0|+\delta_0$,} 
\]
where
$D'=C'\cup(-C')\cup\{0\}$.
 Then
 \hyperref[p9]{the second conclusion (2)} holds.
\end{claim}
\begin{proof}[Proof of \ref{c8}]
We choose a subgroup $H$ containing $H_0$ for which $D'/H$ is either
an arithmetic progression or a Vosper set. We exclude the first case
using \Cref{p2}.1 and prove the required conclusion in the second case
by applying \Cref{p4}.

\medskip\noindent\textit{ Step 1. Choice of $H$.}
Since $|C'|\ge4n/5>79n/100$, \Cref{l18} implies $\gen{C'}=G$.
In particular, $D'$ generates $G$.
The bounds $|G|\ge5n^2/12$, $|D'|\le2n+1$, and
$\delta_0\le n/100$ imply, for sufficiently large $n$,
\begin{equation}\label{A7-e1}
 |G|\ge3(|D'|+\delta_0).
\end{equation}
If $D'+H_0=G$, the assumed bound on $|D'+H_0|-|D'|$ would imply
\[
 |G|\le|D'|+|H_0|+\delta_0
 \le|D'|+|G|/2+\delta_0,
\]
which implies $|G|\le2(|D'|+\delta_0)$, contrary to \eqref{A7-e1}. Thus $D'+H_0\ne G$. 

Set $V=D'/H_0$.
Then $V$ is a proper
generating subset of $G/H_0$. It contains zero and satisfies $V=-V$, so
$|V|\ge3$.
The assumed bound on $|D'+H_0|$ implies
\[
 (|V|-1)|H_0|=|D'+H_0|-|H_0|\le|D'|+\delta_0.
\]
Since $|V|\ge3$ implies $|V|\le3(|V|-1)/2$, it follows from \eqref{A7-e1} that 
\[
 |V||H_0|\le \frac32(|D'|+\delta_0)\le|G|/2.
\]
Thus $|V|\le|G/H_0|/2$ and hence we may apply  \Cref{b4} (with $P=V$ and $G/H_0$ being the group), obtaining that
 there is a subgroup $R<G/H_0$ such that $V+R$ is
proper, $|V+R|<|V|+|R|$, and $V/R$ is an arithmetic progression
or a Vosper set in $(G/H_0)/R$. Let $H$ be the inverse image of $R$ in $G$.
Then $H_0\subset H\lneq G$, and $D'+H\ne G$.
Under the natural identification $(G/H_0)/R\cong G/H$, the image
$V/R$ is $D'/H$. It follows that
\begin{equation}\label{e81}
 \begin{aligned}
 |D'+H|-|D'|
 &=|H_0||V+R|-|D'|\\
 &\le|H_0|(|V|+|R|-1)-|D'|\\
 &=|D'+H_0|-|D'|+|H|-|H_0|\\
 &\le|H|+\delta_0.
 \end{aligned}
\end{equation}
The bounds on $H_0$ therefore imply
\begin{equation}\label{A7-e3}
 |H|\ge\max\{2^{24},2000\log(2n)\},\quad
 |C\setminus C'|\le23\sqrt{|H|},
 \quad \text{ and }\quad \delta_0\le|H|/32.
\end{equation}
The set $D'/H$ is proper, generates $G/H$, contains zero, and is
invariant under negation, whence it has at least three elements.
Furthermore, since $V/R$ is an arithmetic progression
or a Vosper set in $(G/H_0)/R$, we obtain that $D'/H$ is an arithmetic progression
or a Vosper set in $G/H$.

\medskip\noindent\textit{Step 2. Excluding the arithmetic-progression case.}
Suppose $D'/H$ is an arithmetic progression.
Since it contains zero and generates $G/H$, its difference generates
$G/H$. In particular, $G/H$ is cyclic. Choose a representative $g\in G$ of that difference and
identify $G/H$ with $\Z/|G/H|\Z$ using $g+H$.
Write $D'/H=[a,b]$, where $a\le0\le b$ and $b-a<|G/H|-1$.
Since $D'/H=-(D'/H)$, negation sends the first residue $a$ of this
progression to its last residue $b$, whence
\[
 a+b\equiv0\pmod{|G/H|}
 \quad \text{ and }\quad |a+b|\le b-a<|G/H|.
\]
It follows that $a=-b$. Thus $D'/H=[-b,b]$, where
$b\ge1$ and $2b<|G/H|$.

Replace every element of $C'$ in a coset $ig+H$, $-b\le i\le-1$,
by its negative, and denote the resulting set by $C^*$. Distinct
elements remain distinct, since $C'\subset C\subset A$ is zero-sum free. For every integer $i\in[1,b]$, the elements of $C'$
in $ig+H$ and $-ig+H$ now lie in $C^*\cap(ig+H)$. Therefore
\[
 \sum_{i=1}^b|C^*\cap(ig+H)|=|C'\setminus H|
\]
and the total number missing from these $b$ cosets is
\begin{equation}\label{A7-e2}
 \sum_{i=1}^b\bigl(|H|-|C^*\cap(ig+H)|\bigr)
 =b|H|-|C'\setminus H|.
\end{equation}
The number missing from all $2b$ nonzero cosets is
\[
 |D'+H|-|D'|-(|H|-|D'\cap H|)
 \le\delta_0+|D'\cap H|.
\]
In particular,
$2b|H|-|D'\setminus H|\le\delta_0+|D'\cap H|$.
Using $|D'\setminus H|\le2|C'\setminus H|$ and
$|D'\cap H|\le2|C'\cap H|+1$, and dividing by two, we obtain
\[
 b|H|-|C'\setminus H|
 \le|C'\cap H|+\frac{\delta_0+1}{2}
 \le16\sqrt{|H|}+\frac{|H|}{64}+\frac12<\frac{|H|}{4},
\]
where we also used \Cref{c1}, $|H|\ge2^{24}$, and $\delta_0\le|H|/32$.
Since each term $|H|-|C^*\cap(ig+H)|$ is nonnegative, it follows from \eqref{A7-e2} that
\[
 |C^*\cap(ig+H)|>3|H|/4
 \quad\text{for every  }i\in[1,b].
\]
We may now apply \Cref{p2}.1 (with $C=C'$ and $v=b$), since
$|C'|\ge4n/5$, $\gen{H,g}=G$, $1\le b<|G/H|$,
$|H|\ge2^{24}>4096$, and the construction of $C^*$ has the required
form. It follows that $|\Sigma^*(A)|>n(n+1)/2$, a contradiction to our assumption.

\medskip\noindent\textit{Step 3. Applying \Cref{p4} in the Vosper case.}
Suppose $D'/H$ is a Vosper set. Set
\[
 j=\lfloor|H|/5\rfloor\quad\text{and}\quad a=c+j.
\]
We verify both the required range of $j$ and the hypotheses of
\Cref{p4}. Since $|D'/H|\ge3$ from the last paragraph of Step 1, the inequality \eqref{e81} implies
\[
 3|H|\le|D'/H||H|
 \le|D'|+|H|+\delta_0
 \le2|C'|+1+|H|+|H|/32.
\]
Therefore
\begin{equation}\label{e26}
 c=|C|\ge|C'|\ge63|H|/64-1/2.
\end{equation}
In particular, $c\ge4|H|/5+1$, which implies that 
\begin{equation}\label{A7-e5}
 a=c+\lfloor|H|/5\rfloor\ge|H|
 \quad \text{ and }\quad j\le|H|/5\le c/4.
\end{equation}
Since  $n$ is sufficiently large, it follows from \eqref{A7-e3} that 
\begin{equation*}
 j\ge|H|/5-1\ge384\log(2n),
\end{equation*}
Thus $j$ lies in the required range of \hyperref[p9]{the second conclusion (2)}.

We next verify the two remaining cardinality conditions on $a$ required by \Cref{p4}.
Recall that the number of elements of order two in $C'$ is at most
$\tau<3\log(2n)$ by \eqref{P4.7-e1}. Since $C'$ is zero-sum free, every element of
$C'\cap(-C')$ has order two. It follows from $0\notin C'$ that
\begin{equation}\label{A7-e4}	
 |D'|\ge2|C'|+1-3\log(2n).
\end{equation}
Since $D'+H$ contains the disjoint sets $H$ and $D'\setminus H$, it follows from  $|D'\cap H|\le2|C'\cap H|+1$ that 
\[
 \begin{aligned}
 |D'/H||H|
 &\ge2|C'|+|H|-2|C'\cap H|-3\log(2n)\\
 &\ge2c+|H|-78\sqrt{|H|}-3\log(2n)\\
 &\ge2c+|H|/2,
 \end{aligned}
\]
where the second inequality follows from \eqref{A7-e3} and
\Cref{c1}; for the last, the lower bounds on $|H|$ from \eqref{A7-e3} imply
\[
 78\sqrt{|H|}\le\frac{78|H|}{4096}
 \quad \text{ and }\quad
 3\log(2n)\le\frac{3|H|}{2000}.
\]
By the definition of $a$, we have
\begin{equation}\label{A7-e6}
 2a\le2c+2|H|/5\le|D'/H||H|.
\end{equation}
Furthermore, by the  lower bounds on $|H|$ from \eqref{A7-e3}, we also have 
\[
\text{$46\sqrt{|H|}\le46|H|/4096$\quad  and\quad 
	$3\log(2n)\le3|H|/2000$}.
\]
Then it follows from  \eqref{A7-e4}, \eqref{A7-e3}, \eqref{e26}, and \eqref{A7-e5}    that 
\[
 |D'|\ge2c+1-46\sqrt{|H|}-3\log(2n)
 \ge2c+1-|H|/4\ge c+j=a,
\]
whence, together with \eqref{A7-e5} and \eqref{A7-e6},  the two cardinality conditions on $a$ required by \Cref{p4} are verified.

Finally, we have that $8(\delta_0+1)\le|H|/4+8\le|H|$,  $|H|\ge2^{24}>2^{14}$, and  $|D'+H|\le|D'|+|H|+\delta_0$ by \eqref{e81}, whence  all the hypotheses of \Cref{p4} are satisfied.
For every nonempty proper subset $X\subsetneq G$, it follows from \Cref{p4} and 
$C'\subset C$ that 
\[
 \max_{x\in C}\lambda_X(x)
 \ge\max_{x\in C'}\lambda_X(x)
 \ge c+j-\frac{3(c+j)^2}{\min\{|X|,|G\setminus X|\}},
\]
as required.
\qedhere[End of \ref{c8}]
\end{proof}

\medskip
We return to the fixed $r$-atom $F$. We first identify several cases
in which \Cref{c8} establishes \hyperref[p9]{the second conclusion (2)}.
Under the remaining assumptions, we place $F$ in a small rank-one
coset progression and apply \Cref{p8}. Recall from \Cref{p6} that
\[
 H_1=\Stab(D+F)\quad \text{ and }\quad |D+H_1|-|D|\le |H_1|+\delta.
\]

\medskip
\noindent\textbf{Case 1. $|H_1|\ge h_0$.}
Recall the definition of $h_0$ in \eqref{P4.7-e}. Since $F$ induces an $r$-separation of $D$, we have
\[
 |G\setminus(D+F)|\ge r>0.
\]
Thus $D+F\ne G$. Since $0\in D+F$, its stabilizer
$H_1=\Stab(D+F)$ is a proper subgroup of $G$.

To apply \Cref{c8}, set $C'=C$, $H_0=H_1$, and
$\delta_0=\delta$, and define $D'=C'\cup(-C')\cup\{0\}=D$.
We verify its hypotheses as follows.
By the definitions of $h_0$ and $\delta$ (see \eqref{P4.7-e}), we have
\[
 |H_0|\ge h_0\ge\max\{2^{24},2000\log(2n),32\delta\}.
\]
Consequently,
\[
 |H_0|\ge\max\{2^{24},2000\log(2n)\}\quad\text{ and }\quad 
 0\le\delta_0\le\min\{|H_0|/32,n/100\}
\]
for sufficiently large $n$, since $\delta=O(\log n)$.
We also have
\[
\text{$|C'|=c\ge81n/100>4n/5$\quad  and\quad 
	$|C\setminus C'|=0\le23\sqrt{|H_0|}$.}
\] 
Finally, since $D'=D$, the bound from \Cref{p6} becomes
\[
 |D'+H_0|-|D'|\le|H_0|+\delta_0,
\]
whence all the hypotheses of \Cref{c8} are  satisfied, and \hyperref[p9]{the second
conclusion (2)} follows.

\medskip\noindent\textbf{Case 2. $|H_1|<h_0$.}
The definitions of $r$, $h_0$, and
$\delta$ imply, for sufficiently large $n$,
\[
 r\ge65536h_0+16\delta>65536|H_1|+16\delta.
\]
\medskip\noindent\textbf{Subcase 2.1. $|F|>2r+2\delta+5|H_1|$.}
We may apply \Cref{p6} to obtain
\[
 L\lneq G,\qquad |L|\ge|F|>2r,\quad\text{ and }\quad
 |D+L|-|D|\le|L|+|H_1|+2\delta.
\]

To apply \Cref{c8}, set $C'=C$, $H_0=L$, and
$\delta_0=|H_1|+2\delta$, and define $D'=C'\cup(-C')\cup\{0\}=D$.
We verify its hypotheses as follows.
The subgroup $H_0$ is proper, and $|H_0|>2r$ ensures
\[
 |H_0|\ge\max\{2^{24},2000\log(2n)\}.
\]
Moreover, the definitions of the parameters imply
\[
 0\le\delta_0\le h_0+2\delta\le r/32<|H_0|/32
 \quad\text{ and }\quad \delta_0=O(\log n)\le n/100
\]
for sufficiently large $n$. Since $C'=C$, we have
$|C'|=c\ge81n/100>4n/5$ and
$|C\setminus C'|=0\le23\sqrt{|H_0|}$. Moreover, $D'=D$, so the bound
from \Cref{p6} becomes
\[
 |D'+H_0|-|D'|\le|H_0|+\delta_0,
\]
whence all the hypotheses of \Cref{c8} are  satisfied, and \hyperref[p9]{the second
	conclusion (2)} follows.

\medskip\noindent\textbf{Subcase 2.2. $|F|\le2r+2\delta+5|H_1|$ and $|L|\le n^{3/2}$.}
Since $|L|\ge|F|\ge r$, we have
\begin{equation}\label{e53}
 r\le |L|\le n^{3/2}.
\end{equation}
We apply \Cref{c8} to establish \hyperref[p9]{the second conclusion (2)}.
The subgroup $L$ is proper because
$|L|\le n^{3/2}<5n^2/12\le|G|$ for sufficiently large $n$.
If $|D+L|-|D|\le|L|+\delta$, set $C'=C$.
Otherwise, choose the coset $x+L$ of order two in $G/L$ supplied by
\Cref{l16}, and set $C'=C\setminus(x+L)$. In either case, defining
$D'=C'\cup(-C')\cup\{0\}$, we obtain (by \Cref{l16} for the second case)
\[
 |C\setminus C'|\le16\sqrt{2|L|}
 \quad \text{ and }\quad
 |D'+L|-|D'|\le |L|+\delta+32\sqrt{2|L|}.
\]
Set
\[
 \delta_0=\delta+\left\lceil32\sqrt{2|L|}\right\rceil.
\]
Since $|L|\ge r\ge2^{28}+128\delta$, we have
\[
 32\sqrt{2|L|}+1\le|L|/128
 \quad \text{ and }\quad \delta\le|L|/128,
\]
whence
\[
 \delta_0\le |L|/64<|L|/32.
\]
Moreover, $|L|\le n^{3/2}$ implies
\[
 |C\setminus C'|\le23n^{3/4}\le n/100\quad \text{ and }\quad
 \delta_0\le \delta+32\sqrt2\,n^{3/4}+1\le n/100
\]
for sufficiently large $n$. Since $|C|\ge81n/100$, these estimates imply $|C'|\ge4n/5$.

We also  have $16\sqrt{2|L|}<23\sqrt{|L|}$ and
$|L|\ge r\ge\max\{2^{24},2000\log(2n)\}$.
Thus $H_0=L$, together with the chosen $C'$ and $\delta_0$, satisfies
all the hypotheses of \Cref{c8}, whence \hyperref[p9]{the second conclusion (2)} follows.
\medskip
\noindent\textbf{Subcase 2.3. $|F|\le2r+2\delta+5|H_1|$ and $|L|>n^{3/2}$.}
Since $|F|\ge r$, the definitions of $r$, $h_0$, and $\delta$ imply
\begin{equation}\label{e-F-size}
 r\le|F|\le2r+2\delta+5|H_1|\le3r.
\end{equation}
Together with \eqref{e-delta-r}, this yields
\begin{equation}\label{e-F-delta-size}
 |F|+\delta\le4r.
\end{equation}

We next apply \Cref{b6} to obtain a coset progression containing $F$.
For this purpose, we estimate $|kF|$ for a suitable integer $k$.
By \eqref{e-F-size}, \eqref{e-F-delta-size}, and $|D|\ge n$, we have
\[
 \frac{|D|}{|F|+\delta}\ge\frac{n}{4r}\quad \text{ and }\quad 
 \frac{|D||F|}{(|F|+\delta)^2}\ge\frac{n}{16r}.
\]
Since $r=O(\log n)$, both lower bounds tend to infinity. Thus, for
sufficiently large $n$,
\begin{equation}\label{e-DF-large}
 |D|\ge2(|F|+\delta)\quad\text{and}\quad
 |D||F|>4e\gamma_1(|F|+\delta)^2.
\end{equation}
Set $k=\lfloor|D|/(|F|+\delta)\rfloor$. By \eqref{e-DF-large},
$|D|/(|F|+\delta)\ge2$, so
\begin{equation}\label{e-k-bounds}
 2\le k\quad\text{and}\quad
 \frac{|D|}{2(|F|+\delta)}\le k\le\frac{|D|}{|F|+\delta}.
\end{equation}
Dividing \eqref{e-DF-growth} by $|D|$, we obtain
\[
 \frac{|D+F|}{|D|}\le1+\frac{|F|+\delta}{|D|}.
\] Applying
\cite[Theorem~1.1]{Petridis} with this upper bound, we obtain
a nonempty $D_1\subset D$ with
\[
 |D_1+kF|\le(1+(|F|+\delta)/|D|)^k|D_1|\le e|D|,
\]
where the last inequality follows from 
the exponential estimate
$(1+x)^k\le\exp(kx)$ with $k(|F|+\delta)/|D|\le1$.
Since $D_1\ne\emptyset$, the set $D_1+kF$ contains a translate of $kF$.
Consequently,
\[
 |kF|\le e|D|
 <\frac{|D|^2|F|}{4\gamma_1(|F|+\delta)^2}
 \le\frac{k^2|F|}{\gamma_1},
\]
where the strict inequality follows from \eqref{e-DF-large}, and the
final inequality follows from the lower bound on $k$ in \eqref{e-k-bounds}. We have $0\in F$ and $k\ge2$,
so applying \Cref{b6} in $L$, we obtain a proper
symmetric coset progression $R$ containing $F$, of rank $s\le2$ and
size at most $e\gamma_1|D|/k^s$.

We distinguish the possible ranks. Rank two is impossible, since
\[
 |F|\le|R|\le e\gamma_1|D|/k^2
 \le4e\gamma_1(|F|+\delta)^2/|D|<|F|,
\]
where the last two inequalities follow from \eqref{e-k-bounds} and
\eqref{e-DF-large}, respectively.
If the rank is zero, $R$ is a subgroup of $L$ containing $F$.
Since $F$ generates $L$, we have $R=L$ and hence
\begin{equation}\label{e51}
 |L|\le e\gamma_1|D|\le e\gamma_1(2n+1)\le n^{3/2}
\end{equation}
for sufficiently large $n$, contrary to $|L|>n^{3/2}$.
Thus the rank is one, and \eqref{e-k-bounds} implies
$|R|\le e\gamma_1|D|/k\le2e\gamma_1(|F|+\delta)$.
By \eqref{e-F-delta-size} and the definition of $s_0$ in \eqref{P4.7-e}, we obtain
\[
 2e\gamma_1(|F|+\delta)\le8e\gamma_1r=s_0.
\]
Thus the progression $R\subset L$ constructed above has rank one,
contains $F$, and satisfies
\begin{equation}\label{e52}
 |R|\le2e\gamma_1(|F|+\delta)\le s_0.
\end{equation}

\medskip
We now verify the hypotheses of \Cref{p8} for this progression $R$.
For sufficiently large $n$,
\[
 |D|\ge n>12s_0^3\ge12|R|^3\quad \text{ and }\quad
 |F|\ge r>2\delta+64\sqrt{s_0}+2
 \ge2\delta+64\sqrt{|R|}+2,
\]
since $s_0=O(\log n)$ and $r/\delta\longrightarrow2^{40}$.
Moreover, for sufficiently large $n$,
\[
 2|R|(|D|+1)\le2s_0(2n+2)<n^{3/2}<|L|.
\]
All the hypotheses of \Cref{p8} are now satisfied. Choose the
subgroup $H<L$, the elements $t\in L$ and $z\in G$, and the
integers $a\le b$ such that 
$L=\gen{H,t}$, $|H|\le|R|\le s_0$, and the set
$P=z+[a,b]t+H$ satisfies $P=-P$,
\begin{equation}\label{P4.7-P-bounds}
 |D\setminus P|\le6s_0^3,\quad \text{ and }\quad |P\setminus D|\le30s_0^5,
\end{equation}
where $b-a<|L/H|/2$.

We distinguish two further subcases according to whether $0\in P$.

\medskip\noindent\textbf{Subcase 2.3.1. $0\in P$.}
By \Cref{p8}, there is an integer
$v\ge0$ such that
\[
 P=H+[-v,v]t.
\]
Let $C'=C\cap P$. Since $s_0=O(\log n)$, we have
\[
 |C'|\ge81n/100-6s_0^3\ge4n/5.
\]
Set $R_0=C'\cap\bigcup_{i=-v}^{-1}(it+H)$ and
$C^*=(C'\setminus R_0)\cup(-R_0)$. Since $2v<|L/H|/2$, the cosets $it+H$ and $-it+H$ are distinct
for every integer $i\in[1,v]$. Since $C'$ is zero-sum free, we obtain $|C^*|=|C'|$. Moreover,
\[
 C^*=(C'\cap H)\cup\bigcup_{i=1}^v\bigl(D\cap(it+H)\bigr),
\]
so $C^*\subset H\cup\bigcup_{i=1}^v(it+H)$.
To count the elements missing from the cosets $it+H$, $i\in[1,v]$,
observe that $|C^*|=|C'|$ and
$C^*\cap H=C'\cap H$. It follows from $C^*\cap(it+H)=D\cap(it+H)$ for every integer $i\in[1,v]$ that 
\[
 \begin{aligned}
 v|H|-|C'\setminus H|=\sum_{i=1}^v|(it+H)\setminus C^*|=\sum_{i=1}^v|(it+H)\setminus D|.
 \end{aligned}
\]
Since $D=-D$ and
$P=H+[-v,v]t$, we have
\[
 |P\setminus D|
 =|H\setminus D|+2\sum_{i=1}^v|(it+H)\setminus D|.
\]
Combining this identity with \eqref{P4.7-P-bounds} and
\eqref{e-u0-bound}, we obtain 
\[
v|H|-|C'\setminus H|\le\frac{|P\setminus D|}{2}
\le15s_0^5<u_0.
\]
It remains to verify the required range of $v$ in \hyperref[p9]{the first conclusion (1)}. If $v=0$, then
$C'\subset P=H$, so
\[
 4n/5\le|C'|\le|H|\le s_0=O(\log n),
\]
which is impossible for sufficiently large $n$. Thus $v\ge1$.
Since $2v=b-a<|L/H|/2$, we obtain $v<|L/H|$. Together with the construction
of $C^*$, $|C'|\ge4n/5$, and the bound
$v|H|-|C'\setminus H|<u_0$,  \hyperref[p9]{the first conclusion (1)} follows  with
$g=t$ and $R=R_0$.

\medskip\noindent\textbf{Subcase 2.3.2. $0\notin P$.}
We derive a contradiction. We prepare the set $S$ to which
\Cref{l17} below will apply. If $P$ consists of an odd number
of $H$-cosets, choose $g_0\in G$ and an integer $v\ge0$ so that
\[
 P=g_0+[-v,v]t+H,
\]
and set $\varepsilon=0$. If $P$ consists of an even number of
$H$-cosets, choose $g_0\in G$ and an integer $v\ge1$ so that
\[
 P=g_0+[-v+1,v]t+H,
\]
and set $\varepsilon=1$. The expressions
$P=g_0+[-v,v]t+H$ when $\varepsilon=0$ and
$P=g_0+[-v+1,v]t+H$ when $\varepsilon=1$, together with
$b-a<|L/H|/2$, imply
\[
 2v<|L/H|/2\quad\text{when }\varepsilon=0,
 \qquad
 2v-1<|L/H|/2\quad\text{when }\varepsilon=1.
\] Thus $v<|L/H|$ in both cases,
so the cosets $g_0+it+H$, $i\in[1,v]$, are distinct.

Since $P=-P$, negation exchanges the first
and last $H$-cosets in each displayed expression. In the two cases
we obtain, respectively,
\[
 2g_0\in H\quad \text{ and }\quad 2g_0+t\in H.
\]
Thus, in either case,
\begin{equation}\label{P4.7-g0}
 2g_0=-\varepsilon t\pmod H.
\end{equation}
In the odd case, replace the elements of $C\cap P$
in $g_0+it+H$, $-v\le i\le-1$, by their negatives, and discard
the elements in $g_0+H$. In the even case, replace those in
$g_0+it+H$, $-v+1\le i\le0$, by their negatives. The congruence \eqref{P4.7-g0} implies
\[
 -(g_0+it+H)=g_0+(\varepsilon-i)t+H.
\]
Define $S$ explicitly by
\[
 S=\left(C\cap\bigcup_{i=1}^v(g_0+it+H)\right)
 \cup\left(-\left(C\cap\bigcup_{i=-v+\varepsilon}^{\varepsilon-1}
 (g_0+it+H)\right)\right).
\]
For every integer $i\in[1,v]$, negation sends
$g_0+(\varepsilon-i)t+H$ onto $g_0+it+H$.
Both cosets belong to $P$. By using $D=C\cup(-C)\cup\{0\}$
and $0\notin P$, we obtain
\[
 S\cap(g_0+it+H)=D\cap(g_0+it+H)
 \quad\text{for every integer }i\in[1,v],
\]
and therefore
\begin{equation}\label{P4.7-e11}
 S=\bigcup_{i=1}^v\bigl(D\cap(g_0+it+H)\bigr).
\end{equation}
We next bound $|S|$ from below. This bound will ensure that
\Cref{l17} applies and that its interval is long enough for the final
contradiction. Since $A$ is zero-sum free, the replacements by negatives
preserve cardinality. Thus, when $\varepsilon=1$, no elements of
$C\cap P$ are discarded, and $|S|=|C\cap P|$. When $\varepsilon=0$,
exactly the elements of $C\cap(g_0+H)$ are discarded, so
\[
 |S|=|C\cap P|-|C\cap(g_0+H)|.
\]
When $\varepsilon=0$, we have $2g_0\in H$ and $g_0\notin H$,
since $0\notin P$. Thus $H\cup(g_0+H)$ is a subgroup of order
$2|H|$, and it follows from \Cref{c1} that
\[
 |C\cap(g_0+H)|\le16\sqrt{2|H|}.
\]
Consequently, in both cases,
\begin{equation}\label{P4.7-S-size}
 \begin{aligned}
 |S|&\ge|C\cap P|-16\sqrt{2|H|}\ge|C|-|D\setminus P|-16\sqrt{2|H|}\\
 &\ge81n/100-6s_0^3-16\sqrt{2s_0}
 \ge4n/5>79n/100
 \end{aligned}
\end{equation}
for sufficiently large $n$, using \eqref{P4.7-P-bounds},
$|H|\le s_0$, and $s_0=O(\log n)$.

Define $u$ to be the number of elements outside $S$ in the cosets
$g_0+it+H$, $i\in[1,v]$. Thus \eqref{P4.7-e11} implies 
\begin{equation}\label{P4.7-u}
 \begin{aligned}
 u:=v|H|-|S|
 =\sum_{i=1}^v|(g_0+it+H)\setminus D|\le|P\setminus D|\le30s_0^5<u_0,
 \end{aligned}
\end{equation}
where the last two inequalities follow from \eqref{P4.7-P-bounds}
and \eqref{e-u0-bound}, respectively.
By \eqref{P4.7-S-size} and \eqref{P4.7-u}, using $|H|\le s_0$ and
$s_0(u_0+1)^2=O((\log n)^{11})=o(n)$, we obtain
\begin{equation}\label{P4.7-v}
 v=\frac{|S|+u}{|H|}
 \ge\frac{79n}{100s_0}
 \ge1024(u_0+1)^2
\end{equation}
for sufficiently large $n$.
In particular, $v\ge1$.

\medskip
For every $b\in S$, let $j_b$ be the unique integer in $[1,v]$ such that
$b\in g_0+j_bt+H$. Set
\begin{equation}\label{P4.7-ell-r0}
 \ell=\sum_{b\in S}j_b
 =\sum_{i=1}^v i|S\cap(g_0+it+H)|
 \quad\text{and}\quad
 r_0=\left\lceil8(u+2)+4\sqrt v+1\right\rceil.
\end{equation}
By
\eqref{P4.7-ell-r0}, we have
\begin{equation}\label{P4.7-r0-upper}
 r_0\le18(u+1)+4\sqrt v.
\end{equation}
By \eqref{P4.7-u} and \eqref{P4.7-v}, we have
$u+1\le u_0+1$ and $\sqrt v\ge32(u_0+1)$. Thus \eqref{P4.7-r0-upper} implies
\begin{equation}\label{P4.7-v-r0}
 (u+1)r_0
 \le18(u_0+1)^2+4(u_0+1)\sqrt v
 \le\left(\frac{18}{1024}+\frac18\right)v<v.
\end{equation}

We proceed with the following claim to derive a contradiction.

\begin{claim}\label{l17}
There are integers $a$ and $\ell_1\ge1$ with
$ \ell_1\ge\ell-|H|(u+1)r_0^2-|S|$
such that, for every $\rho\in\{0,1\}$, every integer $j\in[a,a+\ell_1-1]$, and every $x\in \rho g_0+jt+H$, there are at least two distinct subsets $T_1, T_2\subset S$ satisfying
\[
 \sigma(T_i)=x,\quad |T_i|\equiv \rho\pmod2,\quad \text{ and }\quad
 \sum_{b\in T_i}j_b-\varepsilon\lfloor|T_i|/2\rfloor=j \quad \text{ for every }i\in \{1,2\}.
\]
\end{claim}
\begin{proof}[Proof of \ref{l17}]
For $T\subset S$ with $|T|\equiv\rho\pmod2$, where
$\rho\in\{0,1\}$, the equation \eqref{P4.7-g0} implies
\begin{equation}\label{e80}
 \sigma(T)\in\rho g_0+
 \left(\sum_{b\in T}j_b-\varepsilon\lfloor|T|/2\rfloor\right)t+H.
\end{equation}

By \eqref{P4.7-e11} and \eqref{P4.7-u}, exactly $u$ elements of
$\bigcup_{i=1}^{v}(g_0+it+H)$ lie outside $S$, whence at most $u$
of these cosets are not contained in $S$.
Partition
$[1,(u+1)r_0]$ into $u+1$ consecutive intervals of length $r_0$.
All these integers belong to $[1,v]$ by \eqref{P4.7-v-r0}. At least one of these intervals therefore has
$g_0+it+H\subset S$ for every integer $i$ in the interval. Write this interval as
$[k_0+1,k_0+r_0]$, where $0\le k_0\le ur_0$.
Take the initial subset
\[
 S_0=\bigcup_{i=k_0+1}^{k_0+r_0}(g_0+it+H)\subset S,
\]
which has cardinality $|S_0|=|H|r_0$.

For every integer $h\in[2,r_0-2]$, the sums of $h$ distinct integers
from $[k_0+1,k_0+r_0]$ form an interval, both when $k_0+1$ is
excluded and when it is included. When $k_0+1$ is included, the sums are
$k_0+1$ plus the sums of $h-1$ distinct integers from
$[k_0+2,k_0+r_0]$.
The smallest sum when $k_0+1$ is absent is
$hk_0+h(h+3)/2$, whereas the largest sum when it is present is
$hk_0+1+(h-1)(2r_0-h+2)/2$.  Thus the intersection of the two intervals is
\begin{equation}\label{f5}
 J_h=\left[hk_0+\frac{h(h+3)}2,
 hk_0+1+\frac{(h-1)(2r_0-h+2)}2\right].
\end{equation}
Every integer in $J_h$ is therefore the sum of the elements of each
of two distinct $h$-element subsets of $[k_0+1,k_0+r_0]$, exactly one of which contains $k_0+1$.

Fix an integer $j\in J_h$ and $x\in hg_0+jt+H$. For each of the two $h$-element subsets with sum $j$, select one element
from every corresponding $H$-coset in $S_0$. Fixing all but one selected element and varying
the last over its coset produces a subset with sum $x$. The two
subsets $T_1,T_2\subset S_0$ satisfy
\[
 \sigma(T_i)=x,\qquad |T_i|=h,\quad\text{ and }\quad 
 \sum_{b\in T_i}j_b=j
 \quad\text{for every }i\in\{1,2\}.
\]
They are distinct because exactly one meets $g_0+(k_0+1)t+H$.

We next find an interval of at least $v$ integers on which the assertion holds for subsets of even cardinality and for subsets of odd cardinality. Take
$h=\lfloor r_0/2\rfloor$. By \eqref{P4.7-ell-r0}, we have
$r_0\ge8(u+2)\ge16$, so both $h$ and $h+1$ belong to $[2,r_0-2]$.
Let $\rho\in\{0,1\}$ satisfy $\rho\equiv h\pmod2$.
By \eqref{e80}, for every integer
$j\in J_h-\varepsilon\lfloor h/2\rfloor$ and every
$x\in\rho g_0+jt+H$, there are two distinct $h$-element subsets
$T_1,T_2\subset S_0$ such that
\[
 \sigma(T_i)=x \quad \text{ and }\quad 
 \sum_{b\in T_i}j_b-\varepsilon\lfloor h/2\rfloor=j
 \quad\text{for every }i\in\{1,2\}.
\]
Similarly, for every integer
$j\in J_{h+1}-\varepsilon\lfloor(h+1)/2\rfloor$ and every
$x\in(1-\rho)g_0+jt+H$, there are two distinct $(h+1)$-element
subsets $T_3,T_4\subset S_0$ such that
\[
 \sigma(T_i)=x\quad \text{ and }\quad 
 \sum_{b\in T_i}j_b-\varepsilon\lfloor(h+1)/2\rfloor=j
 \quad\text{for every }i\in\{3,4\}.
\]
Here $h+1\equiv1-\rho\pmod2$.
Let $I_0$ be the intersection of these two intervals. Using the bounds in \eqref{f5},
with $h=\lfloor r_0/2\rfloor$ and $\varepsilon\in\{0,1\}$, we obtain
\begin{equation}\label{A8-I0}
 \begin{aligned}
 |I_0|\ge\left\lfloor\frac{r_0^2}{4}\right\rfloor-r_0-h-k_0-1\ge\frac{r_0^2}{4}-(u+3/2)r_0-2
 \ge\frac{r_0^2}{8}-2\ge v,
 \end{aligned}
\end{equation}
where the second inequality uses $h\le r_0/2$ and $k_0\le ur_0$;
the last two follow from $r_0\ge8(u+2)$ and
$r_0\ge4\sqrt v+1$, respectively, by \eqref{P4.7-ell-r0}.

Thus, for every integer $j\in I_0$ and each $\rho\in\{0,1\}$,
every element of $\rho g_0+jt+H$ has two distinct representations
by subsets of $S_0$ satisfying all three requirements in the claim.

We now proceed by induction on the number of elements adjoined to
$S_0$. Suppose that all three requirements hold for each
$\rho\in\{0,1\}$ throughout an interval $I$ of length at least $v$,
using subsets of $S_0$ together with the elements already adjoined.
Adjoin an unused element $b\in S$. Adjoining $b$ to a subset $T$
increases the quantity
$\sum_{y\in T}j_y-\varepsilon\lfloor|T|/2\rfloor$
by $j_b$ if $|T|$ is even and by $j_b-\varepsilon$ if $|T|$ is odd. Adjoining $b$ to the two distinct subsets supplied by the induction
hypothesis preserves their distinctness, since neither contains $b$. The original subsets still establish all three requirements on $I$.
Together with the subsets containing $b$, they establish these
requirements for subsets of odd cardinality on $I\cup(I+j_b)$ and
for subsets of even cardinality on $I\cup(I+j_b-\varepsilon)$.

Since $0\le j_b-\varepsilon\le j_b\le v\le|I|$, both unions are
intervals containing the interval obtained by extending $I$ to the
right by $j_b-\varepsilon$. This proves the induction step.
After all elements have been adjoined, the resulting interval
$[a,a+\ell_1-1]$ therefore satisfies
\[
 \begin{aligned}
 \ell_1\ge|I_0|+\sum_{b\in S\setminus S_0}(j_b-\varepsilon)\ge\ell-\sum_{b\in S_0}j_b-|S|
 \ge\ell-|H|(u+1)r_0^2-|S|,
 \end{aligned}
\]
where we used \eqref{P4.7-ell-r0}, $\varepsilon\le1$, and
\[
 \sum_{b\in S_0}j_b
 =|H|\sum_{i=k_0+1}^{k_0+r_0}i
 \le|H|r_0(k_0+r_0)\le|H|(u+1)r_0^2.
\]
Moreover, $\ell_1\ge|I_0|\ge v\ge1$ by \eqref{A8-I0}, completing the proof.
\qedhere[End of \ref{l17}]
\end{proof}

\medskip
Let $I=[a,a+\ell_1-1]$ be the interval supplied by \Cref{l17}.
 Arrange the integers $j_b$, $b\in S$, in increasing order, with
repetitions. Since each positive integer occurs at most $|H|$ times,
it follows by the definition of $\ell$ 
in \eqref{P4.7-ell-r0} that
\[
 |H|\ell\ge\sum_{i=1}^{|S|}i
 =\frac{|S|(|S|+1)}2\ge\frac{|S|^2}{2}.
\]
By \eqref{P4.7-r0-upper}, we have
\[
 r_0^2\le648(u+1)^2+32v
 \le1024(u+1)^2+64v.
\]
We now use the lower bound in \Cref{l17} to show that
$|H|\ell_1>n(n+1)/4$. Since $u$ and $u_0$ are integers,
\eqref{P4.7-u} implies $u+1\le u_0$ and
$v|H|=|S|+u\le n+u_0$. Multiplying that lower bound by $|H|$
and using the preceding estimates, $|H|\le s_0$, and $|S|\le n$, we obtain
\begin{equation}\label{f6}
 \begin{aligned}
 |H|\ell_1
 &\ge |H|\ell-|H|^2(u+1)r_0^2-|H||S|\\
 &\ge\frac{|S|^2}{2}
 -1024s_0^2u_0^3-64s_0u_0(n+u_0)-s_0n\\
 &\ge\left(\frac{6241}{20000}-\frac1{100}\right)n^2
 >\frac{n(n+1)}4.
 \end{aligned}
\end{equation}
Here \eqref{P4.7-S-size} implies $|S|^2/2>6241n^2/20000$.
Since $s_0=O(\log n)$ and $u_0=O((\log n)^5)$, we have
\[
 1024s_0^2u_0^3+64s_0u_0(n+u_0)+s_0n
 =O\bigl(n(\log n)^6+(\log n)^{17}\bigr)=o(n^2).
\]
Consequently,
\[
 1024s_0^2u_0^3+64s_0u_0(n+u_0)+s_0n\le\frac{n^2}{100}
\]
for sufficiently large $n$.

By \Cref{l17}, every element of the respective sets
\begin{equation}\label{P4.7-two-unions}
 \bigcup_{i\in I}(it+H)\quad\text{and}\quad
 \bigcup_{i\in I}(g_0+it+H)
\end{equation}
has at least two representations as a sum of a subset of $S$
of even cardinality and of odd cardinality, respectively.
To record the upper bound on the number of subset sums and the
uniquely represented element, define
\[
 B=\begin{cases}
 (C\cap P)\setminus(g_0+H),&\text{if }\varepsilon=0,\\
 C\cap P,&\text{if }\varepsilon=1,
 \end{cases}
 \quad \text{ and }\quad 
 R_1=C\cap\bigcup_{i=-v+\varepsilon}^{\varepsilon-1}(g_0+it+H).
\]
Then $R_1\subset B\subset C$ and
$S=(B\setminus R_1)\cup(-R_1)$. By \eqref{e1} and the zero-sum
freeness of $B$, we have
\begin{equation}\label{P4.7-S-sums}
 |\Sigma^*(S)|=|\Sigma^*(B)|\le|\Sigma^*(A)|\le n(n+1)/2
\end{equation}
and
\begin{equation}\label{P4.7-unique}
 \mathsf r_S(-\sigma(R_1))=\mathsf r_B(0)=1.
\end{equation}
Since $R_1\subset B$, the element $-\sigma(R_1)$ lies in every
subgroup containing $B$.

We show that the union of the sets in \eqref{P4.7-two-unions}
either has more than $n(n+1)/2$ elements, contrary to
\eqref{P4.7-S-sums}, or contains $-\sigma(R_1)$, contrary to
\eqref{P4.7-unique} and the two representations supplied by \Cref{l17}.
To this end, we distinguish two further subcases according to whether
$g_0\in L$.

\medskip\noindent\textbf{Subcase 2.3.2.1. $g_0\notin L$.}
Then the two sets in \eqref{P4.7-two-unions}
are disjoint. Suppose first that $\ell_1\le|L/H|$.
As $I$ consists of $\ell_1$ consecutive integers and $t+H$ has
order $|L/H|$, each set consists of $\ell_1$ distinct $H$-cosets.
Both sets in \eqref{P4.7-two-unions} are contained in $\Sigma^*(S)$ by \Cref{l17}, so
\eqref{f6} implies
$ |\Sigma^*(S)|\ge2|H|\ell_1>n(n+1)/2$,
contrary to \eqref{P4.7-S-sums}.

Suppose now that $\ell_1>|L/H|$. Then $I$ contains an integer
in every residue class modulo $|L/H|$, and the two sets in
\eqref{P4.7-two-unions} are $L$ and $g_0+L$, respectively.
By \eqref{P4.7-g0}, we have $2g_0\in L$, so
\[
 L\cup(g_0+L)=\gen{L,g_0}.
\]
Since $R_1\subset B\subset P\subset g_0+L$, this subgroup contains
$-\sigma(R_1)$. By \Cref{l17}, every element of the subgroup has
at least two representations as a sum of a subset of $S$.
This contradicts \eqref{P4.7-unique}.

\medskip\noindent\textbf{Subcase 2.3.2.2. $g_0\in L$.}
Recall that $L/H$ is cyclic and generated by $t+H$.
If $\varepsilon=0$, then $2g_0\in H$ by \eqref{P4.7-g0}. We also have
 $g_0\notin H$, since $g_0+H\subset P$ and $0\notin P$.
Thus $g_0+H$ is the unique element of order two in $L/H$, so
$|L/H|$ is even and $g_0\equiv(|L/H|/2)t\pmod H$.
If $\varepsilon=1$, then $2g_0\equiv-t\pmod H$.
Since $t+H$ generates $L/H$, this congruence forces $|L/H|$ to
be odd and implies $g_0\equiv((|L/H|-1)/2)t\pmod H$.
Consequently, in both cases, we have
\begin{equation}\label{P4.7-g0-shift}
 g_0+it+H
 =\left(i+\left\lfloor\frac{|L/H|}{2}\right\rfloor\right)t+H
 \quad\text{for every integer }i.
\end{equation}

Suppose first that $\ell_1\le|L/H|/2$.
By \eqref{P4.7-g0-shift}, the sets in \eqref{P4.7-two-unions}
correspond to the integers in
\[
 I\quad\text{and}\quad
 I+\left\lfloor\frac{|L/H|}{2}\right\rfloor
\]
modulo $|L/H|$. Since $I$ consists of $\ell_1$ consecutive integers,
these two sets of residues are disjoint, and each contains $\ell_1$
residues. Thus the sets in \eqref{P4.7-two-unions} are disjoint
and each has $|H|\ell_1$ elements. By \Cref{l17} and \eqref{f6},
\[
 |\Sigma^*(S)|\ge2|H|\ell_1>n(n+1)/2,
\]
contrary to \eqref{P4.7-S-sums}.

Suppose now that $\ell_1>|L/H|/2$.
Then $\ell_1\ge\lceil|L/H|/2\rceil$. Since
$I=[a,a+\ell_1-1]$, the union
\[
 I\cup\left(I+\left\lfloor\frac{|L/H|}{2}\right\rfloor\right)
\]
contains all integers in $[a,a+|L/H|-1]$, and therefore contains
an integer in every residue class modulo $|L/H|$.
It follows from \eqref{P4.7-g0-shift} that the union of the sets
in \eqref{P4.7-two-unions} is $L$. By \Cref{l17}, every element
of $L$ has at least two representations as a sum of a subset of $S$.
Since $R_1\subset B\subset P\subset g_0+L=L$, this applies to
$-\sigma(R_1)$, contrary to \eqref{P4.7-unique}.
This completes Subcase 2.3.2 and hence the proof.
\end{proof}

To complete this section, we prove \Cref{t5,p10} together.
\begin{proof}[\bf Proof of \Cref{t5,p10}]
\stepcounter{proofscope}
We use a greedy construction to obtain either the subset described
in \Cref{p10} or a lower bound for the subset sums of a smaller subset
of $A$. The latter bound allows us to prove \Cref{t5} by induction;
we then use \Cref{t5} to establish \Cref{p10}.
We begin with a small subset having sufficiently many subset sums.
For the following claim, let $A\subset G$ be zero-sum free, with
$n=|A|$ sufficiently large.

\begin{claim}\label{l5}
There exists a subset $B\subset A$ with
\[
 |B|<48\log(2n)\quad \text{ and }\quad  |\Sigma^*(B)|\ge512n.
\]
\end{claim}
\begin{proof}[Proof of \ref{l5}]
Start with $B=\emptyset$ and $S=\{0\}$. At each step, choose
$a\in A\setminus B$ maximizing $\lambda_S(a)$, and replace $B$ by
$B\cup\{a\}$ and $S$ by $S\cup(S+a)$. Thus $S=\Sigma^*(B)$ at every step.
Stop when $|S|\ge512n$. During the first $n/2$ steps, the remainder
$C=A\setminus B$ has size $c\ge n/2$. By \Cref{l3},
\[
 |\gen C|\ge\frac5{12}c^2\ge\frac5{48}n^2>1024n>2|S|
\]
before stopping. Since $|G|\ge|\gen C|>2|S|$, we have
$|G\setminus S|\ge|S|$. Olson's estimate for $\lambda_S$
\cite[Lemma~2.7]{GHL} therefore implies
\[
 \max_{a\in C}\lambda_S(a)
 \ge\min\left\{\frac{|S|+1}{2},
                \frac{|C\cup(-C)|+2}{4}\right\}
 \ge\min\{|S|/2,n/8\}.
\]

While $|S|<n/4$, its cardinality increases by a factor of at least
$3/2$ at each step. Thus at most $\lceil\log_{3/2}(n/4)\rceil$
steps are needed to reach $|S|\ge n/4$. Thereafter, each step adds
at least $n/8$ elements, so at most $4096$ further steps suffice. For sufficiently
large $n$, their total is less than both $48\log(2n)$ and $n/2$,
so the construction stops within the stated bound.
\qedhere[End of \ref{l5}]
\end{proof}

We now fix the constants for the remaining argument. Let $r$ and
$u_0$ be as in \Cref{p9}, with its absolute constants fixed.
Choose $n_0$ large enough for \Cref{p9}, \Cref{l5}, and the estimates used
in \ref{l6} and \ref{p1} below to hold. We also require
\begin{equation}\label{T5-thresholds}
 u_0^4\le n/2^{40} \quad \text{ and }\quad 
 \lfloor19n/100\rfloor-48\log(2n)\ge n/6
 \quad\text{for every }n\ge n_0.
\end{equation}
These choices are possible because $r=O(\log n)$ and
$u_0=O((\log n)^5)$.

For the construction, let $A$ be zero-sum free with $n=|A|\ge n_0$
and $|\Sigma^*(A)|\le n(n+1)/2$, and work in $G=\gen A$.
Choose $B$ as in \Cref{l5}, and set
$m=|B|$, $B_m=B$, and $t_0=\lfloor19n/100\rfloor$.
For $m\le i\le t_0$, use the notation
\begin{equation}\label{T5-construction}
 S_i=\Sigma^*(B_i),\quad C_i=A\setminus B_i,\quad
 c_i=|C_i|=n-i,\quad \text{ and }\quad  D_i=C_i\cup(-C_i)\cup\{0\}.
\end{equation}
At step $i$, where $m\le i<t_0$, choose $a\in C_i$ maximizing
$\lambda_{S_i}(a)$ and define
$B_{i+1}=B_i\cup\{a\}$. Then $|B_i|=i$ and
\begin{equation}\label{T5-increment}
 |S_{i+1}|-|S_i|=\max_{a\in C_i}\lambda_{S_i}(a).
\end{equation}
For $m\le i\le t_0$, we have $|S_i|\ge512n$ and $c_i\ge81n/100$.
Thus \Cref{l18} implies $\gen{C_i}=G$. Moreover, zero-sum freeness implies
\[
 S_i\cap(-\Sigma^*(C_i))=\{0\}.
\]
By \Cref{l3}, for sufficiently large $n$,
\begin{equation}\label{e86}
 |G\setminus S_i|\ge|\Sigma^*(C_i)|-1\ge\frac{5}{12}c_i^2-1 \ge\frac25c_i^2.
\end{equation}
In particular, $S_i$ is nonempty and proper.
We next show that each step either supplies the required subset
or satisfies a lower bound on the increment.

\begin{claim}\label{l6}
At each step $m\le i<t_0$, either the conclusion of \Cref{p10}
holds, or there is an integer $384\log(2n)\le j_i\le c_i/4$ such that
\begin{equation}\label{T5-step-bound}
 |S_{i+1}|-|S_i|
 \ge c_i+j_i-\frac{3(c_i+j_i)^2}
 {\min\{|S_i|,|G\setminus S_i|\}}.
\end{equation}
\end{claim}
\begin{proof}[Proof of \ref{l6}]
Suppose first that
$\kappa_r(D_i)<2c_i+1+\lceil768\log(2n)\rceil$.
Since $c_i\ge81n/100$, we may apply \Cref{p9} to $C_i$.
If its first conclusion holds, choose $H,g,C',R,v$ as supplied there.
Then the integer $u:=v|H|-|C'\setminus H|$ satisfies $0\le u<u_0$,
so \eqref{T5-thresholds} implies
\[
 (u+1)^4\le u_0^4\le n/2^{40}.
\]
These choices satisfy the conclusion of \Cref{p10}.
Otherwise, the second conclusion of \Cref{p9}, together with
\eqref{T5-increment}, establishes \eqref{T5-step-bound}.

It remains to consider
$\kappa_r(D_i)\ge2c_i+1+\lceil768\log(2n)\rceil$.
Set
\begin{equation}\label{T5-ji}
 j_i=\left\lfloor\frac{\lceil768\log(2n)\rceil+1}{2}\right\rfloor
 \quad\text{ and }\quad  a_i=c_i+j_i.
\end{equation}
As in \eqref{P4.7-e1}, the number $\tau_i$ of elements of order
two in $C_i$ is less than $3\log(2n)$. Since $c_i\ge81n/100$ and
$r=O(\log n)$, for sufficiently large $n$ we have
\begin{equation}\label{t-p-1}
	\text{$|D_i|=2c_i+1-\tau_i\ge\max\{a_i,r\}$ \quad and\quad  $a_i\ge r-1$.}
\end{equation}
The definition of $j_i$ also implies
$384\log(2n)\le j_i\le c_i/4$ and
\[
 2a_i\le2c_i+1+\lceil768\log(2n)\rceil,
\]
whence it follows from $\kappa_r(D_i)\ge2c_i+1+\lceil768\log(2n)\rceil$ that
 $\kappa_r(D_i)\ge2a_i$.
 
We show by induction that, for every integer $j\ge1$, we have
\begin{equation}\label{e11}
 |jD_i|\ge\min\{|G|-r+1,\ |D_i|+2a_i(j-1)\}.
\end{equation}
The assertion is immediate for $j=1$. Suppose it holds for $j-1$,
where $j\ge2$. If $|jD_i|<|G|-r+1$, then
$|(j-1)D_i|\ge|D_i|\ge r$ and $|G\setminus jD_i|\ge r$.
Thus $(j-1)D_i$ induces an $r$-separation of $D_i$, and
\[
 |jD_i|\ge|(j-1)D_i|+\kappa_r(D_i)
 \ge|(j-1)D_i|+2a_i.
\]
Together with the induction hypothesis, this proves \eqref{e11}.
If $|jD_i|\ge|G|-r+1$, the inequality \eqref{e11} already holds.

In view of \eqref{t-p-1}, the inequality \eqref{e11} implies
\[
 |jD_i|\ge\min\{|G|-a_i,(2j-1)a_i\}
 \quad\text{for every integer }j\ge3.
\]
We may therefore apply \Cref{l4} (with $D=D_i$, $a=a_i$, and $X=S_i$).
Here $S_i$ is nonempty and proper by \eqref{e86}.
As $D_i=C_i\cup(-C_i)\cup\{0\}$, it follows from \eqref{e8} and $\lambda_{S_i}(0)=0$ that 
\[
 \max_{x\in D_i}\lambda_{S_i}(x)=\max_{x\in C_i}\lambda_{S_i}(x).
\]
Together with \eqref{T5-increment}, this proves
\eqref{T5-step-bound} for the integer $j_i$ in \eqref{T5-ji}.
\qedhere[End of \ref{l6}]
\end{proof}

The following claim estimates the total increase when every step
satisfies \eqref{T5-step-bound}.

\begin{claim}\label{p1}
If the construction reaches $B_{t_0}$ and every step $m\le i<t_0$
satisfies \eqref{T5-step-bound} for some integer
$384\log(2n)\le j_i\le c_i/4$, then
\[
 |S_{t_0}|\ge nt_0-t_0^2/2+3n\log(2n).
\]
\end{claim}
\begin{proof}[Proof of \ref{p1}]
Since $c_i+j_i\le5c_i/4$,  by
\eqref{e86}, we obtain
\[
 \frac{3(c_i+j_i)^2}{\min\{|S_i|,|G\setminus S_i|\}}\le \frac{75c_i^2}{16}
 \left(\frac1{|S_i|}+\frac1{|G\setminus S_i|}\right)
 \le\frac{75c_i^2}{16|S_i|}+\frac{375}{32}
 \le\frac{6c_i^2}{|S_i|}+15.
\]
Thus \eqref{T5-step-bound} implies
\begin{equation}\label{e12}
 |S_{i+1}|-|S_i|
 \ge c_i+j_i-\frac{6c_i^2}{|S_i|}-15.
\end{equation}
Since $c_i\ge81n/100$, $|S_i|\ge512n$, and $c_i\le n$, the inequality 
\eqref{e12} implies $|S_{i+1}|-|S_i|\ge n/2$ for sufficiently
large $n$. Since \ref{l5} implies $|S_m|\ge 512n$, it follows that
\[
 |S_{m+j}|\ge n(512+j/2)
 \quad\text{for every integer }0\le j\le t_0-m,
\]
whence
\[
 \sum_{i=m}^{t_0-1}\frac{6c_i^2}{|S_i|}
 \le12n\sum_{j=0}^{t_0-m-1}\frac1{1024+j}
 \le12n\log(2n).
\]
Moreover,
\[
 \sum_{i=m}^{t_0-1}c_i
 =nt_0-\frac{t_0^2}{2}-nm+\frac{m^2}{2}+\frac{t_0-m}{2}
 \ge nt_0-\frac{t_0^2}{2}-48n\log(2n).
\]
Summing \eqref{e12} over $m\le i<t_0$ and using these two bounds,
we obtain
\begin{equation}\label{e82}
 |S_{t_0}|\ge nt_0-\frac{t_0^2}{2}
 +\sum_{i=m}^{t_0-1}j_i-60n\log(2n)-15n.
\end{equation}
By \eqref{T5-thresholds}, we have $t_0-m\ge n/6$, and hence
\begin{equation}\label{e83}
 \sum_{i=m}^{t_0-1}j_i\ge384(t_0-m)\log(2n)\ge64n\log(2n).
\end{equation}
Combining \eqref{e82} and \eqref{e83}, and using $\log(2n)\ge15$,
we obtain $|S_{t_0}|\ge nt_0-t_0^2/2+3n\log(2n)$,
as required.
\qedhere[End of \ref{p1}]
\end{proof}

Starting with $B_m$, stop if \Cref{l6} supplies the conclusion of
\Cref{p10}. Otherwise, adjoin the next greedy element.
If the construction does not stop before $t_0$, every step satisfies
\eqref{T5-step-bound}, and \Cref{p1} implies
\begin{equation}\label{e71}
 |\Sigma^*(B_{t_0})|\ge nt_0-t_0^2/2+3n\log(2n).
\end{equation}
Thus we obtain either the subset described in \Cref{p10} or the bound
\eqref{e71}. We use this alternative to prove Theorem \ref{t5} and Proposition \ref{p10}.

\medskip
Fix $\gamma_2=n_0$.
We prove \Cref{t5} by strong induction on $n$, uniformly over all
finite abelian groups. For $n<n_0$, the asserted lower bound is
nonpositive. Let $n\ge n_0$, assume the result for smaller
cardinalities, and suppose for a contradiction that
\begin{equation}\label{e55}
 |\Sigma^*(A)|<n^2/2-\gamma_2n.
\end{equation}
Then $|\Sigma^*(A)|<n(n+1)/2$, so the construction applies. If it
produces the subset described in \Cref{p10}, then \Cref{p2}.3 implies
$|\Sigma^*(A)|\ge n^2/2-n\ge n^2/2-\gamma_2n$, contrary to
\eqref{e55}. Otherwise, the inequality \eqref{e71}, the induction hypothesis on
$C_{t_0}=A\setminus B_{t_0}$, and \Cref{l1} imply
\begin{align*}
 |\Sigma^*(A)|
 &\ge|\Sigma^*(B_{t_0})|+|\Sigma^*(C_{t_0})|-1\\
 &\ge nt_0-\frac{t_0^2}{2}+3n\log(2n)
       +\frac{(n-t_0)^2}{2}-\gamma_2(n-t_0)-1\\
 &=\frac{n^2}{2}-\gamma_2n
       +\gamma_2t_0+3n\log(2n)-1\ge\frac{n^2}{2}-\gamma_2n,
\end{align*}
again contradicting \eqref{e55}. This proves \Cref{t5}.

\medskip
Finally, we prove \Cref{p10}. Keep $\gamma_2$ fixed and increase
only the threshold for this proposition so that
$3\log(2n)>\gamma_2+1$. Apply the same construction to $A$.
If the construction never produces the subset required in \Cref{p10},
it reaches $B_{t_0}$. Applying \Cref{t5} to $C_{t_0}$ and combining
it with \eqref{e71} and \Cref{l1}, we obtain
\begin{align*}
 |\Sigma^*(A)|&\ge |\Sigma^*(B_{t_0})|+|\Sigma^*(C_{t_0})|-1
 \ge nt_0-\frac{t_0^2}{2}+3n\log(2n)
       +\frac{(n-t_0)^2}{2}-\gamma_2(n-t_0)-1\\
 &=\frac{n^2}{2}+3n\log(2n)-\gamma_2(n-t_0)-1>\frac{n(n+1)}2,
\end{align*}
contrary to the hypothesis. Therefore the construction must produce
the subset required in \Cref{p10}.
\end{proof}

\section{The minimum number of subset sums}\label{s5}

We apply the structural reduction in \Cref{p10} to prove the lower
bound and determine the equality cases in \Cref{t1}. We use the bounds
for zero-sum free subsets of a subgroup from \Cref{l19} and first establish
bounds for the sum of positive integers when each value occurs a bounded
number of times. These estimates will be applied to the elements in the
subgroup and to the integers indicating the cosets containing the remaining elements.

Combining these bounds with the representation estimates from
\Cref{s3}, we show that, in the equality cases, the original set
contains exactly half the elements of the subgroup. We then show that the other elements fill
consecutive cosets, with at most one further element in the next coset.
The unique representation in \eqref{e1} restricts the length of this
collection of cosets and allows us to determine the extremal sets.

\begin{lemma}\label{l20}
Let $h\ge1$ be an integer, and let $S\in\mathcal F(\Z)$ be a
sequence of positive integers with $\mathsf v_j(S)\le h$ for every
positive integer $j$. Write $|S|=sh+r$, with $0\le r<h$, and set
 $\omega=\frac{hs(s+1)}2+(s+1)r$.
Then
\[
 \sigma(S)\ge \omega\quad\text{ and }\quad
 h\omega=\frac{|S|(|S|+h)}2+\frac{r(h-r)}2.
\]
Equality in the first inequality holds if and only if each integer
$1,\ldots,s$ occurs exactly $h$ times and the remaining $r$ entries
equal $s+1$. If some integer $j\in[1,s]$ occurs fewer than $h$ times, then
\[
 \sigma(S)-\omega\ge s+1-j.
\]
\end{lemma}
\begin{proof}
If a smaller positive integer occurs fewer than $h$ times while a
larger one occurs, replacing one occurrence of the larger integer by
the smaller one strictly decreases the sum. Thus the unique minimizing
sequence has $h$ copies of each of $1,\ldots,s$ and $r$ copies of $s+1$.
This proves the lower bound and its equality condition. Substituting
$|S|=sh+r$ yields the identity.

Suppose $j\in[1,s]$ occurs fewer than $h$ times.
At most $sh-1$ terms of $S$ belong to $[1,s]$, so some term is at
least $s+1$. Replacing that term by $j$ preserves the multiplicity
bound and decreases the sum by at least $s+1-j$. Since the resulting
sequence has sum at least $\omega$, we obtain
$\sigma(S)-\omega\ge s+1-j$.
\end{proof}

\begin{lemma}\label{l21}
Let $h\ge2$ and $t\ge1$ be integers, and let
$S=1^h\cdot2^h\cdot\ldots\cdot t^h\in\mathcal F(\Z)$.
Then $\mathsf r_S(j)\ge1$ for every integer $j\in[0,\sigma(S)]$,
and $\mathsf r_S(j)\ge2$ for every integer $j\in[1,\sigma(S)-1]$.
\end{lemma}
\begin{proof}
Partition the occurrences of $S$ into $1\cdot2\cdot\ldots\cdot t$
and the remaining $h-1$ copies of this sequence. Their subsequence
sums fill the intervals
\[
 [0,t(t+1)/2]\quad\text{and}\quad[0,(h-1)t(t+1)/2],
\]
respectively. Every integer in $[0,\sigma(S)]$ is a sum of integers
from these two intervals, and every integer in $[1,\sigma(S)-1]$
has at least two such expressions. Distinct expressions yield distinct indexed
representations using $S$, since their sums over the first copy differ.
This proves both assertions.
\end{proof}

The next lemma shows that the chosen subset of occurrence indices
contains either all or none of the occurrence indices $i$ for which $j_i>0$.

\begin{lemma}\label{l23}
Let $L/H=\gen{g+H}$ be cyclic, and let
$A=a_1\cdot\ldots\cdot a_m\in\mathcal F(L)$ be zero-sum free.
Choose $R\subset[1,m]$, and set $A^*=b_1\cdot\ldots\cdot b_m$,
where $b_i=-a_i$ for $i\in R$ and $b_i=a_i$ otherwise.
For every $i\in[1,m]$, choose an integer $j_i\ge0$ such that
$b_i\in j_ig+H$, and set $\ell=\sum_{i=1}^m j_i$.
Suppose that $\mathsf r_{A^*}(x)\ge2$ for every integer
$j\in[1,\ell-1]$ and every $x\in jg+H$.
Then either $j_i=0$ for every $i\in R$, or $j_i=0$ for every
$i\in[1,m]\setminus R$.
\end{lemma}
\begin{proof}
Since $A$ is zero-sum free, the identity \eqref{e-sequence-sign-representation} implies
 $\mathsf r_{A^*}\left(-\sum_{i\in R}a_i\right)=1$.
Since $b_i=-a_i$ for $i\in R$, this uniquely represented element
belongs to the coset $\bigl(\sum_{i\in R}j_i\bigr)g+H$.
All $j_i$ are nonnegative, so
 $0\le\sum_{i\in R}j_i\le\sum_{i=1}^m j_i=\ell$.
The hypothesis excludes $0<\sum_{i\in R}j_i<\ell$.
Thus either $\sum_{i\in R}j_i=0$ or
$\sum_{i\in[1,m]\setminus R}j_i=0$.
Nonnegativity of the $j_i$ now yields the conclusion.
\end{proof}

\medskip
\begin{proof}[\bf Proof of \Cref{t1}]
\stepcounter{proofscope}
We choose $d_0\ge4$ sufficiently large for all the estimates below.
We first verify the configurations in \Cref{t1}.2 and establish the
upper bound for $F(d)$. We then prove \ref{p11}, from which both
the lower bound and the necessity of the stated configurations follow.

Let $A$ be a $d$-element set of either form in \Cref{t1}.2. By \Cref{l19}, $\Sigma^*(B)=H$. Since $d\ge d_0\ge4$, we have $s\ge1$, so $\gen A=\gen{H,g}$.
For $b\in A\setminus H$, let $j_b=i$ when $b\in ig+H$,
where $1\le i\le s+1$, and set $\omega=\sum_{b\in A\setminus H}j_b$.
Then
$\omega=|H|s(s+1)/2$ in case~(a) and $\omega=(s+1)^2$ in case~(b).
The quotient-order conditions imply $\omega<|\gen A/H|$, whence
every nonempty subset of $A\setminus B$  has sum outside $H$.
Since $B$ is zero-sum free, we obtain that $A$ is zero-sum free.
The sequence of integers $j_b$, for $b\in A\setminus H$, has subsequence sums filling $[0,\omega]$.
Since $\Sigma^*(B)=H$, it follows that
\begin{equation}\label{e84}
 \Sigma^*(A)=\bigcup_{i=0}^{\omega}(ig+H), \quad \text{whence }\quad |\Sigma(A)|=|H|(\omega+1)-1
 =\left\lfloor\frac{d^2}{2}\right\rfloor+1.
\end{equation}

For every sufficiently large $d$, these configurations exist with $|H|=2$.
Indeed, write $d-1=2s+r$, where $r\in\{0,1\}$, and set
$\omega=(s+1)(s+r)$. Take $H=C_2\oplus\{0\}$ in
$C_2\oplus C_{\omega+1}$, $B=\{(1,0)\}$, and $g=(0,1)$;
 take $x=(0,s+1)$ for $r=1$. Then  \eqref{e84} establishes the upper bound \begin{equation}\label{upperbound}
 F(d)\le\lfloor d^2/2\rfloor+1.
 \end{equation}

For the lower bound and the necessity of the stated configurations,
it suffices to consider $d$-element zero-sum free sets $A\subset G$
with $d\ge d_0$ and
\[
 |\Sigma^*(A)|\le\left\lfloor\frac{d^2}{2}\right\rfloor+2.
\]
 Under this assumption,
$|\Sigma^*(A)|\le d(d+1)/2$, so \Cref{p10} applies.
Choose $H,g,C,R,v$ as there, and write $L=\gen{H,g}$ and
$C^*=(C\setminus R)\cup(-R)$. With these choices fixed, we prove
the following.

\begin{claim}\label{p11}
We have $|H|\in\{2,4,6\}$ and $|A\cap H|=|H|/2$.
Let $s$ and $r$ be the integers determined by
 $d-|H|/2=s|H|+r$, where $0\le r<|H|$.
 Then, writing $\omega=|H|s(s+1)/2+(s+1)r$,
\[
 |\Sigma^*(A)|\ge |H|(\omega+1).
\]
Furthermore, if $|\Sigma^*(A)|=\lfloor d^2/2\rfloor+2$, then
\[
 (|H|,r)\in\{(2,0),(2,1),(4,0),(6,0)\},
\]
and there is a subset $R_A\subset A\setminus H$ such that
$A^*=(A\setminus R_A)\cup(-R_A)$ consists of $A\cap H$, all the elements
of $g+H,\ldots,sg+H$, and exactly $r$ elements of $(s+1)g+H$.
For this choice of $A^*$, we also have
$\omega<|L/H|$, and every element of $ig+H$ has at least two
representations using $A^*$ for every integer $i\in[1,\omega-1]$.
\end{claim}
\begin{proof}[Proof of \ref{p11}]
We first prove that $|A\cap H|=|H|/2$, and hence
$|H|\in\{2,4,6\}$.

Set $u=v|H|-|C\setminus H|$ and
$e_0=(5u+8)(5u+9)/2\le36(u+1)^2$.
The choice in \Cref{p10} ensures that $|C|\ge4d/5$ and
$(u+1)^4\le d/2^{40}$. Moreover,
$|\Sigma^*(A)|\le\lfloor d^2/2\rfloor+2\le d(d+1)/2$.
Thus \Cref{p2}.2 implies $A\subset L$ and provides a subset
$R_A\subset A\setminus H$ with $R_A\cap C=R\setminus H$.
Set $A^*=(A\setminus R_A)\cup(-R_A)$. For every $b\in L$, let
$j_b\in[0,|L/H|-1]$ satisfy $b\in j_bg+H$, and set
$\ell=\sum_{b\in A^*}j_b$. By \Cref{p2}.2, we have
\begin{equation}\label{e72}
	|\Sigma^*(A)|\ge \left\{
 \begin{aligned}
 &|H|(\ell-5),&&\text{if }|H|\ge u+4,\\
  &|H|(\ell-|H|e_0),&&\text{if }|H|\le u+3.
 \end{aligned}
 \right.
\end{equation}
\Cref{p2}.2 also implies that
\begin{equation}\label{e73}
 |\Sigma^*(A)|\ge\frac{d^2}{2}
 +d(|H|/2-|A\cap H|)-2^{22}-326(u+1)^4.
\end{equation}
By \Cref{l19}.1, we have $|A\cap H|\le |H|/2$. If $|A\cap H|<|H|/2$, then
$|H|/2-|A\cap H|\ge1/2$, and hence the inequality \eqref{e73} yields
\[
 |\Sigma^*(A)|\ge d^2/2+d/2-2^{22}-326(u+1)^4>d^2/2+2
\]
for sufficiently large $d$, a contradiction. Therefore $|A\cap H|=|H|/2$.
\Cref{l19}.1 again implies $|H|\in\{2,4,6\}$ and
$\Sigma^*(A\cap H)=H$.

We next prove the lower bound $|\Sigma^*(A)|\ge|H|(\omega+1)$.
To apply \Cref{l12}.2(b), we first find sufficiently many consecutive
full $H$-cosets in $A^*$. Set $s_1=\lfloor3s/4\rfloor$.
We show that $A^*$ contains $g+H,\ldots,s_1g+H$ in full.
The positive integers $j_b$, for $b\in A^*\setminus H$, form a
sequence of length $d-|H|/2=s|H|+r$, with each value occurring at
most $|H|$ times. Thus \Cref{l20} implies
\[
 \ell\ge\omega\quad\text{and}\quad
 |H|\omega=\frac{d^2}{2}-\frac{|H|^2}{8}+\frac{r(|H|-r)}2.
\]
Combining this identity with \eqref{e72} and
$|\Sigma^*(A)|\le d^2/2+2$, we obtain, in the two respective cases,
\[\text{either}\quad 
 \ell-\omega\le5+\frac {|H|}8+\frac2{|H|}\le\frac{25}{4},
 \qquad\text{or}\quad
 \ell-\omega\le |H|e_0+\frac {|H|}8+\frac2{|H|}\le218(u+1)^2.
\]
Since $(u+1)^4\le d/2^{40}$, both bounds imply
$\ell-\omega<d/24$ for sufficiently large $d$.
If $jg+H\not\subset A^*$ for some
integer $j\in[1,s_1]$, the final bound in \Cref{l20}, applied to the
sequence of the integers $j_b$ for $b\in A^*\setminus H$, would imply
\[
 \ell-\omega\ge s+1-j\ge s/4+1>d/24,
\]
a contradiction. Thus $A^*$ contains each of the full cosets
$g+H,\ldots,s_1g+H$. If $s_1\ge|L/H|$, these cosets would include
$H$, contrary to $|A^*\cap H|=|H|/2$. Hence $s_1<|L/H|$.

We now verify that these full cosets, together with $A\cap H$,
satisfy the hypotheses of \Cref{l12}.2(b). This will allow us to
extend the representation estimates to all of $A$. Let
\[
 B_0^*=(A\cap H)\cup\bigcup_{i=1}^{s_1}(ig+H)
 \quad\text{ and }\quad  \omega_0=|H|s_1(s_1+1)/2.
\]
Each integer in $[1,s_1]$ occurs exactly $|H|$ times among the
$j_b$ with $b\in B_0^*\setminus H$. By \Cref{l21}, every integer
$i\in[0,\omega_0]$ is therefore the sum of the $j_b$ over a subset
of $B_0^*\setminus H$, with at least two distinct choices when
$1\le i\le\omega_0-1$. Since $\Sigma^*(A\cap H)=H$, adjoining
a suitable subset of $A\cap H$ represents any prescribed element
$x\in ig+H$ without changing the sum of the $j_b$.
Distinct choices outside $H$ yield distinct subsets of $B_0^*$.
Thus the representation conditions in \Cref{l12}.2(b) hold.
Moreover, with
$|H|\le6$ and $s_1\ge3d/(4|H|)-3$, we have
\[
 |H|(\omega_0-1)\ge\frac{9d^2}{32}-\frac94d|H|-\frac{63}{2}|H|^2
 >\frac{d^2}{4}+1\ge |\Sigma^*(A)|/2.
\]
Let
\[
 B_0=\bigl((A\setminus R_A)\cap B_0^*\bigr)
 \cup\bigl(R_A\cap(-B_0^*)\bigr).
\]
Then $B_0\subset A$, and replacing the elements of $R_A\cap B_0$
by their negatives transforms $B_0$ into $B_0^*$.
Apply \Cref{l12}.2(b) with $B=B_0$ and $R=R_A\cap B_0$.
Let $R_A'$ be the subset supplied by the lemma, and set
$A'=(A\setminus R_A')\cup(-R_A')$. Then
\[
 R_A'\cap B_0=R_A\cap B_0,
\]
so $B_0^*\subset A'$. Since $A\cap H\subset B_0$ and
$R_A\cap H=\emptyset$, we have $R_A'\cap H=\emptyset$ and
$A'\cap H=A\cap H$.
The sum $\ell_{A'}=\sum_{b\in A'}j_b$ satisfies
\begin{equation}\label{T1-extension}
 \ell_{A'}<|L/H|\quad\text{ and }\quad 
 |\Sigma^*(A)|\ge |H|(\ell_{A'}+1).
\end{equation}
The lemma also ensures that every element of $ig+H$ has at least two
representations using $A'$ for every integer $i\in[1,\ell_{A'}-1]$.
The sequence of integers $j_b$, for $b\in A'\setminus H$, has length
$d-|H|/2$, and each value occurs at most $|H|$ times. Therefore \Cref{l20} implies $\ell_{A'}\ge\omega$, and hence
\eqref{T1-extension} proves the required lower bound.

Finally, suppose that $|\Sigma^*(A)|=\lfloor d^2/2\rfloor+2$.
We determine the possible values of $|H|$ and $r$, and the structure
of $A'$. The identity for $|H|\omega$ above implies
\begin{equation}\label{e64}
 |H|(\omega+1)-d^2/2
 =|H|-|H|^2/8+r(|H|-r)/2.
\end{equation}
Since $|H|(\omega+1)\le|\Sigma^*(A)|=\lfloor d^2/2\rfloor+2$,
we have
\[
 |H|(\omega+1)-\frac{d^2}{2}\le
 \begin{cases}
 2,&\text{if $d$ is even},\\
 3/2,&\text{if $d$ is odd}.
 \end{cases}
\]
Together with $|H|\in\{2,4,6\}$, $0\le r<|H|$, and
$d=s|H|+r+|H|/2$, it follows from \eqref{e64} that
\[
 (|H|,r)\in\{(2,0),(2,1),(4,0),(6,0)\}.
\]
For each of these pairs, $|H|(\omega+1)=\lfloor d^2/2\rfloor+2$.
Thus \eqref{T1-extension} and $\ell_{A'}\ge\omega$ imply
\[
 |\Sigma^*(A)|=|H|(\ell_{A'}+1)=|H|(\omega+1)
 \quad\text{ and }\quad  \ell_{A'}=\omega.
\]
By the equality condition in \Cref{l20}, each integer in $[1,s]$
occurs exactly $|H|$ times among the $j_b$ with $b\in A'\setminus H$,
and the remaining $r$ integers equal $s+1$.
Since $A'\cap H=A\cap H$, the set $A'$ therefore consists of
$A\cap H$, the full cosets $g+H,\ldots,sg+H$, and exactly $r$
elements of $(s+1)g+H$.
Moreover, \eqref{T1-extension} implies $\omega<|L/H|$, and the
representations obtained from \Cref{l12}.2(b) apply to every element
of $ig+H$ for every integer $i\in[1,\omega-1]$.
Hence $R_A'$ satisfies all the required properties.
\qedhere[End of \ref{p11}]
\end{proof}

\medskip
 1. In view of \eqref{upperbound}, it suffices to show $F(d)\ge\lfloor d^2/2\rfloor+1$ for all $d\ge d_0$.
Let $A$ be a $d$-element zero-sum free set with $d\ge d_0$.
If $|\Sigma^*(A)|>\lfloor d^2/2\rfloor+2$, the required lower bound
is immediate. Otherwise choose $H,g,C,R,v$ as in \Cref{p10}.
By \Cref{p11}, we have $|H|\in\{2,4,6\}$ and
\[
 |\Sigma^*(A)|
 \ge |H|\left(|H|s(s+1)/2+(s+1)r+1\right)
 \ge\left\lfloor d^2/2\right\rfloor+2,
\]
where $d=s|H|+r+|H|/2$ and $0\le r<|H|$.
Since $0\notin\Sigma(A)$, this proves
$F(d)\ge\lfloor d^2/2\rfloor+1$.

\medskip
 2.
Let $A$ be a $d$-element zero-sum free set with
$|\Sigma(A)|=\lfloor d^2/2\rfloor+1$.
Then $|\Sigma^*(A)|=\lfloor d^2/2\rfloor+2$.
Choose $H,g,C,R,v$ as in \Cref{p10}, and set $L=\gen{H,g}$.
By \Cref{p11}, there is a subset $R_A\subset A\setminus H$ such that
$A^*=(A\setminus R_A)\cup(-R_A)$ consists of $B=A\cap H$,
the full cosets $g+H,\ldots,sg+H$, and $r$ elements of $(s+1)g+H$,
where
\[
 (|H|,r)\in\{(2,0),(2,1),(4,0),(6,0)\}.
\]
Moreover, $|B|=|H|/2$, and, writing
$\omega=|H|s(s+1)/2+(s+1)r$, we have $\omega<|L/H|$.
Every element of $ig+H$ has at least two representations using $A^*$
for every integer $i\in[1,\omega-1]$.

By \Cref{l23}, either $R_A=\emptyset$ or $R_A=A\setminus H$.
Hence $A$ consists of $B$, the full cosets $g+H,\ldots,sg+H$,
and $r$ elements of $(s+1)g+H$, after replacing $g$ by $-g$
if necessary.

By \Cref{l19}.1, $B$ generates $H$. Since $s\ge1$, we have
$\gen A=\gen{H,g}=L$. Thus $\omega<|L/H|$ verifies the required
quotient-order condition. This proves that $A$ has one of the forms
in \Cref{t1}.2. The converse was verified at the beginning of the proof.
\end{proof}

\section{Olson constants and the inverse result}\label{s6}

We first apply \Cref{t1}.1 to bound the Olson constant of every
finite abelian group of sufficiently large order, and construct
large zero-sum free subsets of cyclic groups. For odd $n$, we then
determine the possible groups $G$ of order $n$ and zero-sum free
subsets $A\subset G$ satisfying $n\le |A|(|A|+1)/2-2$.
This description establishes
\Cref{t2}.2 and, together with the bounds and constructions below,
completes the proof of \Cref{t2}.1.
All thresholds in this section are absolute.

\begin{proposition}\label{p14}
For every sufficiently large positive integer $n$, the following hold.
\begin{enumerate}[label=\textup{\arabic*.}]
\item Every finite abelian group $G$ of order $n$ satisfies
\[
 \Ol(G)\le1+\left\lfloor\sqrt{2n-3}\right\rfloor
 \le\left\lceil\sqrt{2n}\right\rceil.
\]
In particular, every subset of $G$ of cardinality at least $\sqrt{2n}$
contains a nonempty zero-sum subset.
\item For every integer $d\ge3$ with $d(d+1)/2\le n+1$, the cyclic
group $C_n$ contains a zero-sum free subset of cardinality $d$.
Moreover, if a finite abelian group $G$ of order $n$ has a subgroup
$H$ of order two such that $G/H$ is cyclic, then $G$ contains a
zero-sum free subset of cardinality $\lfloor\sqrt{2n-3}\rfloor$.
Consequently,
\[
 \Ol(G)=1+\left\lfloor\sqrt{2n-3}\right\rfloor.
\]
\end{enumerate}
\end{proposition}

\begin{proof}
1. Let $d_0$ be as in \Cref{t1}. Since $n$ is sufficiently large,
we may assume $(d_0-1)^2\le2n-3$.
Let $A\subset G$ be zero-sum free.
If $|A|<d_0$, then $|A|^2\le2n-3$.
Otherwise, \Cref{t1}.1 implies
\[
 \left\lfloor |A|^2/2\right\rfloor+1
 \le|\Sigma(A)|\le n-1,
\]
which again implies $|A|^2\le2n-3$.
Thus every zero-sum free subset of $G$ has cardinality at most
$\lfloor\sqrt{2n-3}\rfloor$, and hence
\[
 \Ol(G)\le1+\lfloor\sqrt{2n-3}\rfloor
 \le\left\lceil\sqrt{2n}\right\rceil,
\]
where the second inequality follows from
$\lfloor\sqrt{2n-3}\rfloor<\left\lceil\sqrt{2n}\right\rceil$.

\medskip
2. Let $d\ge3$ satisfy $d(d+1)/2\le n+1$, and take
\[
 A=\{-2,1,3,4,\ldots,d\}\subset C_n.
\]
For sufficiently large $n$, these are $d$ distinct residues.
The positive elements have sum $d(d+1)/2-2\le n-1$, so every
nonempty integer subset sum lies in $[-2,n-1]$.
If a nonempty subset of $A$ has sum zero in $C_n$, then the sum
of its integer representatives lies in $[-2,n-1]$ and is divisible
by $n$. Since $n>2$, this sum must equal zero, which would require
a subset of $\{1,3,4,\ldots,d\}$ with sum $2$.
No such subset exists. Thus $A$ is zero-sum free with $|A|=d$.

Now let $G$ be a finite abelian group of order $n$ with a subgroup
$H=\{0,h\}$ of order two such that $G/H$ is cyclic. Write $n=2m$
and choose $g\in G$ such that $G/H=\gen{g+H}$.
Set $b=\lfloor\sqrt{4m-3}\rfloor$ and write $b-1=2s+r$,
where $s\ge0$ and $r\in\{0,1\}$. Define
\[
 A=\begin{cases}
 \{h\}\cup\displaystyle\bigcup_{i=1}^{s}(ig+H),&\text{if }r=0,\\
 \{h\}\cup\displaystyle\bigcup_{i=1}^{s}(ig+H)
 \cup\{(s+1)g\},&\text{if }r=1.
 \end{cases}
\]
Set $\omega=(s+1)(s+r)$. As
\[
 4\omega=b^2-1+r\le b^2\le4m-3<4m,
\]
we have $\omega<m$. Thus the cosets used in the construction are
distinct, and $|A|=2s+1+r=b$.
For $a\in A\setminus H$, let $j_a=i$ when $a\in ig+H$.
Then $\sum_{a\in A\setminus H}j_a=\omega$.
Every subset $T\subset A$ meeting $A\setminus H$ satisfies
\[
 1\le\sum_{a\in T\setminus H}j_a\le\omega<m,
\]
so its sum has nonzero image in $G/H$.
The only nonempty subset of $A$ contained in $H$ is $\{h\}$,
whose sum is nonzero. Hence $A$ is zero-sum free with
$|A|=b=\lfloor\sqrt{2n-3}\rfloor$.
Together with Item~1, this proves the asserted equality for $\Ol(G)$.
\end{proof}

\begin{proof}[\bf Proof of \Cref{t2}]
We assume throughout that $n$ is sufficiently large for all the
results and estimates below.

We first establish Item~1 for even $n$.
By \Cref{p14}.1, every group $G$ of order $n$ satisfies
$\Ol(G)\le \left\lceil\sqrt{2n}\right\rceil$.
For even $n$, \Cref{p14} implies
 $\Ol(C_n)=1+\lfloor\sqrt{2n-3}\rfloor$.
Since $4\mid2n$, the square $(\left\lceil\sqrt{2n}\right\rceil-1)^2$ is smaller
than $2n$ by at least $3$, whence
\[
 \left(\left\lceil\sqrt{2n}\right\rceil-1\right)^2\le2n-3
 <\left(\left\lceil\sqrt{2n}\right\rceil\right)^2.
\]
It follows that $\Ol(C_n)=\left\lceil\sqrt{2n}\right\rceil$,
which proves Item~1 in this case. 

Suppose now that $|G|=n$ is odd. We first determine the possible groups $G$ and zero-sum free
subsets $A\subset G$ satisfying
\[
 n\le |A|(|A|+1)/2-2.
\]
This inequality ensures that $|A|$ is sufficiently large and
$$|\Sigma^*(A)|\le n\le |A|(|A|+1)/2-2,$$ so \Cref{p10} applies.
The following four assertions determine the possible subgroup orders
and the relevant parameters.
\stepcounter{proofscope}

\begin{claim}\label{p13}
There are a subgroup $H<G$, an element $g\in G$, and a subset $R\subset A\setminus H$ such that, writing $L=\gen{H,g}$, we have
 $|H|\in\{1,3,5,7,9\}$, $|A\cap H|=(|H|-1)/2$,
and $A^*:=(A\setminus R)\cup(-R)\subset L$ contains every element of $g+H,\ldots,s_1g+H$, where
\[
 |A|-(|H|-1)/2=s|H|+r,\quad \text{ with }\quad 0\le r<|H|\quad \text{ and }\quad s_1=\lfloor3s/4\rfloor.
\]
Moreover, with $\omega_0=|H|s_1(s_1+1)/2$, we have
\[
 |H|(\omega_0-36|H|)>\frac{|\Sigma^*(A)|}{2}.
\]
\end{claim}
\begin{proof}[Proof of \ref{p13}]
Choose $H,g,C,v$ as in \Cref{p10}, and write $L=\gen{H,g}$ and
$u=v|H|-|C\setminus H|$. Then $|C|\ge4|A|/5$ and
$(u+1)^4\le |A|/2^{40}$. Since
$|\Sigma^*(A)|\le |A|(|A|+1)/2-2$, \Cref{p2}.2 applies.
It follows that $A\subset L$, and there is a subset
$R\subset A\setminus H$ for which $A^*=(A\setminus R)\cup(-R)$
satisfies the estimates below. For every $b\in L$, let
$j_b\in[0,|L/H|-1]$ be the unique integer such that $b\in j_bg+H$.
Set $\ell=\sum_{b\in A^*}j_b$ and
$e_0=(5u+8)(5u+9)/2\le36(u+1)^2$. By \Cref{p2}.2, we have
\begin{equation}\label{e74}
 |\Sigma^*(A)|\ge
 \begin{cases}
 	|H|(\ell-5),&\text{if }|H|\ge u+4,\\
 	|H|(\ell-|H|e_0),&\text{if }|H|\le u+3,
 \end{cases}
\end{equation}
and
\begin{equation}\label{e75}
 |\Sigma^*(A)|\ge\frac{|A|^2}{2}
 +|A|(|H|/2-|A\cap H|)-2^{22}-326(u+1)^4.
\end{equation}

We first show that $|A\cap H|=(|H|-1)/2$.
Since $|G|$ is odd, we obtain that $H$ has odd order, and zero-sum freeness implies
$|A\cap H|\le(|H|-1)/2$. If this inequality were strict, then
$|A\cap H|\le(|H|-3)/2$, so \eqref{e75} and $(u+1)^4\le |A|/2^{40}$ would imply
\[
 |\Sigma^*(A)|\ge\frac{|A|^2}{2}+\frac{3|A|}{2}
 -2^{22}-326(u+1)^4
 >\frac{|A|(|A|+1)}2-2
\]
for sufficiently large $|A|$, contrary to our assumption.
Thus $|A\cap H|=(|H|-1)/2$, and \Cref{l19}.2 implies
$|H|\in\{1,3,5,7,9\}$.

We next prove that $A^*$ contains $g+H,\ldots,s_1g+H$ in full.
Write $|A|-(|H|-1)/2=s|H|+r$, where $s\ge 0$ and $0\le r<|H|$, and set
\[
 \omega=\frac{|H|s(s+1)}2+(s+1)r
 \quad\text{ and }\quad  s_1=\lfloor3s/4\rfloor.
\]
Since $R\cap H=\emptyset$, we have $A^*\cap H=A\cap H$.
The positive integers $j_b$, for $b\in A^*\setminus H$, therefore
form a sequence of length $s|H|+r$, with each value occurring at
most $|H|$ times. By \Cref{l20}, we obtain
\[
 \ell\ge\omega\quad\text{and}\quad
 |H|\omega=\frac{|A|(|A|+1)}2
 -\frac{|H|^2-1}{8}+\frac{r(|H|-r)}2.
\]
Comparing this identity with \eqref{e74} and the assumed upper
bound on $|\Sigma^*(A)|$, it follows from $|H|\le9$ and
$e_0\le36(u+1)^2$ that
\[
 0\le\ell-\omega\le326(u+1)^2=o(|A|).
\]
If $jg+H\not\subset A^*$ for some integer $j\in[1,s_1]$,
then fewer than $|H|$ of these integers equal $j$.
The final estimate in \Cref{l20} would therefore imply
\[
 \ell-\omega\ge s+1-j\ge s/4+1
 >\frac{|A|}{4|H|}\ge\frac{|A|}{36},
\]
a contradiction for sufficiently large $|A|$.
Thus all the cosets $g+H,\ldots,s_1g+H$ are contained in $A^*$.
Moreover, $s_1<|L/H|$, since otherwise these cosets would include
$H$, contrary to $|A^*\cap H|=(|H|-1)/2$.

It remains to verify the bound involving
$\omega_0=|H|s_1(s_1+1)/2$.
Since $s_1\ge3|A|/(4|H|)-3$ and $|H|\le9$, we have
\[
 |H|(\omega_0-36|H|)
 \ge\frac{9|A|^2}{32}-\frac94|A||H|-\frac{63}{2}|H|^2
 >\frac{|A|(|A|+1)}4-1
 \ge\frac{|\Sigma^*(A)|}{2}
\]
for sufficiently large $|A|$, as required.
\qedhere[End of \ref{p13}]
\end{proof}

Fix $H,g,R,s,r,s_1$ as in \Cref{p13}, and set
\[
 L=\gen{H,g}\quad\text{and}\quad \omega_0=\frac{|H|s_1(s_1+1)}2.
\]
For every $b\in L$, let $j_b\in[0,|L/H|-1]$ be the unique integer
such that $b\in j_bg+H$. Set
\[
 B=A\cap H,\qquad
 B_0^*=B\cup\bigcup_{i=1}^{s_1}(ig+H),\quad\text{and}\quad
 \omega=\frac{|H|s(s+1)}2+(s+1)r.
\]
To apply \Cref{l12}.2 with $B_0^*$, define
\[
 B_0=\bigl((A\setminus R)\cap B_0^*\bigr)
 \cup\bigl(R\cap(-B_0^*)\bigr)\subset A.
\]
Replacing the elements of $R\cap B_0$ by their negatives transforms
$B_0$ into $B_0^*$. In each application of \Cref{l12}.2 below,
we use the initial subset $B_0$ and negate the elements of $R\cap B_0$.
Denote the subset of $A$ supplied by the lemma by $R_A'$, and write
\[
 A'=(A\setminus R_A')\cup(-R_A')\quad\text{ and }\quad 
 \ell_{A'}=\sum_{b\in A'}j_b.
\]
The lemma ensures that $R_A'\cap B_0=R\cap B_0$, so exactly the
elements of $R\cap B_0$ are replaced by their negatives within $B_0$.
Consequently, $B_0^*\subset A'$. Since $B\subset B_0$ and
$R\cap H=\emptyset$, we also have $R_A'\cap H=\emptyset$ and
$A'\cap H=B$.
Thus the positive integers $j_b$, for $b\in A'\setminus H$,
form a sequence of length $|A|-(|H|-1)/2=s|H|+r$, with each
value occurring at most $|H|$ times. By \Cref{l20}, every such
extension satisfies $\ell_{A'}\ge\omega$.

We next show that $H$ is nontrivial.

\begin{claim}\label{c2}
We have $|H|\ne1$.
\end{claim}
\begin{proof}[Proof of \ref{c2}]
Suppose $|H|=1$. Then $A\cap H=\emptyset$, $L=\gen g$ is cyclic,
and $B_0^*=\{g,2g,\ldots,s_1g\}$.
Since $|A|$ is sufficiently large, we may assume that $s_1\ge4$.
The sequence $1\cdot\ldots\cdot s_1$ represents every integer in
$[0,\omega_0]$, with at least two indexed representations throughout
$[3,\omega_0-3]$, where $\omega_0=s_1(s_1+1)/2$.

By \Cref{p13}, we obtain $\omega_0-5>|\Sigma^*(A)|/2$.
Apply \Cref{l12}.2(a) with $B=B_0$, the subset $R\cap B_0$
whose elements are replaced by their negatives, $k=3$, and
$v=\omega_0-5$,
 ensuring that $1\le j_b\le\omega_0-5$ for every
$b\in A'\setminus B_0^*$, where $R_A'$ and $A'$ are as above.

Adjoining these elements one at a time preserves the interval of integer subset
sums and the interval on which every integer has two representations.
Consequently, the sequence of integers $j_b$, for $b\in A'$, represents
every integer in $[0,\ell_{A'}]$, with at least two indexed
representations throughout $[3,\ell_{A'}-3]$.

We now deduce that
\begin{equation}\label{e85}
 \ell_{A'}\le|L|+1.
\end{equation}
Otherwise, each $i\in\{0,1,2\}$ has representations with integer
sums $i$ and $i+|L|$, corresponding to distinct subsets of $A'$.
Since $b=j_bg$ for every $b\in A'$ and $|L|g=0$, both subsets
have sum $ig$ in $L$.
Every integer $i\in[3,|L|-1]$ belongs to
$[3,\ell_{A'}-3]$, so $ig$ also has two representations using $A'$.
Thus every element of $L$ has at least two representations,
contrary to the unique representation of $-\sigma(R_A')$
in \eqref{e1}. This proves \eqref{e85}.

Finally, since $|H|=1$, the integers $j_b$, for $b\in A'$, are positive and distinct,
so $\ell_{A'}\ge|A|(|A|+1)/2$. Together with \eqref{e85}, this yields
\[
 |G|\ge|L|\ge\ell_{A'}-1
 \ge\frac{|A|(|A|+1)}2-1,
\]
contrary to $|G|\le |A|(|A|+1)/2-2$.
\qedhere[End of \ref{c2}]
\end{proof}

We now have $|H|\in\{3,5,7,9\}$.
The next assertion verifies the representation conditions needed
for \Cref{l12}.2(a) when $|H|=3,5$, and for \Cref{l12}.2(b)
when $|H|=7,9$. Recall that $\omega_0=\frac{|H|s_1(s_1+1)}2$.
\begin{claim}\label{c3}
For every integer $i\in[1,\omega_0-1]$ and every $x\in ig+H$,
there are two distinct subsets $T_1,T_2\subset B_0^*$ such that
 $\sigma(T_1)=\sigma(T_2)=x$.
If $|H|=7$ or $9$, these subsets can be chosen to satisfy
\[
 \sum_{b\in T_1}j_b=\sum_{b\in T_2}j_b=i.
\]
In these two cases, for each $i\in\{0,\omega_0\}$ and every
$x\in ig+H$, there is also a subset $T\subset B_0^*$ such that
$\sigma(T)=x$ and $\sum_{b\in T}j_b=i$.
\end{claim}
\begin{proof}[Proof of \ref{c3}]
Suppose first that $|H|=3$ or $5$. Since $H$ has prime order, we obtain
\[
 \Sigma_k(ig+H)=kig+H
 \quad\text{for every integer }i\text{ and every }k\in[1,|H|-1].
\]

We prove by induction on $i\in[1,s_1]$ that $\bigcup_{k=1}^i(kg+H)$ represents every
element of $jg+H$ for $1\le j\le |H|i(i+1)/2-1$.
The case $i=1$ follows from the displayed identity.
For $i\ge2$, set $\ell=|H|i(i-1)/2$.
By that identity and the induction hypothesis, selecting $k$ elements
of $ig+H$ for $0\le k\le|H|$ covers the respective ranges
\[
 [1,\ell-1],\qquad
 [ki,ki+\ell]\ \text{ with }1\le k<|H|,\qquad \text{ and }\quad 
 [|H|i+1,|H|i+\ell-1],
\]
whose union is $[1,\ell+|H|i-1]$, since $\ell\ge i$.

Fix $b\in B$. For every integer $i\in[1,\omega_0-1]$ and every
$x\in ig+H$, the preceding result supplies subsets
$U,V\subset\bigcup_{j=1}^{s_1}(jg+H)$ with
$\sigma(U)=x$ and $\sigma(V)=x-b$.
Then $T_1=U$ and $T_2=V\cup\{b\}$ both have sum $x$ and are
distinct, since only $T_2$ contains $b$.

Now suppose $|H|=7$ or $9$. By \Cref{l19}.2, we have $\Sigma^*(B)=H$.
Each integer in $[1,s_1]$ occurs exactly $|H|$ times among the
$j_b$ with $b\in B_0^*\setminus H$.
Thus \Cref{l21} supplies, for every integer $i\in[0,\omega_0]$,
a subset $U\subset B_0^*\setminus H$ with
$\sum_{b\in U}j_b=i$, with two distinct choices of $U$ when
$1\le i\le\omega_0-1$.
For every $x\in ig+H$, we have $x-\sigma(U)\in H$.
Choose $V\subset B$ with $\sigma(V)=x-\sigma(U)$.
Then $T=U\cup V$ satisfies
\[
 \sigma(T)=x\quad\text{and}\quad \sum_{b\in T}j_b=i.
\]
Two distinct choices of $U$ yield distinct subsets $T$, since their
intersections with $B_0^*\setminus H$ differ.
This proves all the assertions.
\qedhere[End of \ref{c3}]
\end{proof}

\begin{claim}\label{a1}
We have $|H|=5$, $r=0$, $G=L$, 
 $\ell_{A'}=\omega=|L/H|$, and 
 $n=\frac{25s(s+1)}2=\frac{|A|(|A|+1)}2-3$.
In particular, $n\in\mathcal E$.
\end{claim}
\begin{proof}[Proof of \ref{a1}]
By \Cref{c2}, $|H|\in\{3,5,7,9\}$.
In each case, \Cref{p13} implies
\[
 |H|(\omega_0-1)>|\Sigma^*(A)|/2.
\]
We apply \Cref{l12}.2 with the initial subset $B_0$ and negate
the elements of $R\cap B_0$, as specified above.
Recall that $\sum_{b\in B_0^*}j_b=\omega_0$ and
$\ell_{A'}\ge\omega$.

Suppose $|H|=7$ or $9$. By \Cref{c3}, the hypotheses of
\Cref{l12}.2(b) hold, so
\[
 \begin{aligned}
 |G|&\ge|\Sigma^*(A)|\ge|H|(\ell_{A'}+1)\ge|H|(\omega+1)\\
 &=\frac{|A|(|A|+1)}2+|H|-\frac{|H|^2-1}{8}
   +\frac{r(|H|-r)}2.
 \end{aligned}
\]
For $|H|=7$ or $9$, this implies
$|G|\ge |A|(|A|+1)/2-1$, contrary to our assumption.
Thus $|H|=3$ or $5$.

For these two values, \Cref{c3} allows us to apply
\Cref{l12}.2(a) with $k=1$ and $v=\omega_0-1$, implying that
 $\ell_{A'}-1<|L/H|$ and ensuring that every
element of $ig+H$ has at least two representations using $A'$
for every integer $i\in[1,\ell_{A'}-1]$.
Since $\ell_{A'}\le|L/H|$, we obtain
\begin{equation}\label{T2-A4-order-bound}
 \begin{aligned}
 |G|&\ge|L|=|H||L/H|\ge|H|\ell_{A'}\ge|H|\omega\\
 &=\frac{|A|(|A|+1)}2-\frac{|H|^2-1}{8}
   +\frac{r(|H|-r)}2.
 \end{aligned}
\end{equation}
If $|H|=3$, this again implies $|G|\ge|A|(|A|+1)/2-1$.
Thus we may assume $|H|=5$. Moreover, $r\ne0$ would imply
$r(5-r)/2\ge2$ and the same contradiction. Thus $r=0$.

Substituting $|H|=5$ and $r=0$ into \eqref{T2-A4-order-bound},
and using $|G|\le |A|(|A|+1)/2-2$, we obtain
\[
 5\omega=\frac{|A|(|A|+1)}2-3
 \le5\ell_{A'}\le5|L/H|\le|G|\le5\omega+1.
\]
All four quantities $5\omega$, $5\ell_{A'}$, $5|L/H|$, and $|G|$
are multiples of five, so they are equal.
Consequently, $G=L$, $\ell_{A'}=\omega=|L/H|$, and
\[
 n=5\omega=\frac{25s(s+1)}2
 =\frac{|A|(|A|+1)}2-3.
\]
Since $n$ is odd, we obtain $s\equiv1,2\pmod4$, whence $n\in\mathcal E$.
\qedhere[End of \ref{a1}]
\end{proof}

We now determine the original set $A$ and prove that $G$ is cyclic.
By \Cref{a1}, we have $|H|=5$, $r=0$, and $\ell_{A'}=\omega=|L/H|$.
Thus equality holds in \Cref{l20}, so $A'$ consists of $B$ and
the full cosets $g+H,\ldots,sg+H$.
By \Cref{c3} and \Cref{l12}.2(a), every element of $ig+H$ has at least
two representations using $A'$ for every integer $i\in[1,|L/H|-1]$.
Since $j_b>0$ for $b\in A'\setminus H$, \Cref{l23} implies
$R_A'=\emptyset$ or $R_A'=A\setminus H$.
After replacing $g$ by $-g$ if necessary, the original set has the form
\[
 A=B\,\sqcup\!\bigcup_{i=1}^s(ig+H)\quad \text{ and }\quad B=A\cap H.
\]

To prove that $G$ is cyclic, set $e=|L/H|g\in H$.
The elements of $H$ sum to zero because $|H|=5$, so
\[
 \sigma(A\setminus H)=\frac{5s(s+1)}2g=|L/H|g=e\in H,
\]
where $5s(s+1)/2=|L/H|$ by \Cref{a1}.
Since $A$ is zero-sum free, we obtain $e\ne0$ and hence $H=\gen e\subset\gen g$.
Together with $G=L=\gen{H,g}$, this implies $G=\gen g$ is cyclic.

We also have $-e\notin\Sigma^*(B)$, since otherwise $A\setminus H$, together with a subset of $B$,
would have sum zero. To determine $B$, identify $H=\langle e\rangle$ with $C_5$ by
sending $e$ to $1$.
Zero-sum freeness excludes $0$ from $B$, and
$-e\notin\Sigma^*(B)$ excludes $-1$.
By \Cref{p13} and \Cref{a1}, we obtain $|B|=(|H|-1)/2=2$.
Thus its two elements lie in $\{1,2,3\}$. The pair $\{2,3\}$ sums
to zero, while $\{1,3\}$ sums to $-1$, so only $\{1,2\}$ remains.
Returning to $H$, we obtain $B=\{e,2e\}$.
Choosing $g$ as the generator $1$ of $C_{|G|}$ yields the form stated in \Cref{t2}.2.

Conversely, we will show that every set of the stated form is zero-sum free.
Indeed, $B=\{e,2e\}$, and the positive integers $j_b$, for $b\in A\setminus H$, have sum
$5s(s+1)/2=|L/H|$.
If a subset $T\subset A$ satisfies
$\emptyset\ne T\setminus H\subsetneq A\setminus H$, then
\[
 1\le\sum_{b\in T\setminus H}j_b\le|L/H|-1,
\]
so $\sigma(T)\notin H$ and hence $\sigma(T)\ne0$.
If $T\setminus H=A\setminus H$, then
$\sigma(T)=e+\sigma(T\cap B)\in\{e,2e,3e,4e\}$, which also
excludes zero. Finally, $B$ is zero-sum free, so $A$ is zero-sum free.
We have therefore determined all possible groups $G$ and zero-sum free
subsets $A\subset G$ satisfying $n\le|A|(|A|+1)/2-2$ for odd $n$.

\medskip
We now prove Item~2.
Let $n=25s(s+1)/2\in\mathcal E$ with
$s\equiv1,2\pmod4$. For sufficiently large $s$, we have
\[
 (5s+2)^2<2n<(5s+3)^2,
\]
and hence
\begin{equation}\label{T2-exceptional-size}
 \left\lceil\sqrt{2n}\right\rceil-1=5s+2
 \quad\text{ and }\quad 
 {{\lceil\sqrt{2n}\rceil}\choose{2}}=n+3.
\end{equation}
For a subset $A\subset G$ of cardinality
$\left\lceil\sqrt{2n}\right\rceil-1$, the equation \eqref{T2-exceptional-size}
implies $|A|=5s+2$ and $|A|(|A|+1)/2=n+3$.
Thus, if $A$ is zero-sum free, the preceding result shows that
$G$ is cyclic and $A$ has the asserted form under a suitable
isomorphism $G\cong C_n$. The converse was verified above.
This proves Item~2.

\medskip
We return to Item~1, for which only odd $n$ remains.
Since $2n$ is not a square, we obtain
\[
\left (\left\lceil\sqrt{2n}\right\rceil-2\right)
 \left(\left\lceil\sqrt{2n}\right\rceil-1\right)
 <\left(\left\lceil\sqrt{2n}\right\rceil-1\right)^2<2n.
\]
By \Cref{p14}.2, the group $C_n$ therefore contains a zero-sum free subset
of cardinality $\left\lceil\sqrt{2n}\right\rceil-2$.
In particular, $\Ol(C_n)\ge\left\lceil\sqrt{2n}\right\rceil-1$.

If $n\in\mathcal E$, Item~2 supplies a zero-sum free subset of $C_n$
with $\left\lceil\sqrt{2n}\right\rceil-1$ elements and excludes such
subsets in every noncyclic group of order $n$.
Together with \Cref{p14}.1, this proves
\[
 \Ol(C_n)=\left\lceil\sqrt{2n}\right\rceil
 \quad\text{and}\quad
 \Ol(G)\le\left\lceil\sqrt{2n}\right\rceil-1
 \quad\text{if $G$ is noncyclic}.
\]

Suppose now that $n\notin\mathcal E$. If
 ${{\lceil\sqrt{2n}\rceil}\choose{2}}\le n+1$,
then \Cref{p14}.2 constructs a zero-sum free subset of $C_n$
with $\left\lceil\sqrt{2n}\right\rceil-1$ elements.
Together with the upper bound in \Cref{p14}.1, this yields
\[
 \Ol(G)\le\Ol(C_n)=\left\lceil\sqrt{2n}\right\rceil.
\]
If instead
 ${{\lceil\sqrt{2n}\rceil}\choose{2}}>n+1$,
we show that no group of order $n$ contains a zero-sum free subset
of cardinality $\left\lceil\sqrt{2n}\right\rceil-1$.
Indeed, any such subset $A$ would satisfy
\[
 \frac{|A|(|A|+1)}2
 ={{\lceil\sqrt{2n}\rceil}\choose{2}}\ge n+2,
\]
since this quantity is an integer.
Then \Cref{a1} would imply $n\in\mathcal E$, a contradiction.
Consequently, $\Ol(G)\le\left\lceil\sqrt{2n}\right\rceil-1$.
The zero-sum free subset of $C_n$ with
$\left\lceil\sqrt{2n}\right\rceil-2$ elements constructed above
shows that this bound is attained by $C_n$. Thus
\[
 \Ol(G)\le\Ol(C_n)=\left\lceil\sqrt{2n}\right\rceil-1.
\]
This completes Item~1.
\end{proof}

\section*{Acknowledgement}
Han was supported by the National Natural Science Foundation of China (Grant No. 12571578).

\section*{AI Declaration}

During the preparation of this manuscript, ChatGPT was used to assist in reviewing the exposition of proofs and identifying typographical errors. All mathematical ideas, constructions, arguments, and conclusions are the original work of the authors. The authors have carefully evaluated all AI-generated suggestions and take full responsibility for all claims in the paper.

\end{document}